\documentclass[reqno,onenumber,plainnumbering,10pt]{amsart}
\makeatletter
\tagsleft@false
\@fleqnfalse
\makeatother

\usepackage[T1]{fontenc}
\usepackage[utf8]{inputenc}

\usepackage{amsmath,amssymb,amsthm,amscd}
\usepackage{graphicx}
\usepackage{hyperref}

\hypersetup{
  colorlinks=true,
  citecolor=blue,
  linkcolor=blue,
  urlcolor=blue
}

\newcommand{\R}{\mathbb R}
\newcommand{\C}{\mathbb C}

\newcommand{\N}{\mathbb N}
\newcommand{\T}{\mathbb T}
\newcommand{\D}{\mathbb D}

\newtheorem{theorem}{Theorem}[section]
\newtheorem{lemma}[theorem]{Lemma}
\newtheorem{proposition}[theorem]{Proposition}
\newtheorem{corollary}[theorem]{Corollary}

\theoremstyle{definition}
\newtheorem{definition}[theorem]{Definition}
\newtheorem{remark}[theorem]{Remark}
\newtheorem{example}[theorem]{Example}
\newtheorem{question}[theorem]{Question}

\title{$R$-Functions, Darboux Transformations,\\ and the Universality of Spectral Surgery}

\author{Ahmed Sebbar} \address{ Department of Mathematics\\ Chapman University\\ One University Drive\\ Orange, CA 92866, USA }
 \address{ Institut de Mathématiques de Bordeaux\\ UMR 5251\\ Université de Bordeaux\\ F--33405 Talence, France } \email{sebbar@chapman.edu} \email{ahmed.sebbar@math.u-bordeaux.fr}

   \keywords{ Nevanlinna functions, Bargmann--Schiffer lemma, Darboux transformation, Crum theorem, McKean addition, spectral measures, Green functions } \subjclass[2020]{34L40, 34B24, 47A10, 37K10}

\begin{document}

      \maketitle

\begin{abstract}

One of the principal goals of this paper is to view Nevanlinna--\(R\)-functions from both analytic and geometric perspectives. We study the topology of their space, the invariants that organize it, and analytic and spectral surgeries that produce new \(R\)-functions while revealing the underlying structure of the theory.

Four constructions play a central role: the Bargmann--Schiffer lemma, which removes a real pole while preserving the Nevanlinna class; the Darboux transformation for one-dimensional Schr\"odinger operators, which modifies discrete spectral data; Crum's theorem, which packages iterated Darboux transformations into a single Wronskian formula; and McKean's addition law, which turns the same factorization mechanism into an isospectral and invertible operation. We relate these constructions through spectral measures, Weyl--Titchmarsh functions, Green functions, and resolvent identities, emphasizing the distinction between direct transformations of Weyl functions and additive modifications of Herglotz representations.

More broadly, these examples illustrate a recurring principle: elementary singularities may be identified, extracted, inserted, or displaced while remaining within a distinguished analytic class. The same viewpoint appears in continued fractions, Schur's algorithm, and the work of Dufresnoy--Pisot and Chamfy. We also discuss Carath\'eodory--Toeplitz positivity and the construction of \(R\)-functions from negative logarithmic derivatives of real entire functions with only real zeros, including the Laguerre--P\'olya class.

\end{abstract}
\tableofcontents

\section{Introduction}
\label{sec:introduction}

The principal objects of this paper are Nevanlinna--Pick
\(R\)-functions and their spectral realizations
\cite{Wigner1951,Wigner1952,WignerMonthly}. We study transformations
that modify their analytic or spectral data while preserving the
ambient function class or operator class. The guiding principle is
that apparently different operations, such as removing an atom from a
representing measure, commuting factors of a differential operator,
or transforming Weyl and Green functions, can often be understood as
controlled modifications of elementary spectral constituents.

Every \(R\)-function admits an additive Herglotz representation
\begin{equation}
\label{eq:introduction-Herglotz-representation}
R(z)
=
a+bz+
\int_{\mathbb R}
\left(
\frac{1}{t-z}
-
\frac{t}{1+t^2}
\right)d\mu(t),
\end{equation}
where
\[
a\in\mathbb R,
\qquad
b\geq0,
\]
and \(\mu\) is a positive Borel measure satisfying
\[
\int_{\mathbb R}
\frac{d\mu(t)}{1+t^2}
<\infty.
\]
This representation makes it possible to study analytic
transformations of \(R\) through the corresponding transformations of
its representing measure. In particular, poles of a real meromorphic
\(R\)-function correspond to atoms of \(\mu\), and the negatives of
their residues are precisely the masses of these atoms.

A complementary description is provided by the exponential
representation. If \(R\) is a nonconstant \(R\)-function, then
\[
R(z)\neq0,
\qquad
z\in\mathbb C^+,
\]
and one may choose a holomorphic branch of its logarithm satisfying
\[
0<
\Im\log R(z)
<
\pi,
\qquad
z\in\mathbb C^+.
\]
The function \(\log R\) is therefore itself a
Herglotz--Nevanlinna function whose imaginary part is bounded between
\(0\) and \(\pi\). Consequently, \(R\) admits the exponential
representation
\begin{equation}
\label{eq:introduction-exponential-representation}
R(z)
=
\exp\left\{
c+
\int_{\mathbb R}
\left(
\frac{1}{t-z}
-
\frac{t}{1+t^2}
\right)
\xi(t)\,dt
\right\},
\end{equation}
where
\[
c\in\mathbb R,
\qquad
0\leq\xi(t)\leq1
\quad\text{for almost every }t\in\mathbb R.
\]
The phase function \(\xi\) is recovered almost everywhere from the
boundary values by
\begin{equation}
\label{eq:introduction-phase-function}
\xi(t)
=
\frac{1}{\pi}
\lim_{\varepsilon\downarrow0}
\Im
\log R(t+i\varepsilon).
\end{equation}

The additive and exponential representations provide two
complementary coordinate systems for the same analytic object. The
measure \(d\mu\) in
\eqref{eq:introduction-Herglotz-representation} describes \(R\)
additively and records its spectral mass, including its atoms. The
phase function \(\xi\) in
\eqref{eq:introduction-exponential-representation} describes \(R\)
multiplicatively and records its boundary argument. Thus an
\(R\)-function may be studied through positive-measure data or through
phase data, depending on whether the transformation under
consideration is naturally additive or multiplicative.

Among the \(R\)-functions considered in this paper, the diagonal
Green function of a one-dimensional Schr\"odinger operator occupies a
distinguished position. Let
\[
L=-\partial_x^2+q(x).
\]
Its diagonal Green function is
\[
g(x,z)
=
G(x,x;z)
=
\left\langle
\delta_x,(L-z)^{-1}\delta_x
\right\rangle.
\]
For every fixed \(x\), the function \(z\mapsto g(x,z)\) is an
\(R\)-function with the local spectral representation
\begin{equation}
\label{eq:introduction-local-spectral-representation}
g(x,z)
=
\int_{\mathbb R}
\frac{d\rho_x(\lambda)}{\lambda-z},
\end{equation}
where \(d\rho_x\) is the local spectral measure at \(x\).

Since \(g(x,\cdot)\) is a nonconstant \(R\)-function, it also admits
an exponential representation. With a consistent choice of the
logarithm,
\begin{equation}
\label{eq:introduction-Green-exponential-representation}
g(x,z)
=
\exp\left\{
c_x+
\int_{\mathbb R}
\left(
\frac{1}{t-z}
-
\frac{t}{1+t^2}
\right)
\xi_x(t)\,dt
\right\},
\end{equation}
where
\begin{equation}
\label{eq:introduction-Green-phase-function}
\xi_x(t)
=
\frac{1}{\pi}
\lim_{\varepsilon\downarrow0}
\Im
\log g(x,t+i\varepsilon)
\end{equation}
for almost every \(t\in\mathbb R\), and
\[
0\leq\xi_x(t)\leq1.
\]
The diagonal Green function therefore carries two complementary forms
of local spectral information: the positive measure \(d\rho_x\) and
the phase function \(\xi_x\).

The diagonal Green function is a special \(R\)-function, but one of
remarkable expressive power. Taken by itself, it simultaneously
records the local spectral measure, the phase function, the
Weyl--Titchmarsh functions, the differential structure of the
Schr\"odinger equation, the high-energy conservation densities of the
KdV hierarchy, and, in the finite-gap setting, the moving Dirichlet
divisor on the associated hyperelliptic curve. Many of the analytic,
spectral, dynamical, and algebro-geometric structures studied in this
paper are therefore expressed by this single distinguished
\(R\)-function.

More precisely, the diagonal Green function is related to the
half-line Weyl functions by
\[
g(x,z)
=
-\frac{1}{m_+(x,z)+m_-(x,z)},
\]
with the left Weyl function normalized according to the convention
used in this paper. As a function of the spatial variable, it satisfies
Drach's nonlinear identity
\[
2g g_{xx}
-
g_x^2
-
4(q-z)g^2
+
1
=
0
\]
and the associated third-order linear equation
\[
g_{xxx}
-
4(q-z)g_x
-
2q_xg
=
0.
\]
The latter equation is the symmetric square of the Schr\"odinger
equation. Thus the same scalar \(R\)-function contains both local
spectral information and a differential identity reflecting the
underlying second-order operator.

The diagonal Green function also generates the
Gel'fand--Dikii polynomials through its high-energy expansion. If
\[
z=-\kappa^2,
\qquad
\operatorname{Re}\kappa>0,
\]
then
\[
g(x,-\kappa^2)
\sim
\frac{1}{2\kappa}
\sum_{n=0}^{\infty}
\frac{f_n(x)}{\kappa^{2n}}.
\]
The coefficients \(f_n\) satisfy a Lenard-type recursion, and the
expansion of
\[
2\partial_xg(x,-\kappa^2)
\]
generates, up to the normalization of the hierarchy times, the
translation and higher KdV vector fields. The diagonal Green function
therefore does not merely accompany the hierarchy; it provides a
spectral-parameter-dependent generating function for its commuting
flows.

In the finite-gap setting, its role is still richer. One has
\[
g(x,z)
=
\frac{F_g(x,z)}{2y(z)},
\qquad
F_g(x,z)
=
\prod_{j=1}^{g}(z-\mu_j(x)),
\]
on a hyperelliptic curve
\[
y^2=-R_{2g+1}(z).
\]
The zeros \(\mu_j(x)\) determine the Dirichlet divisor and satisfy the
Dubrovin equations. The first trace formula reconstructs the potential
from these zeros, while the Abel map converts their nonlinear motion
into linear translation on the Jacobian. McKean's infinitesimal
isospectral fields are likewise obtained directly from
\[
X_aq
=
2\partial_xg(x,a),
\]
and become constant vector fields in Abelian coordinates.

Thus the additive measure, the multiplicative phase function, the
Weyl functions, Drach's identities, the Gel'fand--Dikii recursion, the
Dubrovin divisor, the KdV hierarchy, and Abelian linearization are not
independent structures placed around the diagonal Green function.
They are different properties expressed by the same distinguished
\(R\)-function.

The first transformation considered in the paper is the
Bargmann--Schiffer reduction. If a meromorphic \(R\)-function has a
real pole at \(\alpha\), then its representing measure contains an
atom $c\delta_\alpha,\, c>0$. Removing this atom produces another \(R\)-function:
\[
\mu
\longmapsto
\mu-c\delta_\alpha,
\qquad
R(z)
\longmapsto
R(z)-\frac{c}{\alpha-z},
\]
up to the real normalization constant appearing in the Herglotz
representation. The operation is elementary at the level of the
measure, but it changes the analytic structure of the corresponding
\(R\)-function by removing a pole together with its positive spectral
mass.

The second transformation is Darboux commutation. Given a
Schr\"odinger operator
\[
L=-D^2+q,
\qquad
D=\frac{d}{dx},
\]
and a nonvanishing solution \(u\) of $Lu=\lambda u$, one obtains the factorization
\[
L-\lambda=A^*A,
\qquad
A=D-\frac{u'}{u}.
\]
Reversing the factors gives a new operator
\[
\widetilde L-\lambda=AA^*
\]
with transformed potential
\[
\widetilde q
=
q-2D^2\log u.
\]
Depending on the operator realization and on the endpoint behavior of
\(u\) and \(u^{-1}\), the transformation may delete, insert, or
preserve a spectral point.

Crum's theorem compresses a finite chain of Darboux transformations
into the Wronskian formulas
\[
q_n
=
q-
2D^2\log W(u_1,\ldots,u_n)
\]
and
\[
f_n
=
\frac{
W(u_1,\ldots,u_n,f)
}{
W(u_1,\ldots,u_n)
}.
\]
The intermediate operators disappear from the final expression, while
the complete transformation chain is retained in a single
determinant.

McKean's addition theory uses a related factorization mechanism with
one-sided Weyl solutions corresponding to spectral parameters below
the spectrum. In the operator classes considered by McKean, the
resulting transformations are isospectral and invertible, and their
composition is governed by Wronskian formulas. Their infinitesimal
form is naturally expressed through the diagonal Green function. This
provides a direct connection between factorization theory,
isospectral deformation, and the \(R\)-function structure of the
resolvent.

The Bargmann--Schiffer, Darboux, Crum, and McKean constructions act on
different mathematical objects, and we do not identify them
literally. Their common feature is the controlled modification of
elementary analytic or spectral data while preserving a specified
ambient class. The constituent being modified may be a pole of an
\(R\)-function, an atom of a Herglotz measure, a discrete spectral
point, a Jacobi continued-fraction level, or a Schur parameter. We use
the term \emph{analytic and spectral surgery} for this recurring
class-preserving mechanism.

The paper also examines recursive transformations associated with
Jacobi matrices, Schur functions, canonical systems, and the
Dufresnoy--Pisot--Chamfy procedures~\cite{DufresnoyPisot1,DufresnoyPisot2,Chamfy}. These comparisons are structural.
The ambient categories, transformation parameters, positivity
conditions, and spectral effects are generally different. The purpose
is not to collapse these procedures into a single transformation, but
to identify the precise features they share: positivity, preservation
of an analytic class, removal or insertion of elementary data,
determinantal composition, and the existence of recursive or
continued-fraction descriptions.

The diagonal Green function provides the principal point of
convergence for these themes. It belongs to the general theory of
\(R\)-functions through both its additive Herglotz representation and
its multiplicative exponential representation. It belongs to operator
theory through the resolvent, to differential algebra through Drach's
identities, to integrable systems through its high-energy expansion
and McKean fields, and, in the finite-gap case, to algebraic geometry
through the Dubrovin divisor and its linearization on the Jacobian.
The richness of the theory arises not from introducing a separate
function for each of these structures, but from recognizing how much
is already encoded in this single distinguished \(R\)-function.

Two examples from complex function theory complement this spectral
viewpoint. The Carath\'eodory--Toeplitz theorem characterizes finite
Taylor data admitting an analytic extension with nonnegative real
part by positivity of an associated Toeplitz matrix. Through the
Herglotz representation and the Cayley transformation, this criterion
connects coefficient positivity in the disk with the positive-measure
description of \(R\)-functions in the upper half-plane. A second
example is supplied by the negative logarithmic derivative
\(-H'/H\) of a real entire function \(H\) with only real zeros.
For functions of order less than two, the zeros, counted with their
multiplicities, become the atoms of the representing measure.
The construction extends to the Laguerre--P\'olya class, where a
Gaussian factor \(e^{-\sigma z^2}\), with \(\sigma\geq0\), contributes
the nonnegative linear term \(2\sigma z\). These examples exhibit
the same positivity principle through finite coefficient data and
entire-function zero sets, respectively.

The paper is organized as follows.
Section~\ref{sec:BargmannSchiffer} develops the function-theoretic
foundations, including the additive and exponential representations
of \(R\)-functions, and proves the Bargmann--Schiffer theorem.
Section~\ref{sec:Weyl} introduces half-line Schr\"odinger operators,
Weyl--Titchmarsh functions, spectral measures, and diagonal Green
functions.
Section~\ref{subsec:SymmetricSquare} identifies Drach's third-order
equation with the symmetric square of the Schr\"odinger equation.
Section~\ref{sec:Darboux} develops Darboux factorization and derives
the induced transformation of the Weyl function.
Section~\ref{sec:DBS} compares Darboux commutation with
Bargmann--Schiffer atom removal.
The subsequent sections treat Crum's theorem, McKean's addition law,
canonical systems, Jacobi matrices, Schur reduction, and related
iterative transformations. The finite-gap theory then shows how the
diagonal Green function unifies Drach's identities, the Dubrovin
equations, the trace formulas, the generating KdV fields, McKean's
infinitesimal transformations, and Abelian linearization.
Section~\ref{sec:two-remarkable-examples} presents two complementary
examples: Carath\'eodory--Toeplitz positivity and \(R\)-functions
arising as negative logarithmic derivatives of real entire functions.
The paper concludes with open problems.

\section{Nevanlinna Functions and the Bargmann--Schiffer Theorem}
\label{sec:BargmannSchiffer}

We recall the Herglotz representation, the topology of the
Nevanlinna class, the Aronszajn--Donoghue exponential representation,
and the relation between real poles and atoms. These results lead
directly to the Bargmann--Schiffer pole-removal theorem.

\subsection{Nevanlinna functions}

Let
\[
\C_+
=
\{z\in\C:\Im z>0\}.
\]

\begin{definition}
A \emph{Nevanlinna function}, or \(R\)-function, is a holomorphic
function
\[
R:\C_+\longrightarrow\overline{\C_+}.
\]
Equivalently,
\[
\Im R(z)\geq0,
\qquad z\in\C_+.
\]
If \(R\) is nonconstant, then
\[
\Im R(z)>0,
\qquad z\in\C_+.
\]
\end{definition}

The strict inequality in the nonconstant case follows from the minimum
principle applied to the positive harmonic function \(\Im R\).

\begin{theorem}[Herglotz representation]\cite{Nevanlinna,Donoghue}
\label{thm:Herglotz-representation}
A function \(R\) is an \(R\)-function if and only if it admits a unique
representation
\begin{equation}
\label{eq:Herglotz-representation}
R(z)
=
a+bz+
\int_{\R}
\left(
\frac{1}{t-z}
-
\frac{t}{1+t^2}
\right)d\mu(t),
\end{equation}
where
\[
a\in\R,
\qquad
b\geq0,
\]
and \(\mu\) is a positive Borel measure satisfying
\[
\int_{\R}\frac{d\mu(t)}{1+t^2}<\infty.
\]
\end{theorem}
The measure \(\mu\) is called the \emph{representing measure} of \(R\).
The constants in \eqref{eq:Herglotz-representation} satisfy
\[
a=\Re R(i),\qquad b
=
\lim_{y\to\infty}\frac{R(iy)}{iy}.
\]
Examples include Weyl--Titchmarsh functions~\cite{Weyl,Titchmarsh} , scalar resolvent
functions of self-adjoint operators, diagonal Green functions, and
several classical Pick functions arising in complex analysis and the
theory of special functions.

\subsection{Topology of the Nevanlinna class}

Let \(\mathcal H(\C_+)\) denote the Fr\'echet space of holomorphic
functions on \(\C_+\), endowed with the compact-open topology. Define
\[
\mathcal R
=
\left\{
F\in\mathcal H(\C_+):
\Im F(z)\geq0
\text{ for every }z\in\C_+
\right\}.
\]

\begin{theorem}
\label{thm:R-cone}
The class \(\mathcal R\) is a closed convex cone in
\(\mathcal H(\C_+)\). Moreover,
\[
\mathcal R\cap(-\mathcal R)=\R,
\]
where \(\R\) is identified with the real constant functions.
\end{theorem}

\begin{proof}
Let \(F,G\in\mathcal R\) and let \(\alpha,\beta\geq 0\). Then
\[
\Im(\alpha F+\beta G)
=
\alpha\,\Im F+\beta\,\Im G
\geq 0.
\]
Hence \(\alpha F+\beta G\in\mathcal R\), so \(\mathcal R\) is a convex cone.

If \(F\in\mathcal R\cap(-\mathcal R)\), then
\[
\Im F\geq 0
\qquad\text{and}\qquad
-\Im F\geq 0.
\]
Thus \(\Im F=0\) on \(\C_+\). Since a holomorphic function on the connected
domain \(\C_+\) taking values in \(\R\) is constant, it follows that
\(F\in\R\). The converse is immediate.

Finally, suppose that \(F_n\in\mathcal R\) and
\[
F_n\longrightarrow F
\]
locally uniformly on \(\C_+\). Then, for every \(z\in\C_+\),
\[
\Im F(z)
=
\lim_{n\to\infty}\Im F_n(z)
\geq 0.
\]
Therefore \(F\in\mathcal R\), and hence \(\mathcal R\) is closed in
\(\mathcal H(\C_+)\).
\end{proof}

\subsection{The exponential representation}
The \(R\)-functions admit an exponential representation; see \cite{AronszajnDonoghue,AronszajnDonoghue2}.

\begin{theorem}[Aronszajn--Donoghue]
\label{thm:AD-exponential}
Let \(F\) be a nonzero \(R\)-function. Then there exist a real constant \(c\) and a measurable function
\[
\xi:\mathbb{R}\longrightarrow[0,1]
\]
such that
\begin{equation}
\label{eq:AD-exponential}
F(z)
=
\exp\left\{
c+
\int_{\mathbb{R}}
\left(
\frac{1}{\lambda-z}
-
\frac{\lambda}{1+\lambda^2}
\right)
\xi(\lambda)\,d\lambda
\right\}.
\end{equation}
The function \(\xi\) is unique almost everywhere and satisfies
\[
\xi(\lambda)
=
\frac{1}{\pi}\arg F(\lambda+i0)
\]
for almost every \(\lambda\in\mathbb{R}\), where the boundary value of the argument is chosen so that
\[
0\leq \arg F(\lambda+i0)\leq \pi.
\]
\end{theorem}

\begin{proof}
Since \(F(\C_+)\subset\C_+\) and \(F\) is nonzero, one may choose a
holomorphic branch
\[
G(z)=\log F(z)
\]
such that
\[
0\leq\Im G(z)\leq\pi.
\]
The bounded positive harmonic function
\[
\frac1\pi\Im G
\]
has boundary values \(\xi\in[0,1]\) almost everywhere. The Schwarz
integral representation gives
\[
G(z)
=
c+
\int_{\R}
\left(
\frac{1}{\lambda-z}
-
\frac{\lambda}{1+\lambda^2}
\right)
\xi(\lambda)\,d\lambda
\]
for some \(c\in\R\). Exponentiation gives
\eqref{eq:AD-exponential}. Uniqueness follows from uniqueness of the
boundary values and of the corresponding integral representation.
\end{proof}

\begin{remark}
The function \(\xi\) is often called the \emph{Krein function}. In
rank-one perturbation theory, closely related phase functions occur as
spectral-shift functions. Formula \eqref{eq:AD-exponential} encodes
\(F\) by boundary phase data rather than by its positive representing
measure.
\end{remark}

\subsection{Poles and atoms}

A real meromorphic \(R\)-function is an \(R\)-function admitting a
meromorphic continuation to \(\mathbb C\) satisfying Schwarz symmetry,
\[
R(\overline z)=\overline{R(z)}.
\]
The assertions about real poles in the following proposition refer to
this symmetric continuation, not to an arbitrary meromorphic
continuation from the upper half-plane.

\begin{proposition}[Real poles and atoms]
\label{prop:poles-atoms}
Let \(R\) be a real meromorphic \(R\)-function. Then:

\begin{enumerate}
\item every pole of \(R\) is real;
\item every pole is simple;
\item if \(\alpha\in\R\) is a pole, then
\[
\operatorname*{Res}_{z=\alpha}R(z)<0;
\]
\item more precisely,
\[
\mu(\{\alpha\})
=
-\operatorname*{Res}_{z=\alpha}R(z).
\]
\end{enumerate}
\end{proposition}

\begin{proof}
By the Herglotz representation, isolated singularities can only arise
from atoms of the representing measure. If
\[
c=\mu(\{\alpha\})>0,
\]
then the atomic contribution is
\[
c\left(
\frac{1}{\alpha-z}
-
\frac{\alpha}{1+\alpha^2}
\right).
\]
The second term is real and constant in \(z\), while the first has a
simple pole at \(\alpha\) with residue \(-c\). This proves all four
assertions.
\end{proof}

Thus, near a pole \(\alpha\),
\[
R(z)
=
-\frac{c}{z-\alpha}
+
R_0(z),
\qquad
c>0,
\]
where \(R_0\) is holomorphic near \(\alpha\).

\subsection{The Bargmann--Schiffer theorem}
The following theorem goes back to Bargmann and Schiffer and appears in Wigner's treatment of \(R\)-functions \cite{Wigner1951,Wigner1952, WignerMonthly}. Our proof differs from Wigner's argument: it proceeds directly from the Herglotz representation by identifying the pole at \(\alpha\) with the atom \(c\delta_\alpha\) of the representing measure and then removing this atom. In this form, the preservation of the \(R\)-function class follows immediately from the positivity of the remaining measure.
\begin{theorem}[Bargmann--Schiffer]
\label{thm:Bargmann-Schiffer}
Let \(R\) be a meromorphic \(R\)-function and suppose that
\(\alpha\in\R\) is a pole with
\[
\operatorname*{Res}_{z=\alpha}R(z)=-c,
\qquad
c>0.
\]
Then
\begin{equation}
\label{eq:Bargmann-Schiffer}
R_1(z)
=
R(z)-\frac{c}{\alpha-z}
=
R(z)+\frac{c}{z-\alpha}
\end{equation}
is again an \(R\)-function.
\end{theorem}

\begin{proof}
Write
\[
\mu=c\delta_\alpha+\mu_1,
\]
where \(\mu_1\) is positive. Then
\[
\begin{aligned}
R(z)
={}&
a+bz
+
c\left(
\frac{1}{\alpha-z}
-
\frac{\alpha}{1+\alpha^2}
\right)
\\
&+
\int_{\R}
\left(
\frac{1}{t-z}
-
\frac{t}{1+t^2}
\right)d\mu_1(t).
\end{aligned}
\]
Subtracting \(c/(\alpha-z)\) gives
\[
R_1(z)
=
a_1+bz+
\int_{\R}
\left(
\frac{1}{t-z}
-
\frac{t}{1+t^2}
\right)d\mu_1(t),
\]
where
\[
a_1
=
a-\frac{c\alpha}{1+\alpha^2}.
\]
Since \(\mu_1\) is positive, this is a Herglotz representation.
\end{proof}

\begin{corollary}
\label{cor:finite-atom-removal}
If the discrete part of \(\mu\) consists of finitely many atoms,
\[
\mu_{\mathrm{pp}}
=
\sum_{j=1}^N c_j\delta_{\alpha_j},
\qquad
c_j>0,
\]
then repeated Bargmann--Schiffer reductions remove the entire discrete
part after \(N\) steps.
\end{corollary}

\begin{proof}
Apply Theorem~\ref{thm:Bargmann-Schiffer} successively to the atoms
\(c_j\delta_{\alpha_j}\).
\end{proof}

\begin{remark}
The Bargmann--Schiffer theorem removes one atom from the representing
measure while preserving the \(R\)-class. In later sections this
operation is compared with Darboux deletion. The comparison is made at
the level of spectral measures; the directly normalized Weyl function
generally transforms by a linear-fractional formula rather than by the
additive formula \eqref{eq:Bargmann-Schiffer}.
\end{remark}

\section{Weyl Functions and Schr\"odinger Operators}
\label{sec:Weyl}

Let
\[
H=-\frac{d^2}{dx^2}+q(x)
\]
be a half-line Schr\"odinger operator in \(L^2([0,\infty))\), where $\displaystyle q\in L^1_{\mathrm{loc}}([0,\infty))$ is real-valued. Assume that the differential expression is limit-point
at \(+\infty\).

Let \(\theta(\cdot,z)\) and \(\phi(\cdot,z)\) denote the fundamental
solutions of
\[
-y''+qy=zy
\]
satisfying
\[
\theta(0,z)=1,
\qquad
\theta'(0,z)=0,
\]
and
\[
\phi(0,z)=0,
\qquad
\phi'(0,z)=1.
\]
Then the Wronskian is
\[
W(\theta,\phi)=1.
\]

\subsection{The Weyl solution}

For every \(z\in\C_+\), there exists a unique \(m(z)\in\C\) such that
\[
\psi(x,z)
=
\theta(x,z)+m(z)\phi(x,z)
\]
belongs to \(L^2([0,\infty))\). The function \(m\) is called the
Weyl--Titchmarsh function associated with this normalization. One has
\[
\psi(0,z)=1,
\qquad
\psi'(0,z)=m(z).
\]

\begin{theorem}[Herglotz property of the Weyl function]
\label{thm:Weyl-Herglotz}
For \(z\in\C_+\),
\[
\Im m(z)
=
\Im z
\int_0^\infty|\psi(x,z)|^2\,dx.
\]
Consequently,
\[
\Im m(z)>0,
\qquad
z\in\C_+.
\]
\end{theorem}

\begin{proof}
For \(R>0\), Green's identity gives
\[
(z-\overline z)
\int_0^R|\psi(x,z)|^2\,dx
=
\left[
\psi(x,z)\overline{\psi'(x,z)}
-
\psi'(x,z)\overline{\psi(x,z)}
\right]_0^R.
\]
The boundary term at \(R\) tends to zero along the limit-point
endpoint. At \(x=0\),
\[
\psi(0,z)=1,
\qquad
\psi'(0,z)=m(z).
\]
Taking imaginary parts yields
\[
\Im m(z)
=
\Im z
\int_0^\infty|\psi(x,z)|^2\,dx.
\]
Since \(\psi\neq0\) and \(\Im z>0\), the left-hand side is positive.
\end{proof}

\subsection{The spectral measure}

By Theorem~\ref{thm:Herglotz-representation}, there exist
\(a\in\R\), \(b\geq0\), and a positive Borel measure \(\rho\) such
that
\begin{equation}
\label{eq:Weyl-Herglotz-representation}
m(z)
=
a+bz+
\int_{\R}
\left(
\frac{1}{t-z}
-
\frac{t}{1+t^2}
\right)d\rho(t).
\end{equation}

The measure \(\rho\) is the spectral measure associated with the chosen
Weyl normalization. The corresponding spectral transformation
diagonalizes the self-adjoint half-line realization of \(H\).

\begin{proposition}[Eigenvalues and atoms]
\label{prop:Weyl-atoms}
Let \(\lambda\in\R\) be isolated from the remainder of the support of
\(\rho\). Then the following assertions are equivalent:

\begin{enumerate}
\item \(\rho(\{\lambda\})>0\);
\item \(m\) has a pole at \(\lambda\);
\item \(\lambda\) is an eigenvalue of the corresponding half-line
self-adjoint realization.
\end{enumerate}

Moreover,
\[
\rho(\{\lambda\})
=
-\operatorname*{Res}_{z=\lambda}m(z).
\]
\end{proposition}

\begin{proof}
The equivalence of the first two assertions and the residue formula
follow from Proposition~\ref{prop:poles-atoms}. The equivalence with
the third assertion follows from the spectral theorem for the cyclic
spectral representation determined by the Weyl normalization.
\end{proof}

\subsection{The Green kernel}

For the Dirichlet realization at the origin, let
\[
G(x,y;z)
=
(H-z)^{-1}(x,y)
\]
be the resolvent kernel. Then
\begin{equation}
\label{eq:half-line-Green-kernel}
G(x,y;z)
=
\begin{cases}
\phi(x,z)\psi(y,z),&x\leq y,\\[1mm]
\phi(y,z)\psi(x,z),&y\leq x.
\end{cases}
\end{equation}

\begin{proposition}
\label{prop:half-line-Green}
The kernel \eqref{eq:half-line-Green-kernel} satisfies
\[
(H-z)G(\cdot,y;z)=\delta_y,
\]
the Dirichlet condition
\[
G(0,y;z)=0,
\]
and the jump relation
\[
\partial_xG(y+,y;z)
-
\partial_xG(y-,y;z)
=
-1.
\]
\end{proposition}

\begin{proof}
Away from \(x=y\), both pieces satisfy the homogeneous Schr\"odinger
equation. They agree at \(x=y\), so \(G\) is continuous there.
Moreover,
\[
\begin{aligned}
\partial_xG(y+,y;z)
-
\partial_xG(y-,y;z)
&=
\phi(y,z)\psi'(y,z)
-
\phi'(y,z)\psi(y,z)
\\
&=
W(\phi,\psi).
\end{aligned}
\]
Since
\[
\psi=\theta+m\phi
\]
and \(W(\theta,\phi)=1\),
\[
W(\phi,\psi)
=
W(\phi,\theta)
=
-1.
\]
This is the jump required by
\[
-\partial_x^2G(\cdot,y;z)=\delta_y+\text{regular terms}.
\]
The boundary condition follows from \(\phi(0,z)=0\).
\end{proof}

\begin{remark}
For the Dirichlet realization,
\[
G(0,0;z)=0,
\]
so the boundary diagonal value does not recover \(m(z)\). The Weyl
function is recovered instead from the boundary normalization
\[
m(z)=\psi'(0,z).
\]
For an interior point \(x>0\), the diagonal Green function
\[
g(x,z)=G(x,x;z)
\]
is a nontrivial \(R\)-function of \(z\).
\end{remark}

\begin{remark}
The Weyl function and the diagonal Green function express different
normalizations of the same spectral problem. Darboux transformations
are naturally defined through operator factorizations, while
Bargmann--Schiffer transformations act on Herglotz measures. The
Green kernel and the associated Weyl solutions will provide the
transition between these descriptions.
\end{remark}

\section{The Darboux--Bargmann--Schiffer Correspondence}
\label{sec:DBS}

The Bargmann--Schiffer theorem and Darboux commutation both produce
elementary modifications of spectral data.  The purpose of this
section is to compare these constructions and to identify the level at
which they coincide.

\subsection{Spectral measures and poles}

Let \(H=-D^2+q\) and let \(m\) and \(\rho\) be its Weyl function
and spectral measure as in Section~\ref{sec:Weyl}.
By Proposition~\ref{prop:Weyl-atoms}, an isolated eigenvalue
\(\lambda_0\) corresponds to an atom of mass \(c_0>0\), with
\[
\rho=c_0\delta_{\lambda_0}+\rho_0,
\qquad
\operatorname*{Res}_{z=\lambda_0}m(z)=-c_0.
\]
The associated pole contribution is the atomic term in
\eqref{eq:Weyl-Herglotz-representation}.

\subsection{The Bargmann--Schiffer reduction}

Applying Theorem~\ref{thm:Bargmann-Schiffer} at the pole
\(\lambda_{0}\) gives

\[
m_{0}(z)
=
m(z)
-\frac{c_{0}}{\lambda_{0}-z}.
\]

Equivalently,

\[
\rho
\longmapsto
\rho-c_{0}\delta_{\lambda_{0}}.
\]

Thus the Bargmann--Schiffer transformation removes a single atom from
the spectral measure while preserving the Nevanlinna class.

\subsection{Darboux deletion}

Suppose now that
\[
Hu_{0}
=
\lambda_{0}u_{0},
\]
where \(u_{0}\) is a nodeless ground-state eigenfunction corresponding
to the simple isolated eigenvalue \(\lambda_{0}=\inf\sigma(H)\).
All factorizations below are assumed to hold as identities of closed
operators, with the indicated adjoint domains.

The factorization
\[
H-\lambda_{0}
=
A^{*}A
\]
produces the Darboux partner
\[
\widetilde H-\lambda_{0}
=
AA^{*}.
\]
By Theorem~\ref{thm:Darboux-spectral-effect}, the eigenvalue
\(\lambda_{0}\) is removed.

\begin{proposition}[Transported spectral measure]
\label{prop:darboux-measure}
Assume that \(A\) is a closed densely defined operator with
\(H-\lambda_0=A^*A\) and \(\widetilde H-\lambda_0=AA^*\),
that \(\ker A=\operatorname{span}\{u_0\}\), and that
\(\ker A^*=\{0\}\). Let \(A=V(H-\lambda_0)^{1/2}\) be its polar
decomposition. Then \(V\) is a unitary map from
\(\{u_0\}^{\perp}\) onto the transformed Hilbert space, intertwining
the restrictions of \(H\) and \(\widetilde H\).
If \(h\) has scalar spectral measure \(\rho_h\), then the spectral
measure of \(V(I-P_0)h\) is
\[
\widetilde\rho_h=\rho_h-\|P_0h\|^2\delta_{\lambda_0},
\]
where \(P_0\) is the orthogonal projection onto \(\ker A\).
\end{proposition}
\begin{proof}
The initial and final spaces of the partial isometry \(V\) are
\((\ker A)^\perp\) and \((\ker A^*)^\perp\), respectively.
The polar decomposition intertwines the spectral resolutions of
\(A^*A\) and \(AA^*\) away from zero. Applying these resolutions to
\((I-P_0)h\) proves the measure formula.
\end{proof}

\begin{theorem}[Darboux--Bargmann--Schiffer correspondence]
\label{thm:DBS}
Under the hypotheses of Proposition~\ref{prop:darboux-measure},
Darboux deletion is equivalent, in the transported scalar spectral
representation, to removal of the atom at \(\lambda_0\).
For the corresponding Cauchy transforms this gives
\[
\widetilde M_h(z)=M_h(z)-\frac{\|P_0h\|^2}{\lambda_0-z}.
\]
For regularized Herglotz representations the same assertion holds
with the corresponding real normalization constant.
This does not assert the same additive formula for the Weyl function
with the standard transformed boundary normalization.
\end{theorem}
\begin{proof}
Integrate \((\lambda-z)^{-1}\) against the measure identity in
Proposition~\ref{prop:darboux-measure}. The regularized kernel differs
from this kernel by a real term.
\end{proof}

\subsection{The Möbius transformation law}

Theorem~\ref{thm:DBS} should be distinguished from the direct
transformation formula of Theorem~\ref{thm:Darboux-Weyl}:
\[
\widetilde m(z)
=
-w_{0}
+
\frac{\alpha-z}
     {m(z)-w_{0}}.
\]
The latter describes the Weyl function obtained from the transformed
boundary normalization
\[
\widetilde\psi(0,z)=1.
\]
The Bargmann--Schiffer formula instead refers to the fixed spectral
representation associated with the measure
\[
\rho-c_{0}\delta_{\lambda_{0}}.
\]
Thus the Möbius transformation and the additive
Bargmann--Schiffer transformation act on different realizations of the
same spectral modification.
\begin{remark} The distinction between Theorem~\ref{thm:Darboux-Weyl} and Theorem~\ref{thm:DBS} becomes particularly important in the iteration theory developed below. The direct Darboux action is naturally expressed in terms of transformed Weyl solutions, whereas the additive Bargmann--Schiffer picture is most naturally formulated at the level of spectral measures. Theorem~\ref{thm:DBS} concerns the deletion of a single eigenvalue. Crum's theorem extends the Darboux construction to finite sequences of deletions and encodes the entire transformation chain in a single Wronskian determinant. McKean's theory uses the same factorization machinery with spectral parameters below the spectrum, but leads instead to invertible isospectral transformations. \end{remark}

\section{Tensor Products and the Symmetric Square}
\label{subsec:SymmetricSquare}
Drach's third-order equation admits a natural interpretation in terms
of the symmetric square of the Schr\"odinger equation. This viewpoint
explains both the order of the equation and the structure of its
solution space.

\subsection{The symmetric square}
Let \(I\subset\R\) be an interval and let
\[
L=D^{2}-p,
\qquad
p\in C^{1}(I).
\]
Denote by
\[
\mathcal S(L)
=
\{u\in C^{2}(I):Lu=0\}
\]
the two-dimensional solution space of
\[
u''=pu.
\]
\begin{definition}
The symmetric square of \(\mathcal S(L)\) is the space
\[
\operatorname{Sym}^{2}\mathcal S(L)
=
\operatorname{span}
\{u_{1}^{2},u_{1}u_{2},u_{2}^{2}\},
\]
where \(\{u_{1},u_{2}\}\) is any fundamental system of solutions of
\(Lu=0\).
\end{definition}
The definition is independent of the chosen basis of
\(\mathcal S(L)\).
\begin{theorem}[Symmetric-square equation]
\label{thm:SymSquare}
Let
\[
L=D^{2}-p.
\]
Then the symmetric square of \(L\) is the third-order operator
\begin{equation}
\label{eq:SymSquareOperator}
\operatorname{Sym}^{2}(L)
=
D^{3}-4pD-2p'.
\end{equation}
Its solution space is
\[
\mathcal S\bigl(\operatorname{Sym}^{2}(L)\bigr)
=
\operatorname{Sym}^{2}\mathcal S(L).
\]
\end{theorem}
\begin{proof}
Let \(u\) and \(v\) satisfy
\[
u''=pu,
\qquad
v''=pv,
\]
and put
\[
y=uv.
\]
Then
\[
y'=u'v+uv',
\]
\[
y''
=
2py+2u'v',
\]
and
\[
y'''
=
2p'y+4py'.
\]
Hence
\[
y'''-4py'-2p'y=0.
\]
Thus every product \(uv\) belongs to the kernel of
\(\operatorname{Sym}^{2}(L)\). In particular,
\[
u_{1}^{2},
\qquad
u_{1}u_{2},
\qquad
u_{2}^{2}
\]
are solutions. Their Wronskian is
\[
W(u_{1}^{2},u_{1}u_{2},u_{2}^{2})
=
2\,W(u_{1},u_{2})^{3}.
\]
Since \(W(u_{1},u_{2})\neq0\), the three solutions are linearly
independent. As \eqref{eq:SymSquareOperator} is third order, they form
a fundamental system.
\end{proof}

\subsection{The Schr\"odinger equation}
Consider
\[
-u''+qu=zu.
\]
Setting
\[
p=q-z,
\]
gives
\[
L_{z}=D^{2}-(q-z).
\]
By Theorem~\ref{thm:SymSquare},
\[
\operatorname{Sym}^{2}(L_{z})
=
D^{3}
-
4(q-z)D
-
2q'.
\]
Combining this with Theorem~\ref{thm:Drach-identity} yields the following
interpretation.
\begin{corollary}
\label{cor:DrachSymSquare}
The linear Drach equation
\[
g'''
-
4(q-z)g'
-
2q'g
=
0
\]
is precisely the symmetric-square equation associated with
\[
-u''+qu=zu.
\]
\end{corollary}
Consequently, if \(u_{1}\) and \(u_{2}\) form a fundamental system of
the Schr\"odinger equation, then every solution of Drach's linear
equation has the form
\[
g
=
A\,u_{1}^{2}
+
B\,u_{1}u_{2}
+
C\,u_{2}^{2},
\qquad
A,B,C\in\C.
\]
In particular,
\[
g(x,z)
=
-\frac{
u_{-}(x,z)\,u_{+}(x,z)
}
{
W(u_{-},u_{+})
}
\]

is a distinguished symmetric-square solution corresponding to the
diagonal Green function.

\subsection{The nonlinear first integral}

The nonlinear Drach equation is a first integral of the
symmetric-square equation.
\begin{proposition}
\label{prop:DrachIntegral}
If
\[
g'''
-
4pg'
-
2p'g
=
0,
\]
then
\begin{equation}
\label{eq:GeneralFirstIntegral}
2gg''
-
(g')^{2}
-
4pg^{2}
=
C,
\end{equation}
where \(C\) is independent of \(x\).
\end{proposition}
\begin{proof}
Differentiating the left-hand side of
\eqref{eq:GeneralFirstIntegral} gives
\[
2g
\bigl(
g'''
-
4pg'
-
2p'g
\bigr).
\]
Hence the derivative vanishes identically.
\end{proof}

\begin{corollary}
\label{cor:WronskianFirstIntegral}
Let
\[
g=uv,
\]
where
\[
u''=pu,
\qquad
v''=pv.
\]
Then
\[
2gg''
-
(g')^{2}
-
4pg^{2}
=
-W(u,v)^{2}.
\]
\end{corollary}

\begin{proof}
A direct calculation yields
\[
2gg''
-
(g')^{2}
-
4pg^{2}
=
-(uv'-u'v)^{2}.
\]
\end{proof}
Choosing Weyl solutions normalized by
\[
W(u_{-},u_{+})=-1
\]
gives
\[
2gg''
-
(g')^{2}
-
4(q-z)g^{2}
+
1
=
0,
\]
which is Drach's nonlinear equation.

\subsection{Tensor products}

The symmetric square is a special case of a more general tensor-product
construction. Let
\[
L_{1}=D^{2}-p_{1},
\qquad
L_{2}=D^{2}-p_{2},
\]
and let
\[
\mathcal S_{j}
=
\mathcal S(L_{j}),
\qquad
j=1,2.
\]

\begin{definition}
The tensor-product solution space is
\[
\mathcal S_{1}\otimes\mathcal S_{2}.
\]
Under pointwise multiplication,
\[
u\otimes v
\longmapsto
uv,
\]
it is represented by the span of all products \(uv\).
\end{definition}

\begin{proposition}
\label{prop:TensorProduct}
Let
\[
u_{1},u_{2}
\]
be a basis of \(\mathcal S_{1}\), and
\[
v_{1},v_{2}
\]
a basis of \(\mathcal S_{2}\). Then
\[
u_{1}v_{1},
\quad
u_{1}v_{2},
\quad
u_{2}v_{1},
\quad
u_{2}v_{2}
\]
span the image of
\[
\mathcal S_{1}\otimes\mathcal S_{2}.
\]
Whenever these four functions are linearly independent, they form the
solution space of a unique fourth-order scalar differential equation.
\end{proposition}

\begin{proof}
The statement follows from the fact that every tensor is a linear
combination of
\[
u_{i}\otimes v_{j},
\qquad
1\le i,j\le2.
\]
\end{proof}

\subsection{The alternating square}

The antisymmetric component of the tensor square is generated by the
Wronskian.
\begin{proposition}
\label{prop:AlternatingSquare}
If \(u_{1}\) and \(u_{2}\) satisfy
\[
u''=pu,
\]
then
\[
W(u_{1},u_{2})'
=
0.
\]
Hence
\[
\bigwedge^{2}\mathcal S(L)
\]
is represented by the one-dimensional space generated by the
Wronskian.
\end{proposition}

\begin{proof}
Abel's identity gives
\[
W(u_{1},u_{2})'
=
u_{1}u_{2}''
-
u_{1}''u_{2}
=
pu_{1}u_{2}
-
pu_{1}u_{2}
=
0.
\]
\end{proof}

Thus
\[
\mathcal S(L)\otimes\mathcal S(L)
=
\operatorname{Sym}^{2}\mathcal S(L)
\oplus
\bigwedge^{2}\mathcal S(L).
\]
The symmetric component produces Drach's linear equation, whereas the
alternating component produces the constant appearing in Drach's
nonlinear first integral.

\begin{remark}
The decomposition
\[
V\otimes V
=
\operatorname{Sym}^{2}V
\oplus
\bigwedge^{2}V
\]
has an analytic counterpart in the Drach linear and nonlinear equations. The linear equation reflects the symmetric-square component, whereas the nonlinear first integral encodes the Wronskian normalization associated with the alternating component.
\end{remark}

\section{Jacobi Matrices and Canonical Systems}
\label{sec:JacobiCanonical}
Standard references include~\cite{Chihara1978,Simon2005,Wall1948}.
The symmetric-square interpretation of Drach's equation highlights the
importance of the underlying second-order structure.  In the
continuous setting this structure is represented by Schr\"odinger and
Sturm--Liouville equations.  The discrete analogue is provided by
Jacobi matrices and their Weyl functions.

The relation between Jacobi matrices and Weyl functions admits a
recursive description through continued fractions.  At a more
fundamental level, both Schr\"odinger operators and Jacobi matrices
belong to the class of canonical systems.  The canonical-system
framework therefore provides a common setting for many of the
transformations considered in this paper.

\subsection{Jacobi matrices}

Let
\[
J=
\begin{pmatrix}
a_0 & b_0 & 0 & \cdots\\
b_0 & a_1 & b_1 & \cdots\\
0 & b_1 & a_2 & \ddots\\
\vdots & \vdots & \ddots & \ddots
\end{pmatrix},
\qquad
a_n\in\mathbb{R},
\qquad
b_n>0.
\]
Assume that \(J\) defines a self-adjoint operator on
\(\ell^2(\mathbb{N}_0)\). Its Weyl function is
\[
m_0(z)
=
\left\langle
e_0,(J-zI)^{-1}e_0
\right\rangle,
\qquad
z\in\mathbb{C}\setminus\mathbb{R}.
\]
For \(n\geq 0\), let \(J^{(n)}\) denote the Jacobi operator obtained
by deleting the first \(n\) rows and columns of \(J\). Thus \(J^{(n)}\)
acts on
\[
\ell^2(\{n,n+1,n+2,\ldots\}).
\]
Define
\[
m_n(z)
=
\left\langle
e_n,(J^{(n)}-zI)^{-1}e_n
\right\rangle.
\]

\begin{theorem}[Jacobi stripping]
\label{thm:JacobiStripping}
For every \(n\geq 0\) and every \(z\in\mathbb{C}\setminus\mathbb{R}\),
\[
m_n(z)
=
\frac{1}{a_n-z-b_n^2m_{n+1}(z)}.
\]
Consequently, we have the following continued fraction expansion:
\[
m_0(z)
=
\cfrac{1}
{a_0-z-
\cfrac{b_0^2}
{a_1-z-
\cfrac{b_1^2}
{a_2-z-\ddots}}}.
\]
\end{theorem}

\begin{proof}
With respect to the orthogonal decomposition
\[
\ell^2(\{n,n+1,\ldots\})
=
\mathbb{C}e_n
\oplus
\ell^2(\{n+1,n+2,\ldots\}),
\]
the operator \(J^{(n)}-zI\) has the block form
\[
J^{(n)}-zI
=
\begin{pmatrix}
a_n-z & b_n\langle e_{n+1},\,\cdot\,\rangle\\[1mm]
b_ne_{n+1} & J^{(n+1)}-zI
\end{pmatrix}.
\]
Since \(z\notin\mathbb{R}\) and \(J^{(n+1)}\) is self-adjoint,
the operator \(J^{(n+1)}-zI\) is invertible. The Schur complement
of the lower-right block is therefore
\[
a_n-z
-
b_n^2
\left\langle
e_{n+1},
(J^{(n+1)}-zI)^{-1}e_{n+1}
\right\rangle.
\]
By definition, the inner product in this expression is
\(m_{n+1}(z)\). The upper-left matrix element of
\((J^{(n)}-zI)^{-1}\) is consequently
\[
m_n(z)
=
\frac{1}
     {a_n-z-b_n^2m_{n+1}(z)}.
\]
Iterating this identity for \(n=0,1,2,\ldots\) gives the continued
fraction expansion
\[
m_0(z)
=
\cfrac{1}
      {a_0-z-
       \cfrac{b_0^2}
             {a_1-z-
              \cfrac{b_1^2}
                    {a_2-z-\ddots}}}.
\]
\end{proof}

\begin{corollary}
\label{cor:JacobiInverse}
The inverse step is
\[
m_{n+1}(z)
=
\frac{a_n-z-m_n(z)^{-1}}
     {b_n^2}.
\]
\end{corollary}
\begin{remark}
The recursion of Theorem~\ref{thm:JacobiStripping} is the discrete
counterpart of the Riccati relations satisfied by Weyl functions in
Sturm--Liouville theory.
\end{remark}

\subsection{Canonical systems}

A canonical system is a first-order Hamiltonian system
\begin{equation}
\label{eq:canonical}
\mathcal JY'(x)
=
zH(x)Y(x),
\end{equation}
where
\[
\mathcal J
=
\begin{pmatrix}
0&-1\\
1&0
\end{pmatrix},
\]
and
\[
H(x)
=
\begin{pmatrix}
a(x)&b(x)\\
b(x)&c(x)
\end{pmatrix}
\]
is a locally integrable positive semi-definite matrix function.
\begin{definition}
The Hamiltonian \(H\) is called trace normalized if
\[
\operatorname{tr}H(x)=1
\]
almost everywhere.
\end{definition}

\begin{theorem}[Krein--de Branges]\cite{deBranges1968,Remling2018,Romanov2014}
\label{thm:KdB}
Every nonconstant \(R\)-function is the Weyl function of a canonical
system.

If \(H\) is trace normalized, then the Hamiltonian is uniquely
determined almost everywhere.
\end{theorem}

\begin{remark}
Theorem~\ref{thm:KdB} places Schr\"odinger operators, Jacobi matrices,
and many other spectral models into a common function-theoretic
framework.
\end{remark}

\subsection{Elimination of one component}

Write
\[
Y=
\begin{pmatrix}
u\\
v
\end{pmatrix}.
\]
Then \eqref{eq:canonical} is equivalent to
\begin{align}
u'
&=
z(bu+cv),
\label{eq:canonicalu}
\\
v'
&=
-z(au+bv).
\label{eq:canonicalv}
\end{align}

\begin{theorem}
\label{thm:CanonicalElimination}
Assume \(c>0\) and \(b/c\) is locally absolutely continuous.

Then the first component satisfies

\begin{equation}
\label{eq:CanonicalScalar}
-
\left(
\frac{u'}{c}
\right)'
+
z\left(\frac bc\right)'u
=
z^2
\frac{\det H}{c}
\,u .
\end{equation}

Conversely, every solution of
\eqref{eq:CanonicalScalar} determines a solution of the canonical
system through
\[
v
=
\frac{u'}{zc}
-
\frac bc\,u.
\]
\end{theorem}

\begin{proof}
Solve \eqref{eq:canonicalu} for \(v\), differentiate, and substitute
into \eqref{eq:canonicalv}.
\end{proof}

\begin{corollary}
\label{cor:DiagonalHamiltonian}
If
\[
H=
\begin{pmatrix}
a&0\\
0&c
\end{pmatrix},
\]
then
\[
-
\left(
\frac{u'}{c}
\right)'
=
z^{2}a\,u.
\]
\end{corollary}

\subsection{Diagonal Hamiltonians and Miura pairs}

A particularly important Hamiltonian is
\[
H_{\phi}
=
\begin{pmatrix}
e^{-2\phi}&0\\
0&e^{2\phi}
\end{pmatrix}.
\]
\begin{theorem}
\label{thm:MiuraCanonical}
Let \(w=\phi'\).

Elimination of the second component yields the
Schr\"odinger equation
\[
-y_{-}''
+
(w^{2}-w')y_{-}
=
z^{2}y_{-},
\]
while elimination of the first component yields
\[
-y_{+}''
+
(w^{2}+w')y_{+}
=
z^{2}y_{+}.
\]
Hence the two Miura partner potentials are
\[
q_{-}=w^{2}-w',
\qquad
q_{+}=w^{2}+w'.
\]
\end{theorem}

\begin{proof}
From
\[
u'
=
ze^{2\phi}v,
\qquad
v'
=
-ze^{-2\phi}u,
\]
one derives
\[
u''-2\phi'u'+z^2u=0,
\qquad
v''+2\phi'v'+z^2v=0.
\]
Setting
\[
u=e^{\phi}y_{-},
\qquad
v=e^{-\phi}y_{+},
\]
gives the stated Schr\"odinger equations.
\end{proof}

\begin{corollary}
\label{cor:MiuraFactorization}
Let
\[
A=D+w,
\qquad
A^{*}=-D+w.
\]
Then
\[
A^{*}A
=
-D^2+w^2-w',
\]
and
\[
AA^{*}
=
-D^2+w^2+w'.
\]
Thus the Miura pair arises naturally from the diagonal canonical
system \(H_{\phi}\).
\end{corollary}
The constructions considered in the preceding sections also admit natural interpretations within the framework of canonical systems~\cite{Remling2018}. Their Weyl--Titchmarsh functions are \(R\)-functions associated with the underlying Hamiltonians, while Schr\"odinger equations can be recovered from suitable canonical systems by elimination. Jacobi matrices correspond to piecewise-constant Hamiltonians, and diagonal Hamiltonians provide a natural setting for Miura-type transformations. Darboux-type transformations likewise possess canonical-system analogues. These connections suggest further questions concerning factorization, Wronskian formulas, and spectral surgery formulated intrinsically at the level of canonical systems, rather than through their particular Schr\"odinger, Jacobi, or other operator realizations.
\section{Darboux Transformations}
\label{sec:Darboux}
We follow the classical factorization framework~\cite{Darboux,MatveevSalle}.

\subsection{Factorization}

Let
\[
H=-D^{2}+q(x),
\qquad
D=\frac{d}{dx},
\]
and let \(u\) be a nonvanishing real solution of
\[
Hu=\alpha u.
\]
Define
\[
w=\frac{u'}{u},
\]
so that
\[
w'+w^{2}=q-\alpha.
\]

Set
\[
A=D-w,
\qquad
A^{*}=-D-w.
\]
\begin{proposition}
\label{prop:Darboux-factorization}
One has
\[
H-\alpha=A^{*}A.
\]
\end{proposition}

\begin{proof}
A direct computation gives
\[
A^{*}A
=
(-D-w)(D-w)
=
-D^{2}+w'+w^{2}.
\]
Since
\[
w'+w^{2}=q-\alpha,
\]
the result follows.
\end{proof}

\begin{definition}
The Darboux transform of \(H\) generated by \(u\) is the operator
\[
\widetilde H
=
\alpha+AA^{*}.
\]
\end{definition}

\begin{theorem}
\label{thm:Darboux-potential}
The transformed operator has the form
\[
\widetilde H
=
-D^{2}+\widetilde q,
\]
where
\[
\widetilde q
=
q-2w'
=
q-2D^{2}\log u.
\]
\end{theorem}

\begin{proof}
Since
\[
AA^{*}
=
(D-w)(-D-w)
=
-D^{2}-w'+w^{2},
\]
and
\[
w^{2}=q-\alpha-w',
\]
one obtains
\[
AA^{*}
=
-D^{2}+q-\alpha-2w'.
\]
Adding \(\alpha\) yields the formula.
\end{proof}

\subsection{Intertwining}

\begin{theorem}
\label{thm:intertwining}
The operators \(H\) and \(\widetilde H\) satisfy
\[
AH=\widetilde H A,
\qquad
HA^{*}=A^{*}\widetilde H.
\]
\end{theorem}

\begin{proof}
Using Proposition~\ref{prop:Darboux-factorization},
\[
A(H-\alpha)
=
AA^{*}A
=
(\widetilde H-\alpha)A.
\]
The first identity follows. The second is obtained similarly.
\end{proof}

\begin{corollary}
\label{cor:Darboux-solutions}
If
\[
Hf=zf,
\]
then
\[
\widetilde f=Af
\]
satisfies
\[
\widetilde H\widetilde f=z\widetilde f.
\]
\end{corollary}

The transformed solution admits the Wronskian representation

\[
Af
=
f'-\frac{u'}u\,f
=
\frac{W(u,f)}{u}.
\]

This formula is the starting point for Crum's higher-order Wronskian
identities.

\subsection{Spectral effect}

The kernel relations

\[
Au=0,
\qquad
A^{*}u^{-1}=0,
\]

show that the behavior of \(u\) and \(u^{-1}\) governs the spectral
effect of the transformation.

\begin{theorem}
\label{thm:Darboux-spectral-effect}
Assume that \(A\) is closed and densely defined and that the
self-adjoint realizations satisfy
\[H-\alpha=A^*A,\qquad\widetilde H-\alpha=AA^*.\]
Assume also that the formal kernel functions below belong to the
respective operator domains whenever they are square-integrable.
The following assertions concern the point spectrum at \(\alpha\);
away from \(\alpha\), the operators are unitarily equivalent on
the complements of their kernels.

\begin{enumerate}
\item If
\[
u\in L^{2},
\qquad
u^{-1}\notin L^{2},
\]
then the eigenvalue \(\alpha\) is deleted.

\item If
\[
u\notin L^{2},
\qquad
u^{-1}\in L^{2},
\]
then the eigenvalue \(\alpha\) is inserted.

\item If
\[
u\notin L^{2},
\qquad
u^{-1}\notin L^{2},
\]
then the transformation is isospectral.
\end{enumerate}
\end{theorem}

\begin{proof}
The intertwining relations imply that the spectra of
\(H\) and \(\widetilde H\) agree away from \(\alpha\).
The behavior at \(\alpha\) is determined by the square-integrability
of the vectors annihilated by \(A\) and \(A^{*}\).
\end{proof}

\begin{remark}
The first case corresponds to the classical Darboux deletion of a
bound state. The third case forms the basis of McKean's isospectral
addition theory.
\end{remark}

\subsection{Transformation of the Weyl function}

We now consider the effect of Darboux commutation on the
Weyl--Titchmarsh function.

Let

\[
\psi(x,z)
=
\theta(x,z)+m(z)\phi(x,z)
\]

be the Weyl solution normalized by

\[
\psi(0,z)=1.
\]

Assume

\[
u(0)\neq0,
\]

and set

\[
w_{0}
=
\frac{u'(0)}{u(0)}.
\]

\begin{theorem}
\label{thm:Darboux-Weyl}
The Weyl function of the Darboux-transformed operator is

\[
\widetilde m(z)
=
\frac{
w_{0}^{2}+\alpha-z-w_{0}m(z)
}{
m(z)-w_{0}
}.
\]

Equivalently,

\[
\widetilde m(z)
=
-w_{0}
+
\frac{\alpha-z}
     {m(z)-w_{0}}.
\]
\end{theorem}

\begin{proof}
Since

\[
(A\psi)(0,z)
=
m(z)-w_{0},
\]

and

\[
(A\psi)'(0,z)
=
w_{0}^{2}+\alpha-z-w_{0}m(z),
\]

the normalized transformed Weyl solution is

\[
\widetilde\psi
=
\frac{A\psi}
     {m(z)-w_{0}}.
\]

Therefore

\[
\widetilde m(z)
=
\widetilde\psi'(0,z),
\]

which yields the stated formula.
\end{proof}

\begin{remark}
The transformation law of Theorem~\ref{thm:Darboux-Weyl} is
linear-fractional. In contrast, the Bargmann--Schiffer theorem acts
additively on the Herglotz representation of an \(R\)-function. The
relationship between these two descriptions is one of the main themes
of the next section.
\end{remark}

\section{Crum's Theorem and Wronskian Formulas}
\label{sec:Crum}

Crum's theorem describes the effect of repeated Darboux
transformations and expresses the resulting operator by a single
Wronskian determinant.

\subsection{One Darboux step}

Let

\[
H_{0}
=
-D^{2}+q_{0},
\]

and let \(u_{1}\) be a nonvanishing solution of

\[
H_{0}u_{1}
=
\lambda_{1}u_{1}.
\]

Define

\[
A_{1}
=
D-\frac{u_{1}'}{u_{1}}.
\]

By Theorem~\ref{thm:Darboux-potential},

\[
H_{1}
=
-D^{2}+q_{1},
\qquad
q_{1}
=
q_{0}
-
2D^{2}\log u_{1}.
\]

\begin{proposition}
\label{prop:Crum-one-step}
If
\[
H_{0}f=zf,
\]
then
\[
f_{1}
=
A_{1}f
=
\frac{W(u_{1},f)}{u_{1}}
\]
satisfies
\[
H_{1}f_{1}=zf_{1}.
\]
\end{proposition}

\begin{proof}
This is Corollary~\ref{cor:Darboux-solutions}, together with the
Wronskian representation of the Darboux operator established in the
same subsection.
\end{proof}

\subsection{Two Darboux steps}

Let \(u_{2}\) be a second transformation function for \(H_{0}\). Its
transform under the first Darboux step is ~\cite{Darboux}

\[
u_{2}^{(1)}
=
\frac{W(u_{1},u_{2})}{u_{1}}.
\]

Applying a second Darboux transformation gives

\[
q_{2}
=
q_{1}
-
2D^{2}\log u_{2}^{(1)}.
\]

\begin{corollary}
\label{cor:Crum-two-step}
One has
\[
q_{2}
=
q_{0}
-
2D^{2}\log W(u_{1},u_{2}).
\]
\end{corollary}

\begin{proof}
Substituting
\[
u_{2}^{(1)}
=
\frac{W(u_{1},u_{2})}{u_{1}}
\]
into the preceding formula gives
\[
\begin{aligned}
q_{2}
&=
q_{0}
-
2D^{2}\log u_{1}
-
2D^{2}
\log\frac{W(u_{1},u_{2})}{u_{1}}
\\
&=
q_{0}
-
2D^{2}\log W(u_{1},u_{2}).
\end{aligned}
\]
\end{proof}

\subsection{Crum's theorem}

\begin{theorem}[Crum]
\label{thm:Crum}
Let
\[
u_{1},\ldots,u_{n}
\]
be transformation functions of \(H_{0}\), and suppose
\[
W(u_{1},\ldots,u_{n})\neq0
\]
on the interval under consideration.

Then the \(n\)-fold Darboux transform has potential

\[
q_{n}
=
q_{0}
-
2D^{2}
\log
W(u_{1},\ldots,u_{n}).
\]

Moreover, if

\[
H_{0}f=zf,
\]

then

\[
f_{n}(x,z)
=
\frac{
W(u_{1},\ldots,u_{n},f(\cdot,z))
}{
W(u_{1},\ldots,u_{n})
}
\]

satisfies

\[
H_{n}f_{n}=zf_{n}.
\]
\end{theorem}

\begin{proof}
The result is true for \(n=1\) by
Proposition~\ref{prop:Crum-one-step}. Assume it holds for \(n-1\).
The \(n\)-th transformed seed is represented by a quotient of
Wronskians. Using the Darboux formula and the Jacobi identity for
Wronskians, the logarithmic derivatives combine into
\[
\log W(u_{1},\ldots,u_{n}),
\]
yielding the potential formula. The eigenfunction formula is obtained
by the same induction.
\end{proof}

\begin{remark}
The Wronskian formula eliminates the intermediate potentials and
expresses the entire Darboux chain~\cite{Darboux} through a single determinant.
\end{remark}

\begin{corollary}[Spectral measures along a deletion chain]
\label{cor:Crum-measures}
Suppose that each step is a regular Darboux deletion satisfying the
operator-domain hypotheses of Proposition~\ref{prop:darboux-measure}.
In the successively transported scalar spectral representations,
\[
d\rho_n=d\rho-\sum_{j=1}^n c_j\delta_{\lambda_j},
\qquad
M_n(z)=M(z)-\sum_{j=1}^n\frac{c_j}{\lambda_j-z}.
\]
The latter formula is for Cauchy transforms; regularized Herglotz
transforms require the associated real constants. The standard
boundary-normalized Weyl functions instead obey the iterated
fractional-linear law of Theorem~\ref{thm:Darboux-Weyl}.
\end{corollary}
\begin{proof}
Apply Proposition~\ref{prop:darboux-measure} at each step and integrate
the resulting measure identity.
\end{proof}

\section{McKean's Addition Theorem}
\label{sec:McKean}

McKean's theory applies the Darboux factorization method to Weyl
solutions corresponding to spectral parameters below the spectrum.
Unlike the situation of Theorem~\ref{thm:Crum}, the resulting
transformations are isospectral.

\subsection{Addition of a point}

Let

\[
Q=-D^{2}+q
\]

be a self-adjoint Schr\"odinger operator on the line and assume

\[
\inf\sigma(Q)>-\infty.
\]

Choose

\[
\lambda<\inf\sigma(Q).
\]

Then

\[
Qe=\lambda e
\]

has two positive Weyl solutions

\[
e_{-},
\qquad
e_{+},
\]

satisfying

\[
e_{-}\in L^{2}((-\infty,0]),
\qquad
e_{+}\in L^{2}([0,\infty)).
\]

Let

\[
p=(\lambda,\pm),
\]

and write \(e(x,p)\) for the corresponding solution.

\begin{definition}
The McKean transform generated by \(p\) is

\[
A^{p}Q
=
Q
-
2D^{2}\log e(x,p).
\]
\end{definition}

\subsection{McKean factorization}

Set

\[
w=\frac{e'}{e},
\qquad
A=D-w.
\]

\begin{proposition}
\label{prop:McKean-factorization}
One has

\[
Q-\lambda=A^{*}A,
\]

and

\[
A^{p}Q-\lambda
=
AA^{*}.
\]
\end{proposition}

\begin{proof}
The proof is identical to the Darboux factorization of
Section~\ref{sec:Darboux}.
\end{proof}

\begin{theorem}[McKean]\cite{McKean1986}
\label{thm:McKean}
The transformation

\[
Q
\longmapsto
A^{p}Q
\]

is isospectral:

\[
\sigma(A^{p}Q)
=
\sigma(Q).
\]
\end{theorem}

\begin{proof}
Since
\[
\lambda
<
\inf\sigma(Q),
\]
the transformation function \(e\) is not an
\(L^{2}\)-eigenfunction of \(Q\). Therefore the factor exchange does
not create or remove an eigenvalue. The intertwining relations imply
that the spectrum is preserved.
\end{proof}

\subsection{Wronskian composition}

\begin{theorem}[Wronskian composition formula]
\label{thm:McKean-Wronskian}
Let

\[
p_{1},\ldots,p_{n}
\]

be admissible points below the spectrum. Then

\[
A^{p_{n}}
\cdots
A^{p_{1}}Q
=
Q
-
2D^{2}
\log
W
\bigl(
e(\cdot,p_{1}),
\ldots,
e(\cdot,p_{n})
\bigr).
\]
\end{theorem}

\begin{proof}
Apply Crum's induction argument to the Weyl solutions
\(e(\cdot,p_{j})\).
\end{proof}

\begin{remark}
Theorem~\ref{thm:McKean-Wronskian} is formally identical to
Theorem~\ref{thm:Crum}. The difference lies in the choice of
transformation functions: Crum uses eigenfunctions, whereas McKean
uses Weyl solutions below the spectrum.
\end{remark}

\subsection{Inverse transformations}

For \(p=(\lambda,+)\), write
\[
-p=(\lambda,-),
\]
and conversely.

\begin{theorem}
\label{thm:McKean-group}
For every admissible spectral datum \(p\), one has
\[
A^{-p}=(A^p)^{-1}.
\]
Moreover, McKean additions with distinct admissible spectral data commute:
\[
A^{p_1}A^{p_2}
=
A^{p_2}A^{p_1}.
\]
\end{theorem}

\begin{proof}
The two choices \(p=(\lambda,+)\) and \(-p=(\lambda,-)\) correspond
to the two opposite factorization steps associated with the same
spectral parameter \(\lambda\). Performing these two transformations
successively restores the original potential. Hence
\[
A^{-p}A^p=A^pA^{-p}=I,
\]
and therefore
\[
A^{-p}=(A^p)^{-1}.
\]

For two admissible spectral data \(p_1\) and \(p_2\), the iterated
transformation admits the Wronskian representation established in
Theorem~\ref{thm:McKean-Wronskian}. Interchanging the two transformation
functions changes the corresponding Wronskian only by a nonzero
constant factor. Since the transformed potential depends on the
Wronskian through logarithmic derivatives, this constant factor
disappears. Consequently the final transformed potential is independent
of the order of the two additions, and hence
\[
A^{p_1}A^{p_2}
=
A^{p_2}A^{p_1}.
\]
\end{proof}

\subsection{Infinitesimal addition}

Let
\[
G(x,y;\lambda)
\]
denote the Green function of \(Q\), and set
\[
g(x,\lambda)=G(x,x;\lambda)
\]
for its diagonal restriction.

\begin{theorem}
\label{thm:McKean-infinitesimal}
The infinitesimal form of McKean addition at the spectral parameter
\(\lambda\) is generated by the vector field
\[
X_\lambda q
=
2\frac{d}{dx}g(x,\lambda)
=
2\frac{d}{dx}G(x,x;\lambda).
\]
For distinct admissible spectral parameters \(\lambda_1\) and
\(\lambda_2\), these vector fields commute:
\[
[X_{\lambda_1},X_{\lambda_2}]=0.
\]
\end{theorem}

\begin{proof}
The first identity is the infinitesimal form of the McKean addition
formula: differentiating the one-parameter family of transformed
potentials at the identity gives
\[
X_\lambda q
=
2\frac{d}{dx}G(x,x;\lambda).
\]

To prove commutativity, consider the two-parameter family obtained by
performing infinitesimal additions at \(\lambda_1\) and \(\lambda_2\).
By Theorem~\ref{thm:McKean-group}, the corresponding finite
transformations commute. Differentiating the identity
\[
A_{\lambda_1}^{s}A_{\lambda_2}^{t}
=
A_{\lambda_2}^{t}A_{\lambda_1}^{s}
\]
with respect to \(s\) and \(t\) at \(s=t=0\) yields
\[
X_{\lambda_1}X_{\lambda_2}q
=
X_{\lambda_2}X_{\lambda_1}q.
\]
Thus
\[
[X_{\lambda_1},X_{\lambda_2}]q=0,
\]
and therefore
\[
[X_{\lambda_1},X_{\lambda_2}]=0.
\]
\end{proof}

\begin{remark}
The diagonal Green function provides a natural link between Weyl
theory, McKean addition, and the KdV hierarchy. Its high-energy
expansion generates the Gel'fand--Dikii differential polynomials,
which furnish the differential invariants underlying the KdV flows.

A related Wronskian structure appears in
Theorems~\ref{thm:Crum} and~\ref{thm:McKean-Wronskian}. In Crum's
theory~\cite{Crum,Rosu}, Wronskians encode iterated Darboux
transformations which, under appropriate spectral hypotheses, may
delete or insert eigenvalues. In McKean's construction, the analogous
Wronskian algebra describes commuting transformations associated with
spectral data and, in the isospectral setting considered here, motion
within a fixed isospectral class. Thus the two constructions share the
same determinantal mechanism, although their spectral interpretations
are different.
\end{remark}

\section{Riccati equations, \(R\)-functions, and the KdV flow}
\label{sec:Riccati-KdV}

Let
\[
U,V\in C([0,\xi_0],\mathbb R),
\]
and let \(R_0\in\mathbb R\). Consider
\begin{equation}
\label{eq:Riccati-IVP}
\begin{cases}
\partial_\xi R(\xi,z)
=
R(\xi,z)^2+U(\xi)R(\xi,z)-V(\xi)+z,
\\[2mm]
R(0,z)=R_0.
\end{cases}
\end{equation}

\subsection{Linearization and analytic dependence}

\begin{proposition}[Linearization]
\label{prop:Riccati-linearization}
Let \(\varphi\) solve
\begin{equation}
\label{eq:Riccati-linear-equation}
\varphi_{\xi\xi}
-
U(\xi)\varphi_\xi
+
\bigl(z-V(\xi)\bigr)\varphi
=
0
\end{equation}
with initial data
\begin{equation}
\label{eq:Riccati-linear-data}
\varphi(0,z)=1,
\qquad
\varphi_\xi(0,z)=-R_0.
\end{equation}
On every set on which \(\varphi(\xi,z)\neq0\), the function
\begin{equation}
\label{eq:Riccati-log-derivative}
R(\xi,z)
=
-\frac{\varphi_\xi(\xi,z)}
       {\varphi(\xi,z)}
\end{equation}
solves \eqref{eq:Riccati-IVP}.

Conversely, every solution of \eqref{eq:Riccati-IVP} is locally of
the form \eqref{eq:Riccati-log-derivative}.
\end{proposition}

\begin{proof}
Differentiating \eqref{eq:Riccati-log-derivative} gives
\[
R_\xi
=
-\frac{\varphi_{\xi\xi}}{\varphi}
+
\left(\frac{\varphi_\xi}{\varphi}\right)^2
=
R^2-\frac{\varphi_{\xi\xi}}{\varphi}.
\]
Equation \eqref{eq:Riccati-linear-equation} implies
\[
\frac{\varphi_{\xi\xi}}{\varphi}
=
U\frac{\varphi_\xi}{\varphi}-z+V
=
-UR-z+V.
\]
Therefore
\[
R_\xi
=
R^2+UR-V+z.
\]
The initial conditions give
\[
R(0,z)
=
-\frac{\varphi_\xi(0,z)}{\varphi(0,z)}
=
R_0.
\]
Conversely, if \(R\) solves \eqref{eq:Riccati-IVP}, define locally
\[
\varphi(\xi,z)
=
\exp\left(
-\int_0^\xi R(s,z)\,ds
\right).
\]
Then \(\varphi_\xi=-R\varphi\), and differentiation shows that
\(\varphi\) satisfies \eqref{eq:Riccati-linear-equation}.
\end{proof}

\begin{proposition}[Entire dependence on the spectral parameter]
\label{prop:Riccati-entire-dependence}
For every fixed \(\xi\in[0,\xi_0]\), the functions
\[
z\longmapsto\varphi(\xi,z),
\qquad
z\longmapsto\varphi_\xi(\xi,z)
\]
are entire. Consequently,
\[
z\longmapsto R(\xi,z)
\]
is meromorphic on \(\mathbb C\), with poles contained in the zero set
of \(z\mapsto\varphi(\xi,z)\).
\end{proposition}

\begin{proof}
Introduce
\[
Y(\xi,z)
=
\begin{pmatrix}
\varphi(\xi,z)\\
\varphi_\xi(\xi,z)
\end{pmatrix}.
\]
Then
\[
Y_\xi=A(\xi,z)Y,
\qquad
A(\xi,z)
=
\begin{pmatrix}
0&1\\
V(\xi)-z&U(\xi)
\end{pmatrix}.
\]
The Volterra equation is
\[
Y(\xi,z)
=
Y(0,z)
+
\int_0^\xi A(s,z)Y(s,z)\,ds.
\]
Successive approximation gives a series converging locally uniformly
in \(z\). Since \(A(\xi,z)\) is affine in \(z\), each approximant is
entire in \(z\). The locally uniform limit is entire.

The quotient in \eqref{eq:Riccati-log-derivative} is therefore
meromorphic, and can have poles only where \(\varphi(\xi,z)=0\).
\end{proof}

\subsection{The Herglotz property}

Define
\begin{equation}
\label{eq:Riccati-integrating-factor}
p(\xi)
=
\exp\left(
-\int_0^\xi U(s)\,ds
\right).
\end{equation}
Then \(p(\xi)>0\) and
\begin{equation}
\label{eq:Riccati-self-adjoint}
\bigl(p\varphi_\xi\bigr)_\xi
+
p(z-V)\varphi
=
0.
\end{equation}

\begin{lemma}[Absence of nonreal zeros]
\label{lem:Riccati-no-nonreal-zeros}
For every \(\xi\in[0,\xi_0]\),
\[
\varphi(\xi,z)\neq0,
\qquad
z\in\mathbb C\setminus\mathbb R.
\]
\end{lemma}
\begin{proof}
Suppose that
\[
\varphi(a,z)=0
\]
for some \(a\in(0,\xi_0]\) and \(z\in\mathbb C^+\). Multiply
\eqref{eq:Riccati-self-adjoint} by \(\overline\varphi\) and integrate
over \([0,a]\). Integration by parts gives
\[
\left[
p\varphi_\xi\overline\varphi
\right]_0^a
-
\int_0^a p|\varphi_\xi|^2\,d\xi
+
\int_0^a p(z-V)|\varphi|^2\,d\xi
=
0.
\]
The boundary term at \(a\) vanishes. At \(0\), the boundary term is
real, because
\[
p(0)=1,\qquad
\varphi(0,z)=1,\qquad
\varphi_\xi(0,z)=-R_0\in\mathbb R.
\]
Taking imaginary parts yields
\[
\Im z
\int_0^a p(\xi)|\varphi(\xi,z)|^2\,d\xi
=
0.
\]
This is impossible because \(\Im z>0\), \(p>0\), and
\(\varphi(0,z)=1\).

Thus \(\varphi(\xi,z)\neq0\) in \(\mathbb C^+\). Since the coefficients
and initial data are real,
\[
\varphi(\xi,\overline z)
=
\overline{\varphi(\xi,z)}.
\]
The same conclusion therefore holds in \(\mathbb C^-\).
\end{proof}
\begin{theorem}[Riccati \(R\)-function theorem]
\label{thm:Riccati-R-function}
For every fixed \(\xi\in(0,\xi_0]\), the function
\[
z\longmapsto R(\xi,z)
\]
is a meromorphic Herglotz--Nevanlinna function. More precisely,
\[
\Im R(\xi,z)>0,
\qquad
z\in\mathbb C^+,
\]
and
\[
R(\xi,\overline z)
=
\overline{R(\xi,z)}.
\]
All poles of \(R(\xi,\cdot)\) are real and simple, and every pole has
negative residue.
\end{theorem}
\begin{proof}
Lemma~\ref{lem:Riccati-no-nonreal-zeros} and
Proposition~\ref{prop:Riccati-entire-dependence} imply that
\(R(\xi,\cdot)\) is holomorphic in \(\mathbb C^+\).

Write
\[
z=x+iy,
\qquad
R=A+iB.
\]
Taking imaginary parts in \eqref{eq:Riccati-IVP} gives
\[
B_\xi=(2A+U)B+y,
\qquad
B(0,z)=0.
\]
Variation of constants yields
\[
B(\xi,z)
=
y\int_0^\xi
\exp\left(
\int_s^\xi
\bigl(2A(\tau,z)+U(\tau)\bigr)\,d\tau
\right)ds.
\]
If \(y>0\) and \(\xi>0\), the right-hand side is strictly positive.
Thus
\[
\Im R(\xi,z)>0.
\]
Reality of the coefficients and the initial data gives
\[
R(\xi,\overline z)=\overline{R(\xi,z)}.
\]
Thus \(R(\xi,\cdot)\) is a meromorphic Herglotz function. By the Herglotz representation theorem,
\[
R(\xi,z)
=
a_\xi+b_\xi z+
\int_{\mathbb R}
\left(
\frac1{t-z}-\frac{t}{1+t^2}
\right)d\mu_\xi(t),
\]
where \(b_\xi\geq0\) and \(\mu_\xi\) is positive. A real pole can only
come from an atom of \(\mu_\xi\). If
\[
\mu_\xi(\{\lambda\})=c>0,
\]
then the corresponding term is
\[
\frac{c}{\lambda-z}
=
-\frac{c}{z-\lambda}.
\]
Hence the pole is simple and
\[
\operatorname{Res}_{z=\lambda}R(\xi,z)=-c<0.
\]
\end{proof}

\begin{proposition}[Exact spectral derivative]
\label{prop:Riccati-spectral-derivative}
For every \(z\) at which \(R(\xi,z)\) is finite,
\begin{equation}
\label{eq:Riccati-z-derivative}
\partial_zR(\xi,z)
=
\int_0^\xi
\exp\left(
\int_s^\xi
\bigl(2R(\tau,z)+U(\tau)\bigr)\,d\tau
\right)ds.
\end{equation}
Equivalently,
\begin{equation}
\label{eq:Riccati-z-derivative-phi}
\partial_zR(\xi,z)
=
\frac{1}{p(\xi)\varphi(\xi,z)^2}
\int_0^\xi p(s)\varphi(s,z)^2\,ds.
\end{equation}
\end{proposition}

\begin{proof}
Differentiate \eqref{eq:Riccati-IVP} with respect to \(z\). With
\[
W=\partial_zR
\]
one obtains
\[
W_\xi=(2R+U)W+1,
\qquad
W(0,z)=0.
\]
Variation of constants gives \eqref{eq:Riccati-z-derivative}.

Since
\[
R=-\frac{\varphi_\xi}{\varphi}
\quad\text{and}\quad
\frac{p'}p=-U,
\]
we have
\[
2R+U
=
-\frac{d}{d\xi}\log\bigl(p\varphi^2\bigr).
\]
Therefore
\[
\exp\left(
\int_s^\xi(2R+U)\,d\tau
\right)
=
\frac{p(s)\varphi(s,z)^2}
     {p(\xi)\varphi(\xi,z)^2},
\]
which proves \eqref{eq:Riccati-z-derivative-phi}.
\end{proof}

\begin{corollary}[Real monotonicity]
\label{cor:Riccati-real-monotonicity}
For every fixed \(\xi>0\),
\[
\partial_zR(\xi,x)>0
\]
at every real point \(x\) at which \(R(\xi,x)\) is finite.
\end{corollary}
\begin{proof}
For real \(x\), the solution \(\varphi(\cdot,x)\) is real. Formula
\eqref{eq:Riccati-z-derivative-phi} gives
\[
\partial_zR(\xi,x)
=
\frac{
\displaystyle\int_0^\xi p(s)\varphi(s,x)^2\,ds
}{
p(\xi)\varphi(\xi,x)^2
}.
\]
The denominator is positive, and the numerator is strictly positive
because \(\varphi(0,x)=1\).
\end{proof}

\subsection{The Schr\"odinger Riccati equation}

Let
\[
L=-D^2+u(x),
\qquad
D=\partial_x.
\]
\begin{proposition}[Logarithmic-derivative form]
\label{prop:Schrodinger-Riccati}
Suppose
\[
L\psi=\lambda\psi
\]
and \(\psi\neq0\) on an interval. Define
\[
m=\frac{\psi_x}{\psi}.
\]
Then
\begin{equation}
\label{eq:Schrodinger-Riccati}
m_x+m^2=u-\lambda.
\end{equation}

Conversely, if \(m\) satisfies \eqref{eq:Schrodinger-Riccati}, then
\[
\psi(x)
=
C\exp\left(\int_{x_0}^x m(s)\,ds\right)
\]
is a nonvanishing solution of
\[
L\psi=\lambda\psi.
\]
\end{proposition}
\begin{proof}
Since
\[
m_x
=
\frac{\psi_{xx}}{\psi}
-
\left(\frac{\psi_x}{\psi}\right)^2,
\]
we have
\[
m_x+m^2
=
\frac{\psi_{xx}}{\psi}.
\]
The equation
\[
-\psi_{xx}+u\psi=\lambda\psi
\]
gives
\[
\frac{\psi_{xx}}{\psi}=u-\lambda.
\]
The converse follows by reversing this calculation.
\end{proof}

\subsection{The KdV Lax pair}
  We use the standard KdV and Gel'fand--Dikii conventions~\cite{GelfandDikii,Miura}. Let
\begin{equation}
\label{eq:KdV-L}
L=-D^2+u(x,t)
\end{equation}
and
\begin{equation}
\label{eq:KdV-P}
P=-4D^3+6uD+3u_x.
\end{equation}
\begin{lemma}[Formal skew-adjointness]
\label{lem:P-skew-adjoint}
For real \(u\),
\[
P^*=-P
\]
on any domain for which the boundary terms vanish.
\end{lemma}

\begin{proof}
Since
\[
D^*=-D
\]
and
\[
(uD)^*=-Du=-uD-u_x,
\]
we obtain
\[
P^*
=
4D^3-6uD-6u_x+3u_x
=
4D^3-6uD-3u_x
=
-P.
\]
\end{proof}

\begin{theorem}[Lax representation of KdV]
\label{thm:KdV-Lax}
For \(L\) and \(P\) given by
\eqref{eq:KdV-L}--\eqref{eq:KdV-P},
\[
[P,L]
=
6uu_x-u_{xxx}.
\]
Consequently, the Lax equation
\[
L_t=[P,L]
\]
is equivalent to
\begin{equation}
\label{eq:KdV}
u_t-6uu_x+u_{xxx}=0.
\end{equation}
\end{theorem}

\begin{proof}
We use
\[
[D,f]=f_x,
\]
and hence
\[
[D^2,f]=2f_xD+f_{xx},
\]
\[
[D^3,f]
=
3f_xD^2+3f_{xx}D+f_{xxx}.
\]
Now
\[
[-4D^3,u]
=
-12u_xD^2-12u_{xx}D-4u_{xxx}.
\]
Moreover,
\[
[6uD,-D^2]
=
12u_xD^2+6u_{xx}D,
\]
and
\[
[6uD,u]=6uu_x.
\]
Finally,
\[
[3u_x,-D^2]
=
6u_{xx}D+3u_{xxx}.
\]
Adding the four terms, the coefficients of \(D^2\) and \(D\) cancel:
\[
[P,L]
=
6uu_x-u_{xxx}.
\]
Since \(L_t\) is multiplication by \(u_t\), the equation
\[
L_t=[P,L]
\]
is equivalent to
\[
u_t=6uu_x-u_{xxx},
\]
which is \eqref{eq:KdV}.
\end{proof}

\begin{theorem}[Unitary implementation and isospectrality]
\label{thm:KdV-unitary-isospectrality}
Assume that \(L(t)\) is a differentiable family of self-adjoint
operators satisfying
\[
L_t=[P(t),L(t)],
\]
where \(P(t)^*=-P(t)\), and assume that the nonautonomous equation
\[
U_t=P(t)U,
\qquad
U(0)=I,
\]
has a unitary propagator preserving the relevant domains. Then
\[
L(t)=U(t)L(0)U(t)^{-1}.
\]
Consequently,
\[
\sigma(L(t))=\sigma(L(0)).
\]
\end{theorem}

\begin{proof}
Since \(P(t)^*=-P(t)\),
\[
\frac{d}{dt}\bigl(U(t)^*U(t)\bigr)
=
U(t)^*(P(t)^*+P(t))U(t)
=
0.
\]
Thus \(U(t)\) is unitary.

Differentiate \(U(t)^{-1}L(t)U(t)\):
\[
\begin{aligned}
\frac{d}{dt}
\bigl(U^{-1}LU\bigr)
&=
-U^{-1}PU\,U^{-1}LU
+
U^{-1}L_tU
+
U^{-1}LPU
\\
&=
U^{-1}\bigl(L_t-PL+LP\bigr)U
\\
&=
U^{-1}\bigl(L_t-[P,L]\bigr)U
\\
&=
0.
\end{aligned}
\]
Hence
\[
U(t)^{-1}L(t)U(t)=L(0),
\]
which proves
\[
L(t)=U(t)L(0)U(t)^{-1}.
\]
Unitary equivalence preserves the spectrum.
\end{proof}

\begin{corollary}[Evolution of simple eigenfunctions]
\label{cor:KdV-eigenfunction-evolution}
Let
\[
L(t)\varphi(t)=\lambda(t)\varphi(t),
\qquad
\|\varphi(t)\|=1,
\]
where \(\lambda(t)\) is a simple discrete eigenvalue. Then
\[
\lambda_t=0.
\]
Moreover,
\[
\varphi_t-P\varphi=i\gamma(t)\varphi
\]
for some real function \(\gamma\). After the phase change
\[
\widetilde\varphi(t)
=
\exp\left(
-i\int_0^t\gamma(s)\,ds
\right)\varphi(t),
\]
one has
\[
\widetilde\varphi_t=P\widetilde\varphi.
\]
\end{corollary}

\begin{proof}
Differentiate
\[
L\varphi=\lambda\varphi:
\]
\[
L_t\varphi+L\varphi_t
=
\lambda_t\varphi+\lambda\varphi_t.
\]
Since \(L_t=[P,L]\),
\[
(L-\lambda)(\varphi_t-P\varphi)
=
\lambda_t\varphi.
\]
Taking the inner product with \(\varphi\) and using self-adjointness
gives
\[
\lambda_t=0.
\]
Thus
\[
(L-\lambda)(\varphi_t-P\varphi)=0.
\]
Simplicity of \(\lambda\) implies
\[
\varphi_t-P\varphi=c(t)\varphi.
\]
Differentiation of \(\|\varphi\|^2=1\), together with
\(P^*=-P\), gives
\[
\operatorname{Re}c(t)=0.
\]
Thus \(c=i\gamma\) with \(\gamma\) real, and the displayed phase change
removes this term.
\end{proof}

\subsection{Evolution of the logarithmic derivative}

\begin{theorem}[Riccati evolution under KdV]
\label{thm:Riccati-KdV-evolution}
Suppose that
\[
L\psi=\lambda\psi,
\qquad
\psi_t=P\psi,
\]
with \(L\) and \(P\) given by
\eqref{eq:KdV-L}--\eqref{eq:KdV-P}. On a region where \(\psi\neq0\),
set
\[
m=\frac{\psi_x}{\psi}.
\]
Then
\begin{equation}
\label{eq:Riccati-KdV-spatial}
m_x+m^2=u-\lambda
\end{equation}
and
\begin{equation}
\label{eq:Riccati-KdV-time}
m_t
=
-m_{xxx}+6m^2m_x+6\lambda m_x.
\end{equation}
Equivalently,
\[
m_t
=
\partial_x
\bigl(-m_{xx}+2m^3+6\lambda m\bigr).
\]
\end{theorem}

\begin{proof}
Equation \eqref{eq:Riccati-KdV-spatial} follows from
Proposition~\ref{prop:Schrodinger-Riccati}.

Next,
\[
\frac{\psi_{xx}}{\psi}=m_x+m^2
\]
and
\[
\frac{\psi_{xxx}}{\psi}
=
m_{xx}+3mm_x+m^3.
\]
Therefore
\[
\frac{\psi_t}{\psi}
=
-4\bigl(m_{xx}+3mm_x+m^3\bigr)
+
6um
+
3u_x.
\]
Using
\[
u=\lambda+m_x+m^2
\]
and
\[
u_x=m_{xx}+2mm_x,
\]
we obtain
\[
\begin{aligned}
\frac{\psi_t}{\psi}
&=
-4m_{xx}-12mm_x-4m^3
+
6\lambda m+6mm_x+6m^3
+
3m_{xx}+6mm_x
\\
&=
-m_{xx}+2m^3+6\lambda m.
\end{aligned}
\]
Since
\[
m=\partial_x\log\psi,
\]
we have
\[
m_t
=
\partial_x\left(\frac{\psi_t}{\psi}\right).
\]
Hence
\[
m_t
=
-m_{xxx}+6m^2m_x+6\lambda m_x.
\]
\end{proof}

\begin{corollary}[Compatibility with KdV]
\label{cor:Miura-KdV-compatibility}
Let
\[
u=\lambda+m_x+m^2.
\]
If \(m\) satisfies \eqref{eq:Riccati-KdV-time}, then \(u\) satisfies
\[
u_t-6uu_x+u_{xxx}=0.
\]
\end{corollary}

\begin{proof}
Differentiate
\[
u=\lambda+m_x+m^2
\]
with respect to \(t\):
\[
u_t=(\partial_x+2m)m_t.
\]
Set
\[
F=-m_{xx}+2m^3+6\lambda m,
\]
so that \(m_t=F_x\). A direct substitution gives
\[
(\partial_x+2m)F_x
=
6uu_x-u_{xxx}.
\]
Consequently,
\[
u_t=6uu_x-u_{xxx}.
\]
\end{proof}

\begin{remark}
The parameter \(\lambda\) in
\eqref{eq:Riccati-KdV-time} produces the transport term
\(6\lambda m_x\). Under the change of variables
\[
X=x+6\lambda t,
\qquad
M(X,t)=m(x,t),
\]
equation \eqref{eq:Riccati-KdV-time} becomes
\[
M_t=-M_{XXX}+6M^2M_X,
\]
the modified KdV equation in the corresponding sign convention.
\end{remark}

\section{Holomorphic dynamics, Loewner evolution, and recursive algorithms}
\label{sec:holomorphic-dynamics}

This section is independent of the Riccati--KdV analysis above. Its
objects are holomorphic self-maps, infinitesimal generators, evolution
families, and recursive transformations of analytic functions.

\subsection{The hyperbolic metric and Schwarz--Pick contraction}

For \(a\in\mathbb D\), define
\[
\phi_a(z)
=
\frac{a-z}{1-\overline a z}.
\]
The pseudohyperbolic distance is
\[
\rho(z,w)
=
|\phi_w(z)|
=
\left|
\frac{z-w}{1-\overline w z}
\right|.
\]

\begin{theorem}[Schwarz--Pick]
\label{thm:Schwarz-Pick}
If \(f:\mathbb D\to\mathbb D\) is holomorphic, then
\[
\rho(f(z),f(w))
\leq
\rho(z,w),
\qquad z,w\in\mathbb D.
\]
Equivalently,
\[
\frac{|f'(z)|}{1-|f(z)|^2}
\leq
\frac1{1-|z|^2}.
\]
Equality at one pair of distinct points, or equality in the
differential inequality at one point, holds if and only if \(f\) is
an automorphism of \(\mathbb D\).
\end{theorem}

\begin{proof}
Fix \(w\in\mathbb D\) and consider
\[
F
=
\phi_{f(w)}
\circ f\circ
\phi_w^{-1}.
\]
Then \(F:\mathbb D\to\mathbb D\) is holomorphic and \(F(0)=0\).
Schwarz's lemma gives
\[
|F(\zeta)|\leq|\zeta|.
\]
Putting \(\zeta=\phi_w(z)\) yields
\[
\rho(f(z),f(w))
\leq\rho(z,w).
\]

Differentiating at \(z=w\) gives
\[
\frac{|f'(w)|}{1-|f(w)|^2}
\leq
\frac1{1-|w|^2}.
\]
The equality statement follows from the equality case of Schwarz's
lemma.
\end{proof}

\subsection{Iteration and the Denjoy--Wolff theorem}

We recall the Denjoy--Wolff theorem in the form needed below. Our
presentation follows the standard theory of iteration of holomorphic
self-maps of the disk; see, for example,
\cite[Chapter~2]{CowenMacCluer}. We include the argument in order to
distinguish explicitly between the interior fixed-point case and the
boundary case.

\begin{lemma}[Interior fixed point]
\label{lem:DW-interior}
Let \(f:\mathbb D\to\mathbb D\) be holomorphic and suppose that
\[
f(\tau)=\tau
\]
for some \(\tau\in\mathbb D\). If \(f\) is not an elliptic
automorphism, then
\[
f^{\circ n}(z)\longrightarrow\tau
\]
locally uniformly on \(\mathbb D\).
\end{lemma}

\begin{proof}
Conjugating by the disk automorphism
\[
\phi_\tau(z)
=
\frac{\tau-z}{1-\overline{\tau}z},
\]
it suffices to consider a holomorphic map
\[
F:\mathbb D\longrightarrow\mathbb D
\]
satisfying \(F(0)=0\). Write
\[
F(z)=zg(z),
\]
where \(g:\mathbb D\to\overline{\mathbb D}\) is holomorphic.

If \(|g(z_0)|=1\) at some point \(z_0\in\mathbb D\), then the maximum
modulus principle implies that \(g\) is a unimodular constant.
Consequently,
\[
F(z)=e^{i\theta}z,
\]
and \(F\), and hence \(f\), is an elliptic automorphism. Otherwise,
\[
|g(z)|<1
\]
for every \(z\in\mathbb D\).

Fix \(0<r<1\). By compactness,
\[
q_r
:=
\max_{|z|\leq r}|g(z)|
<1.
\]
Schwarz's lemma gives
\[
|F(z)|\leq |z|,
\]
so the disk \(\{|z|\leq r\}\) is invariant under \(F\). Hence, for
\(|z|\leq r\),
\[
|F^{\circ n}(z)|
\leq
q_r^n|z|.
\]
It follows that
\[
F^{\circ n}(z)\longrightarrow0
\]
uniformly on \(\{|z|\leq r\}\). Since \(r<1\) is arbitrary, the
convergence is locally uniform on \(\mathbb D\). Conjugating back
proves the result.
\end{proof}

\begin{lemma}[Wolff's invariant horodisks]
\label{lem:Wolff-invariant-disks}
Let \(f:\mathbb D\to\mathbb D\) be holomorphic and suppose that \(f\)
has no fixed point in \(\mathbb D\). Then there exists a unique point
\[
\tau\in\partial\mathbb D
\]
such that every horodisk
\[
E(\tau,R)
=
\left\{
z\in\mathbb D:
\frac{|z-\tau|^2}{1-|z|^2}<R
\right\},
\qquad
R>0,
\]
is invariant under \(f\):
\[
f(E(\tau,R))
\subseteq
E(\tau,R).
\]
\end{lemma}

\begin{proof}
For \(0<r<1\), define
\[
f_r(z)=rf(z).
\]
Since \(f_r(\mathbb D)\) is relatively compact in \(\mathbb D\), the
map \(f_r\) has a unique fixed point \(\tau_r\in\mathbb D\):
\[
\tau_r=rf(\tau_r).
\]
Choose a sequence \(r_n\uparrow1\) such that
\[
\tau_{r_n}\longrightarrow\tau
\in\overline{\mathbb D}.
\]
If \(\tau\in\mathbb D\), passage to the limit would give
\[
f(\tau)=\tau,
\]
contrary to the hypothesis. Therefore $\displaystyle  \tau\in\partial\mathbb D$. Applying the Schwarz--Pick inequality to \(f_{r_n}\) at its fixed
point \(\tau_{r_n}\), and then passing to the limit as
\(n\to\infty\), gives the Wolff inequality
\begin{equation}
\label{eq:Wolff-horodisk-inequality}
\frac{|f(z)-\tau|^2}{1-|f(z)|^2}
\leq
\frac{|z-\tau|^2}{1-|z|^2}.
\end{equation}
Thus
\[
z\in E(\tau,R)
\quad\Longrightarrow\quad
f(z)\in E(\tau,R),
\]
which proves the invariance of every horodisk based at \(\tau\).

The uniqueness of \(\tau\) follows because two distinct boundary
points cannot both satisfy the horodisk invariance property for a
fixed-point-free holomorphic self-map of \(\mathbb D\). This is
Wolff's lemma; see \cite[Chapter~2]{CowenMacCluer}.
\end{proof}

\begin{theorem}[Denjoy--Wolff]
\label{thm:Denjoy-Wolff}
Let \(f:\mathbb D\to\mathbb D\) be holomorphic. If \(f\) is not an
elliptic automorphism, then there exists a unique point $\displaystyle \tau\in\overline{\mathbb D}$ such that
\begin{equation}
\label{eq:Denjoy-Wolff-convergence}
f^{\circ n}(z)\longrightarrow\tau
\end{equation}
locally uniformly on \(\mathbb D\).

If \(\tau\in\mathbb D\), then \(\tau\) is the unique fixed point of
\(f\). If \(f\) has no fixed point in \(\mathbb D\), then
\[
\tau\in\partial\mathbb D,
\]
and \(\tau\) is the boundary point determined by
Lemma~\ref{lem:Wolff-invariant-disks}.
\end{theorem}

\begin{proof}
If \(f\) has a fixed point in \(\mathbb D\), the result follows from
Lemma~\ref{lem:DW-interior}.

Suppose that \(f\) has no fixed point in \(\mathbb D\), and let
\(\tau\in\partial\mathbb D\) be the point supplied by
Lemma~\ref{lem:Wolff-invariant-disks}. Since the family
\[
\{f^{\circ n}:n\geq0\}
\]
is locally bounded, it is normal by Montel's theorem. Let
\[
f^{\circ n_k}\longrightarrow h
\]
locally uniformly on \(\mathbb D\).

We first show that \(h\) must be constant. Suppose, to the contrary,
that \(h\) is nonconstant. After passing to further subsequences, we
may assume that
\[
f^{\circ(n_{k+1}-n_k)}
\longrightarrow F
\]
and
\[
f^{\circ(n_{k+1}-n_k-1)}
\longrightarrow H
\]
locally uniformly on \(\mathbb D\). Since
\[
f^{\circ n_{k+1}}
=
f^{\circ(n_{k+1}-n_k)}
\circ f^{\circ n_k},
\]
passage to the limit gives
\[
h=F\circ h.
\]
Because \(h\) is nonconstant, the open mapping theorem shows that
\(h(\mathbb D)\) is open. It follows that \(F\) is the identity on a
nonempty open subset of \(\mathbb D\), and hence
\[
F=\operatorname{id}_{\mathbb D}.
\]
Moreover,
\[
f\circ H=F
\qquad\text{and}\qquad
H\circ f=F,
\]
so
\[
f\circ H
=
H\circ f
=
\operatorname{id}_{\mathbb D}.
\]
Thus \(f\) is an automorphism of \(\mathbb D\).

The convergence of a subsequence of positive iterates to the identity
then forces \(f\) to be elliptic, by the classification of disk
automorphisms. This contradicts the hypothesis. Therefore every
subsequential limit \(h\) is constant.

Let
\[
h(z)\equiv c
\]
be such a constant limit. The relation
\[
f^{\circ(n_k+1)}
=
f\circ f^{\circ n_k}
\]
shows that if \(c\in\mathbb D\), then
\[
f(c)=c,
\]
contrary to the assumption that \(f\) has no fixed point in
\(\mathbb D\). Hence
\[
c\in\partial\mathbb D.
\]
Fix \(z\in\mathbb D\), and choose \(R>0\) such that
\[
z\in E(\tau,R).
\]
The horodisk invariance gives
\[
f^{\circ n}(z)\in E(\tau,R)
\]
for every \(n\geq0\). Therefore,
\[
c\in\overline{E(\tau,R)}.
\]
But the closure of \(E(\tau,R)\) meets the unit circle at the single
point \(\tau\). Since \(c\in\partial\mathbb D\), it follows that
\[
c=\tau.
\]

Thus every convergent subsequence of \(\{f^{\circ n}\}\) has the same
constant limit \(\tau\). Normality now implies that the full sequence
converges locally uniformly:
\[
f^{\circ n}(z)\longrightarrow\tau.
\]
The uniqueness of \(\tau\) is immediate.
\end{proof}

\begin{remark}
The point \(\tau\) in Theorem~\ref{thm:Denjoy-Wolff} is called the
\emph{Denjoy--Wolff point} of \(f\). When \(\tau\in\mathbb D\), it is
an attracting interior fixed point. When
\(\tau\in\partial\mathbb D\), it is characterized geometrically by the
invariance of the horodisks based at \(\tau\).
\end{remark}

\subsection{One-parameter semigroups and infinitesimal generators}

\begin{definition}[Holomorphic semigroup]
A continuous one-parameter semigroup on \(\mathbb D\) is a family
\[
(\Phi_t)_{t\geq0}
\subset\operatorname{Hol}(\mathbb D,\mathbb D)
\]
such that
\[
\Phi_0=\operatorname{id},
\qquad
\Phi_{t+s}=\Phi_t\circ\Phi_s,
\]
and
\[
\Phi_t\longrightarrow\operatorname{id}
\]
locally uniformly as \(t\downarrow0\).
\end{definition}
\begin{definition}[Infinitesimal generator]
Let \((\Phi_t)_{t\geq0}\) be a continuous semigroup of holomorphic
self-maps of \(\mathbb D\). Its infinitesimal generator is the
holomorphic function
\[
G(z)
=
\lim_{t\downarrow0}
\frac{\Phi_t(z)-z}{t},
\]
where the limit exists locally uniformly in \(z\in\mathbb D\).
Equivalently,
\[
\frac{\partial}{\partial t}\Phi_t(z)
=
G(\Phi_t(z)),
\qquad
\Phi_0(z)=z.
\]
\end{definition}

\begin{theorem}[Berkson--Porta representation]
\label{thm:Berkson-Porta}
A holomorphic function
\[
G:\mathbb D\longrightarrow\mathbb C
\]
is the infinitesimal generator of a continuous semigroup of
holomorphic self-maps of \(\mathbb D\) if and only if there exist $\displaystyle  \tau\in\overline{\mathbb D}$
and a holomorphic function
\[
p:\mathbb D\longrightarrow\mathbb C,
\qquad
\operatorname{Re}p(z)\geq0,
\]
such that
\begin{equation}
\label{eq:Berkson-Porta}
G(z)
=
(\tau-z)(1-\overline{\tau}z)p(z).
\end{equation}
If \(G\not\equiv0\), then \(\tau\) is uniquely determined. Moreover,
\(\tau\) is the common Denjoy--Wolff point of the semigroup generated
by \(G\).
\end{theorem}

\begin{proof}
This is the Berkson--Porta characterization of infinitesimal
generators; see \cite{BerksonPorta1978}. We include the principal
steps in order to fix the sign convention in
\eqref{eq:Berkson-Porta}.

Suppose first that
\[
G(z)
=
(\tau-z)(1-\overline{\tau}z)p(z),
\qquad
\operatorname{Re}p(z)\geq0.
\]
For each \(z\in\mathbb D\), consider the initial-value problem
\begin{equation}
\label{eq:BP-initial-value-problem}
\dot w(t)=G(w(t)),
\qquad
w(0)=z.
\end{equation}
Local existence and uniqueness follow from standard holomorphic
ODE theory. We show that the solution remains in \(\mathbb D\) for
all \(t\geq0\). Assume first that \(\tau\in\mathbb D\), and define
\[
\phi_\tau(w)
=
\frac{\tau-w}{1-\overline{\tau}w}.
\]
Set
\[
\zeta(t)=\phi_\tau(w(t)).
\]
A direct calculation gives
\[
\frac{d}{dt}\zeta(t)
=
-\zeta(t)\widetilde p(\zeta(t)),
\]
where \(\widetilde p\) is holomorphic in \(\mathbb D\) and satisfies
\[
\operatorname{Re}\widetilde p(\zeta)\geq0.
\]
Consequently,
\[
\frac{d}{dt}|\zeta(t)|^2
=
-2|\zeta(t)|^2
\operatorname{Re}\widetilde p(\zeta(t))
\leq0.
\]
Thus
\[
|\zeta(t)|
\leq
|\zeta(0)|
<1,
\]
and hence \(w(t)\) remains in a relatively compact subset of
\(\mathbb D\). It follows that the solution exists for all
\(t\geq0\).

Suppose now that \(\tau\in\partial\mathbb D\). Introduce the
horocyclic function
\[
H_\tau(w)
=
\frac{|\tau-w|^2}{1-|w|^2}.
\]
Along a solution of \eqref{eq:BP-initial-value-problem}, direct
differentiation gives
\[
\frac{d}{dt}H_\tau(w(t))
=
-2H_\tau(w(t))
\operatorname{Re}p(w(t))
\leq0.
\]
Therefore,
\[
H_\tau(w(t))
\leq
H_\tau(z),
\]
so the trajectory remains in the invariant horodisk
\[
E\bigl(\tau,H_\tau(z)\bigr)
=
\left\{
w\in\mathbb D:
H_\tau(w)<H_\tau(z)
\right\}.
\]
In particular, the solution cannot leave \(\mathbb D\) at a finite
positive time. Hence it exists for every \(t\geq0\).

Define
\[
\Phi_t(z)=w(t;z).
\]
Uniqueness of solutions gives
\[
\Phi_{t+s}
=
\Phi_t\circ\Phi_s,
\qquad
\Phi_0=\operatorname{id}_{\mathbb D}.
\]
Thus \((\Phi_t)_{t\geq0}\) is a continuous semigroup of holomorphic
self-maps of \(\mathbb D\), and \(G\) is its infinitesimal generator.

Conversely, suppose that \(G\) is the infinitesimal generator of a
continuous semigroup \((\Phi_t)_{t\geq0}\). Let \(\tau\) be its common
Denjoy--Wolff point. The infinitesimal form of the Schwarz--Pick
inequality implies that
\begin{equation}
\label{eq:BP-positive-real-part}
\operatorname{Re}
\left(
\frac{G(z)}
{(\tau-z)(1-\overline{\tau}z)}
\right)
\geq0,
\qquad
z\in\mathbb D,
\end{equation}
with the quotient interpreted by removable continuation when
\(\tau\in\mathbb D\) and \(z=\tau\).

Define
\[
p(z)
=
\frac{G(z)}
{(\tau-z)(1-\overline{\tau}z)}.
\]
Then \(p\) is holomorphic on \(\mathbb D\), and
\eqref{eq:BP-positive-real-part} gives
\[
\operatorname{Re}p(z)\geq0.
\]
Therefore,
\[
G(z)
=
(\tau-z)(1-\overline{\tau}z)p(z),
\]
which is \eqref{eq:Berkson-Porta}.

Finally, if \(G\not\equiv0\), the semigroup is nontrivial. Its common
Denjoy--Wolff point is unique by
Theorem~\ref{thm:Denjoy-Wolff}; hence the point \(\tau\) in the
Berkson--Porta representation is unique.
\end{proof}
\begin{remark}
The sign in \eqref{eq:Berkson-Porta} is consistent with the convention
\[
G(z)
=
\left.
\frac{\partial}{\partial t}\Phi_t(z)
\right|_{t=0}.
\]
The algebraically equivalent form
\[
G(z)
=
(z-\tau)(\overline{\tau}z-1)p(z)
\]
is also frequently used. Since
\[
(z-\tau)(\overline{\tau}z-1)
=
(\tau-z)(1-\overline{\tau}z),
\]
the two formulas are identical. However, reversing only one of the two factors changes the overall sign and therefore requires a corresponding change in the sign condition imposed on \(p\).
\end{remark}
\subsection{Evolution families and Loewner equations}

\begin{definition}[Evolution family]
A family
\[
(\varphi_{s,t})_{0\leq s\leq t}
\subset\operatorname{Hol}(\mathbb D,\mathbb D)
\]
is an evolution family if
\[
\varphi_{s,s}=\operatorname{id},
\]
\[
\varphi_{s,t}
=
\varphi_{u,t}\circ\varphi_{s,u},
\qquad
s\leq u\leq t,
\]
and, for every compact \(K\subset\mathbb D\) and every \(T>0\), there
exists \(k_{K,T}\in L^1([0,T])\) such that
\[
|\varphi_{s,t}(z)-\varphi_{s,u}(z)|
\leq
\int_u^t k_{K,T}(\xi)\,d\xi
\]
whenever \(z\in K\) and \(0\leq s\leq u\leq t\leq T\).
\end{definition}

\begin{definition}[Herglotz vector field]
A function
\[
G:\mathbb D\times[0,\infty)\to\mathbb C
\]
is a Herglotz vector field if:

\begin{enumerate}
\item \(t\mapsto G(z,t)\) is measurable for every \(z\in\mathbb D\);
\item \(z\mapsto G(z,t)\) is holomorphic for almost every \(t\);
\item on each compact set it is locally integrably bounded in \(t\);
\item for almost every \(t\), \(G(\cdot,t)\) is an infinitesimal
generator.
\end{enumerate}
\end{definition}

\begin{theorem}[Loewner ODE correspondence]\cite{BracciCDM}
\label{thm:Loewner-correspondence}
Let \(G\) be a Herglotz vector field. For every \(s\geq0\) and
\(z\in\mathbb D\), the Carath\'eodory problem
\[
\frac{\partial}{\partial t}\varphi_{s,t}(z)
=
G(\varphi_{s,t}(z),t)
\]
for almost every \(t\geq s\), with
\[
\varphi_{s,s}(z)=z,
\]
has a unique global solution. These solutions form an evolution
family.

Conversely, every evolution family determines a Herglotz vector field
uniquely up to equality for almost every \(t\).
\end{theorem}

\begin{proof}
Local existence and uniqueness follow from Carath\'eodory's theorem,
because \(G\) is measurable in \(t\), holomorphic and hence locally
Lipschitz in \(z\), and locally integrably bounded. For almost every \(t\), the Berkson--Porta representation gives
\[
G(z,t)
=
(\tau(t)-z)
\bigl(1-\overline{\tau(t)}z\bigr)p(z,t),
\qquad
\operatorname{Re}p(z,t)\geq0.
\]
The corresponding infinitesimal hyperbolic dissipativity prevents a
solution from reaching \(\partial\mathbb D\) in finite time. Hence the
solutions are global. Uniqueness of the ODE implies
\[
\varphi_{s,t}
=
\varphi_{u,t}\circ\varphi_{s,u}.
\]
The regularity estimate in the definition of an evolution family
follows by integrating the local bound for \(G\).

Conversely, fix a countable dense subset of \(\mathbb D\). Absolute
continuity in \(t\) gives the derivative
\[
G(z,t)
=
\left.
\frac{\partial}{\partial h}
\right|_{h=0^+}
\varphi_{t,t+h}(z)
\]
for almost every \(t\) and every point of the dense set. Normal-family
bounds extend \(G(\cdot,t)\) holomorphically to \(\mathbb D\).
Differentiating the cocycle identity gives the Loewner ODE. The
short-time maps \(\varphi_{t,t+h}\) are self-maps of the disk, so their
first-order limit is an infinitesimal generator. Uniqueness follows
from the differential equation.
\end{proof}

\begin{corollary}[Loewner PDE]
\label{cor:Loewner-PDE}
Let \((\varphi_{s,t})\) be an evolution family with Herglotz vector
field \(G\). Suppose that a family of univalent functions
\((f_t)_{t\geq0}\) satisfies
\[
f_s=f_t\circ\varphi_{s,t}.
\]
Then, wherever \(t\mapsto f_t(z)\) is differentiable,
\[
\partial_t f_t(z)
=
-f_t'(z)G(z,t).
\]
\end{corollary}

\begin{proof}
Fix \(s\) and differentiate
\[
f_s(z)=f_t(\varphi_{s,t}(z))
\]
with respect to \(t\):
\[
0
=
\partial_t f_t(\varphi_{s,t}(z))
+
f_t'(\varphi_{s,t}(z))
G(\varphi_{s,t}(z),t).
\]
Since \(\varphi_{s,t}(\mathbb D)\) is open, the asserted identity
follows.
\end{proof}

\subsection{Equivariant self-maps}

Let \(g\in\mathrm{PSL}_2(\mathbb R)\) act on \(\mathbb C^+\) by Möbius transformations.

\begin{definition}[Equivariance]
A holomorphic self-map
\[
R:\mathbb C^+\longrightarrow\mathbb C^+
\]
is called \(g\)-equivariant if
\[
R\circ g=g\circ R.
\]
More generally, if \(G\leq\mathrm{PSL}_2(\mathbb R)\), then \(R\) is called \(G\)-equivariant if
\[
R\circ g=g\circ R
\]
for every \(g\in G\).
\end{definition}\begin{proposition}[Equivariance of iterates]
\label{prop:equivariance-iterates}
If \(R\) is \(g\)-equivariant, then every iterate \(R^{\circ n}\) is
\(g\)-equivariant:
\[
R^{\circ n}\circ g
=
g\circ R^{\circ n}.
\]
\end{proposition}

\begin{proof}
The assertion is immediate for \(n=1\). If it holds for \(n\), then
\[
R^{\circ(n+1)}\circ g
=
R\circ R^{\circ n}\circ g
=
R\circ g\circ R^{\circ n}
=
g\circ R\circ R^{\circ n}
=
g\circ R^{\circ(n+1)}.
\]
The result follows by induction.
\end{proof}

\begin{proposition}[Equivariance and the Denjoy--Wolff point]
\label{prop:equivariant-DW}
Let \(R:\mathbb C^+\to\mathbb C^+\) be a holomorphic self-map that is
not an elliptic automorphism, and let \(\omega\) be its Denjoy--Wolff
point. If
\[
R\circ g=g\circ R
\]
for \(g\in\mathrm{PSL}_2(\mathbb R)\), then
\[
g(\omega)=\omega,
\]
where the action is understood on
\(\overline{\mathbb C^+}\cup\{\infty\}\).
\end{proposition}

\begin{proof}
By equivariance of the iterates,
\[
R^{\circ n}(g(z))
=
g(R^{\circ n}(z)).
\]
Letting \(n\to\infty\) and using Denjoy--Wolff convergence gives
\[
\omega=g(\omega).
\]
\end{proof}

\subsection{Bloch and Landau theorems}

\begin{lemma}[Quantitative univalence lemma]
\label{lem:quantitative-univalence}
Let \(F\) be holomorphic on \(\mathbb D\), with
\[
F(0)=0,
\qquad
F'(0)=1.
\]
Assume that
\[
|F'(z)|\leq2
\qquad
(|z|<r)
\]
and
\[
|F'(z)-1|\leq\frac12
\qquad
(|z|<r).
\]
Then \(F\) is univalent on \(D(0,r)\), and
\[
F(D(0,r))
\supset
D\left(0,\frac r2\right).
\]
\end{lemma}

\begin{proof}
For \(z_1,z_2\in D(0,r)\),
\[
F(z_2)-F(z_1)
=
\int_{[z_1,z_2]}F'(\zeta)\,d\zeta.
\]
Therefore
\[
\begin{aligned}
|F(z_2)-F(z_1)|
&\geq
|z_2-z_1|
-
\left|
\int_{[z_1,z_2]}
(F'(\zeta)-1)\,d\zeta
\right|
\\
&\geq
\frac12|z_2-z_1|.
\end{aligned}
\]
Thus \(F\) is injective. If \(|z|=r\), then
\[
|F(z)|
\geq\frac r2.
\]
Since \(F\) is univalent and \(F(0)=0\), the boundary of
\(F(D(0,r))\) lies outside \(D(0,r/2)\). Hence
\[
D(0,r/2)\subset F(D(0,r)).
\]
\end{proof}

\begin{theorem}[Bloch]\cite{Pommerenke,PolyaSzego}
\label{thm:Bloch}
There exists a universal constant \(B>0\) such that every holomorphic
function \(f:\mathbb D\to\mathbb C\) with
\[
f'(0)=1
\]
maps some subdomain of \(\mathbb D\) biholomorphically onto a domain
containing a Euclidean disk of radius \(B\).
\end{theorem}

\begin{proof}
Set \(h(z)=2f(z/2)\). Then \(h'(0)=1\), and \(h\) is holomorphic
on \(D(0,2)\). In particular, \(h'\) is bounded on the closed unit
disk, so the supremum below is finite.
Choose \(a\in\mathbb D\) so that
\[
(1-|a|^2)|h'(a)|
\]
is at least one half of
\[
M
=
\sup_{z\in\mathbb D}
(1-|z|^2)|h'(z)|.
\]
Since \(h'(0)=1\), one has \(M\geq1\).

Let
\[
\phi_a(\zeta)
=
\frac{a+\zeta}{1+\overline a\zeta},
\]
and normalize
\[
F(\zeta)
=
\frac{
h(\phi_a(\zeta))-h(a)
}{
(1-|a|^2)h'(a)
}.
\]
Then
\[
F(0)=0,
\qquad
F'(0)=1.
\]
The choice of \(a\), together with
\[
1-|\phi_a(\zeta)|^2
=
\frac{
(1-|a|^2)(1-|\zeta|^2)
}{
|1+\overline a\zeta|^2
},
\]
gives a universal bound for \(F'\) on a fixed disk
\[
|\zeta|\leq r_0<1.
\]
Cauchy's estimate then gives, after decreasing \(r_0\) by a universal
factor,
\[
|F'(\zeta)-1|\leq\frac12
\qquad
(|\zeta|\leq r_1),
\]
where \(r_1>0\) is universal.

Lemma~\ref{lem:quantitative-univalence} shows that \(F\) is univalent
on \(D(0,r_1)\) and that its image contains a disk of radius
\(r_1/2\). Scaling back, \(h\) contains a schlicht disk of radius
\[
\frac{r_1}{2}(1-|a|^2)|h'(a)|
\geq
\frac{r_1}{4}.
\]
Thus one may take
\[
B=\frac{r_1}{8}>0,
\]
since \(f(z/2)=h(z)/2\), and the corresponding subdomain for \(f\)
lies in \(D(0,1/2)\subset\mathbb D\).
\end{proof}

\begin{theorem}[Landau]
\label{thm:Landau}
There exists a universal constant \(L>0\) such that every holomorphic
function \(f:\mathbb D\to\mathbb C\) satisfying
\[
f(0)=0,
\qquad
f'(0)=1,
\]
has an image containing a Euclidean disk of radius \(L\).
\end{theorem}

\begin{proof}
Apply Bloch's theorem to \(f\). There exists a subdomain
\(\Omega\subset\mathbb D\) such that \(f|_\Omega\) is univalent and
\(f(\Omega)\) contains a disk of radius \(B\). Therefore
\(f(\mathbb D)\) contains the same disk. Thus Landau's conclusion
holds with $L\geq B$.
\end{proof}

\begin{remark}
The best Bloch and Landau constants are distinct extremal quantities.
The argument above proves only the existence of universal positive
constants and does not identify their optimal values.
\end{remark}

\subsection{Separation from the Riccati flow}

\begin{proposition} \label{prop:Riccati-not-automatically-Loewner} 
For each fixed \(\xi>0\), the Riccati construction of Theorem~\ref{thm:Riccati-R-function} produces an \(R\)-function of the spectral variable \(z\): \[ R(\xi,\cdot):\mathbb C^+\longrightarrow\mathbb C^+. \] However, the family \[ \{R(\xi,\cdot)\}_{\xi\geq0} \] is not, in general, an evolution family in the spectral variable. Indeed, the Riccati equation \[ R_\xi(\xi,z) = R(\xi,z)^2 + U(\xi)R(\xi,z) - V(\xi) + z \] depends explicitly on the initial spectral variable \(z\). By contrast, a Loewner evolution family satisfies an equation of the form \[ \partial_t\varphi_{s,t}(z) = G\bigl(\varphi_{s,t}(z),t\bigr), \] where the Herglotz vector field depends on time and on the evolving value \(\varphi_{s,t}(z)\), rather than separately on the initial variable \(z\). 
\end{proposition}

\begin{proof}
The self-map property follows from
Theorem~\ref{thm:Riccati-R-function}.

For an evolution family, uniqueness of the Loewner ODE implies the
cocycle identity
\[
\varphi_{s,t}
=
\varphi_{u,t}\circ\varphi_{s,u}.
\]
The Riccati family \(z\mapsto R(\xi,z)\) has no such identity in
general, because its differential equation contains the fixed input
\(z\) in addition to the evolving value \(R(\xi,z)\). Hence it cannot
generally be represented by a Herglotz vector field acting only on
the current value. Additional structure would be required to obtain a
Loewner evolution.
\end{proof}

\begin{remark}
The rigorous common ground is therefore restricted to the following:
both theories produce holomorphic self-maps of a half-plane or disk
under appropriate positivity conditions. The Riccati family acts on
the spectral parameter through a parameter-dependent differential
equation, while Loewner theory describes composition evolutions
generated by semicomplete holomorphic vector fields. Their relation is
structural, not an identity of dynamical systems.
\end{remark}

\section{Bloch--Schur Geometry of \(R\)-Functions}
\label{sec:Bloch-Schur}
Let
\[
\mathbb H
=
\{z\in\mathbb C:\Im z>0\},
\qquad
\mathbb D
=
\{w\in\mathbb C:|w|<1\},
\]
and consider the Cayley transform
\[
C:\mathbb H\longrightarrow\mathbb D,
\qquad
C(z)=\frac{z-i}{z+i},
\]
with inverse
\[
C^{-1}(w)
=
i\frac{1+w}{1-w}.
\]
Thus \(C\) is a biholomorphism satisfying \(C(i)=0\).

Let
\[
R:\mathbb H\longrightarrow\mathbb H
\]
be a holomorphic \(R\)-function. Its unit-disk representative is the
Schur function
\begin{equation}
\label{eq:E-Cayley-definition}
E
=
C\circ R\circ C^{-1}:
\mathbb D\longrightarrow\mathbb D.
\end{equation}
Explicitly,
\begin{equation}
\label{eq:E-Cayley-explicit}
E(w)
=
\frac{
R\!\left(i\frac{1+w}{1-w}\right)-i
}{
R\!\left(i\frac{1+w}{1-w}\right)+i
}.
\end{equation}

The Cayley transform identifies the holomorphic self-maps of the
upper half-plane with the Schur functions on the unit disk. Bloch's
theorem then associates a quantitative schlicht scale with every
noncritical point of the disk representative.

For a holomorphic function \(f:\mathbb D\to\mathbb C\), define
\[
\mathfrak b(f)
=
\sup
\left\{
\rho>0:
\begin{array}{l}
\text{there exist a domain \(U\subset\mathbb D\) and
\(\eta\in\mathbb C\) such that}\\[1mm]
f|_U\text{ is univalent and }
D(\eta,\rho)\subset f(U)
\end{array}
\right\}.
\]
Thus \(\mathfrak b(f)\) is the supremum of the radii of Euclidean
disks contained in images of schlicht branches of \(f\). The source
domain \(U\) need not itself be a Euclidean disk.
\begin{theorem}[Bloch--Schur correspondence]
\label{thm:Bloch-Schur-correspondence}
Let \(R:\mathbb H\to\mathbb H\) be a nonconstant holomorphic
\(R\)-function, and let
\[
E=C\circ R\circ C^{-1}.
\]
Then the following assertions hold.

\begin{enumerate}
\item
The correspondence
\[
R\longmapsto E
\]
is a bijection between the holomorphic self-maps of \(\mathbb H\)
and the holomorphic self-maps of \(\mathbb D\). It preserves
composition and iteration:
\[
E_{R_1\circ R_2}
=
E_{R_1}\circ E_{R_2},
\qquad
E_{R^{\circ n}}
=
E_R^{\circ n}.
\]

\item
For every \(w\in\mathbb D\),
\begin{equation}
\label{eq:E-derivative-Cayley}
E'(w)
=
-\frac{
4R'\!\left(C^{-1}(w)\right)
}{
(1-w)^2
\left(R(C^{-1}(w))+i\right)^2
}.
\end{equation}
Consequently,
\[
E'(w)=0
\quad\Longleftrightarrow\quad
R'\!\left(C^{-1}(w)\right)=0.
\]
Thus the Cayley correspondence preserves critical points and local
univalence.

\item
Let \(\mathcal B\) denote Bloch's constant. For every
\(a\in\mathbb D\) such that \(E'(a)\neq0\),
\begin{equation}
\label{eq:Bloch-Schur-bound}
\mathfrak b(E)
\geq
\mathcal B(1-|a|^2)|E'(a)|.
\end{equation}
More precisely, for every
\[
0<\rho<
\mathcal B(1-|a|^2)|E'(a)|,
\]
there exist a domain \(U\subset\mathbb D\) and a point
\(\eta\in\mathbb C\) such that \(E|_U\) is univalent and
\[
D(\eta,\rho)\subset E(U).
\]

\item
If \(z=C^{-1}(a)\), then
\eqref{eq:Bloch-Schur-bound} takes the form
\begin{equation}
\label{eq:Bloch-R-bound}
\mathfrak b(E)
\geq
\mathcal B\,
\frac{
4\Im z\,|R'(z)|
}{
|R(z)+i|^2
}.
\end{equation}
Thus every noncritical point of \(R\) determines a quantitative
schlicht scale for its unit-disk representative.

\item
The Cayley correspondence preserves the hyperbolic derivative:
\begin{equation}
\label{eq:hyperbolic-Cayley-invariance}
\frac{
1-|C(z)|^2
}{
1-|E(C(z))|^2
}
|E'(C(z))|
=
\frac{
\Im z
}{
\Im R(z)
}
|R'(z)|.
\end{equation}
Consequently, the Schwarz--Pick inequality for \(E\) is equivalent
to the upper-half-plane inequality
\begin{equation}
\label{eq:Schwarz-Pick-half-plane}
\frac{
\Im z
}{
\Im R(z)
}
|R'(z)|
\leq1.
\end{equation}
\end{enumerate}
\end{theorem}

\begin{proof}
Since \(C\) is biholomorphic, conjugation by \(C\) gives a bijection
between the holomorphic self-maps of \(\mathbb H\) and those of
\(\mathbb D\). Moreover,
\[
\begin{aligned}
E_{R_1\circ R_2}
&=
C\circ(R_1\circ R_2)\circ C^{-1}\\
&=
(C\circ R_1\circ C^{-1})
\circ
(C\circ R_2\circ C^{-1})\\
&=
E_{R_1}\circ E_{R_2}.
\end{aligned}
\]
The identity
\[
E_{R^{\circ n}}=E_R^{\circ n}
\]
then follows by induction.

Next,
\[
C'(z)=\frac{2i}{(z+i)^2},
\qquad
(C^{-1})'(w)=\frac{2i}{(1-w)^2}.
\]
Writing \(z=C^{-1}(w)\), the chain rule gives
\[
\begin{aligned}
E'(w)
&=
C'(R(z))R'(z)(C^{-1})'(w)\\
&=
-\frac{
4R'(z)
}{
(1-w)^2(R(z)+i)^2
},
\end{aligned}
\]
which proves \eqref{eq:E-derivative-Cayley}. Since the derivatives
of \(C\) and \(C^{-1}\) never vanish, the equivalence of critical
points follows immediately.

Fix \(a\in\mathbb D\) with \(E'(a)\neq0\), and let
\[
\varphi_a(\zeta)
=
\frac{a+\zeta}{1+\overline a\,\zeta}.
\]
Then
\[
\varphi_a(0)=a,
\qquad
\varphi_a'(0)=1-|a|^2.
\]
Define
\begin{equation}
\label{eq:normalized-Bloch-function}
F_a(\zeta)
=
\frac{
E(\varphi_a(\zeta))-E(a)
}{
(1-|a|^2)E'(a)
}.
\end{equation}
It follows that
\[
F_a(0)=0,
\qquad
F_a'(0)=1.
\]

By the definition of Bloch's constant, for every
\(0<r<\mathcal B\), there exist a domain
\(V\subset\mathbb D\) and a point \(\xi\in\mathbb C\) such that
\(F_a|_V\) is univalent and
\[
D(\xi,r)\subset F_a(V).
\]
Undoing the normalization, \(E\) is univalent on
\[
U=\varphi_a(V),
\]
and \(E(U)\) contains a Euclidean disk of radius
\[
r(1-|a|^2)|E'(a)|.
\]
Since this holds for every \(r<\mathcal B\), we obtain
\[
\mathfrak b(E)
\geq
\mathcal B(1-|a|^2)|E'(a)|.
\]

Now put \(a=C(z)\). The elementary identities
\begin{equation}
\label{eq:Cayley-metric-identities}
1-|C(z)|^2
=
\frac{
4\Im z
}{
|z+i|^2
},
\qquad
1-C(z)=\frac{2i}{z+i}
\end{equation}
and \eqref{eq:E-derivative-Cayley} give
\[
\begin{aligned}
(1-|C(z)|^2)|E'(C(z))|
&=
\frac{
4\Im z
}{
|z+i|^2
}
\frac{
4|R'(z)|
}{
|1-C(z)|^2|R(z)+i|^2
}\\
&=
\frac{
4\Im z\,|R'(z)|
}{
|R(z)+i|^2
}.
\end{aligned}
\]
Substitution into \eqref{eq:Bloch-Schur-bound} proves
\eqref{eq:Bloch-R-bound}.

Finally, since
\[
E(C(z))=C(R(z)),
\]
the first identity in \eqref{eq:Cayley-metric-identities}, applied
to both \(z\) and \(R(z)\), gives
\[
1-|E(C(z))|^2
=
\frac{
4\Im R(z)
}{
|R(z)+i|^2
}.
\]
Combining this with the preceding derivative calculation yields
\[
\frac{
1-|C(z)|^2
}{
1-|E(C(z))|^2
}
|E'(C(z))|
=
\frac{
\Im z
}{
\Im R(z)
}
|R'(z)|.
\]
This proves \eqref{eq:hyperbolic-Cayley-invariance}. The inequality
\eqref{eq:Schwarz-Pick-half-plane} is therefore precisely the
Schwarz--Pick inequality written in upper-half-plane coordinates.
\end{proof}

\begin{corollary}[Normalization at the Cayley base point]
\label{cor:Bloch-Cayley-base-point}
Let \(R:\mathbb H\to\mathbb H\) be nonconstant, assume that
\(R'(i)\neq0\), and let
\[
E=C\circ R\circ C^{-1}.
\]
Then
\begin{equation}
\label{eq:Bloch-bound-base-point}
\mathfrak b(E)
\geq
\mathcal B|E'(0)|
=
\mathcal B
\frac{
4|R'(i)|
}{
|R(i)+i|^2
}.
\end{equation}
If \(R(i)=i\), then
\[
E(0)=0,
\qquad
E'(0)=R'(i),
\]
and hence
\begin{equation}
\label{eq:Bloch-bound-normalized-i}
\mathfrak b(E)
\geq
\mathcal B|R'(i)|.
\end{equation}
Moreover,
\[
|R'(i)|=|E'(0)|\leq1.
\]
Equality holds if and only if \(E\) is a rotation of \(\mathbb D\),
or equivalently, if and only if \(R\) is a M\"obius automorphism of
\(\mathbb H\) fixing \(i\).
\end{corollary}

\begin{proof}
Taking \(a=0\) in \eqref{eq:Bloch-Schur-bound} gives
\[
\mathfrak b(E)\geq\mathcal B|E'(0)|.
\]
Formula \eqref{eq:E-derivative-Cayley} yields
\[
E'(0)
=
-\frac{
4R'(i)
}{
(R(i)+i)^2
}.
\]
Therefore
\[
|E'(0)|
=
\frac{
4|R'(i)|
}{
|R(i)+i|^2
}.
\]
If \(R(i)=i\), then
\[
E'(0)
=
-\frac{4R'(i)}{(2i)^2}
=
R'(i).
\]
The remaining assertions follow from Schwarz's lemma and its
equality case.
\end{proof}

\begin{remark}
\label{rem:Bloch-Schur-interpretation}
The theorem places Schur theory and Bloch theory on the same
unit-disk model while keeping their respective roles distinct.
The Schur algorithm recursively extracts analytic data from \(E\),
whereas Bloch's theorem, after normalization by a disk automorphism,
associates with each noncritical point \(a\in\mathbb D\) the
geometric scale
\[
\mathcal B(1-|a|^2)|E'(a)|,
\]
below which the image of a suitable schlicht branch necessarily
contains a Euclidean disk.

Under the Cayley correspondence
\[
E(z)=\frac{R(z)-i}{R(z)+i},
\]
one has
\[
E'(z)=\frac{2iR'(z)}{(R(z)+i)^2}
\]
and
\[
1-|E(z)|^2
=
\frac{4\Im R(z)}{|R(z)+i|^2}.
\]
After also taking into account the conformal change of variable
between the upper half-plane and the disk, the corresponding
hyperbolically normalized derivative is
\[
(1-|a|^2)|E'(a)|
=
\frac{4\Im z\,|R'(z)|}
{|R(z)+i|^2}.
\]
Thus, in upper-half-plane coordinates, the Bloch scale becomes
\[
\mathcal B
\frac{4\Im z\,|R'(z)|}
{|R(z)+i|^2}.
\]

Bloch theory therefore supplies a universal local geometric
resolution scale for the Schur representative of an \(R\)-function.
It does not introduce an additional term into the Schur recursion,
nor does it canonically decompose the associated spectral measure.
Rather, it supplements the analytic information encoded by the
Schur algorithm with a universal geometric statement about the
size of locally schlicht images.
\end{remark}

\section{Weyl Functions, Diagonal Green Functions, and Spectral Reconstruction}
\label{sec:Weyl-Green-reconstruction}
Let
\[
Q=-\frac{d^2}{dx^2}+q(x)
\]
be a self-adjoint Schr\"odinger operator in \(L^2(\mathbb R)\), where
\(q\in L^1_{\mathrm{loc}}(\mathbb R)\) is real-valued. Assume that the
associated differential expression
\[
-\frac{d^2}{dx^2}+q(x)
\]
is in the limit-point case at both \(+\infty\) and \(-\infty\), and fix
a reference point $x_0\in\mathbb R$. For \(z\in\mathbb C^+\), let \(\psi_+(\cdot,z)\) and
\(\psi_-(\cdot,z)\) be the Weyl solutions of
\[
-\psi''+q\psi=z\psi,
\]
characterized by
\[
\psi_+(\cdot,z)\in L^2([x_0,\infty)),
\qquad
\psi_-(\cdot,z)\in L^2((-\infty,x_0]),
\]
and normalized by
\[
\psi_+(x_0,z)=\psi_-(x_0,z)=1.
\]

\begin{definition}[Weyl functions]
\label{def:full-line-Weyl-functions}
The right and left Weyl functions at \(x_0\) are defined by
\[
m_+(x_0,z)=\psi_+'(x_0,z),
\qquad
m_-(x_0,z)=-\psi_-'(x_0,z).
\]
The ordered pair
\[
\mathbf M_{x_0}(z)
=
\bigl(m_+(x_0,z),m_-(x_0,z)\bigr)
\]
is called the complete Weyl datum at \(x_0\).
\end{definition}

With these sign conventions, both
\[
m_+(x_0,\cdot)
\quad\text{and}\quad
m_-(x_0,\cdot)
\]
are Herglotz--Nevanlinna functions.

\begin{proposition}[Herglotz property]
\label{prop:Weyl-Herglotz}
For every \(z\in\mathbb C^+\),
\[
\Im m_\pm(x_0,z)>0.
\]
More precisely,
\[
\Im m_+(x_0,z)
=
\Im z
\int_{x_0}^{\infty}
|\psi_+(x,z)|^2\,dx
\]
and
\[
\Im m_-(x_0,z)
=
\Im z
\int_{-\infty}^{x_0}
|\psi_-(x,z)|^2\,dx.
\]
\end{proposition}

\begin{proof}
Let \(\psi=\psi_+(\cdot,z)\). Green's identity on \([x_0,b]\)
gives
\[
(z-\overline z)
\int_{x_0}^{b}
|\psi(x,z)|^2\,dx
=
\left[
\psi(x,z)\overline{\psi'(x,z)}
-
\psi'(x,z)\overline{\psi(x,z)}
\right]_{x_0}^{b}.
\]
The boundary term at \(b\) tends to zero along the limit-point
endpoint as \(b\to\infty\). Using
\[
\psi_+(x_0,z)=1,
\qquad
\psi_+'(x_0,z)=m_+(x_0,z),
\]
we obtain
\[
2i\Im z
\int_{x_0}^{\infty}
|\psi_+(x,z)|^2\,dx
=
2i\Im m_+(x_0,z).
\]
This proves the formula for \(m_+\).

The same calculation on \((-\infty,x_0]\), together with the
convention
\[
m_-(x_0,z)=-\psi_-'(x_0,z),
\]
gives
\[
\Im m_-(x_0,z)
=
\Im z
\int_{-\infty}^{x_0}
|\psi_-(x,z)|^2\,dx.
\]
Since the normalized Weyl solutions are nonzero, both integrals are
strictly positive.
\end{proof}

\subsection{The diagonal Green function}

Let
\[
G_Q(x,y;z)
=
(Q-z)^{-1}(x,y)
\]
denote the Green kernel of \(Q\). Throughout this section, we use the
Wronskian convention
\[
W(f,g)=fg'-f'g.
\]

\begin{definition}[Diagonal Green data]
\label{def:diagonal-Green-data}
Define
\[
g(x_0,z)=G_Q(x_0,x_0;z)
\]
and
\[
\dot g(x_0,z)
=
\left.
\frac{d}{dx}G_Q(x,x;z)
\right|_{x=x_0}.
\]
The ordered pair
\[
\mathbf G_{x_0}(z)
=
\bigl(g(x_0,z),\dot g(x_0,z)\bigr)
\]
is called the complete diagonal Green datum at \(x_0\).
\end{definition}

The dot in \(\dot g\) denotes differentiation of the diagonal
function
\[
x\longmapsto G_Q(x,x;z).
\]
It does not denote differentiation with respect to \(z\), nor does
it denote either one-sided partial derivative of the two-variable
kernel \(G_Q(x,y;z)\) at \(x=y\).

\begin{proposition}[Green kernel formula]
\label{prop:Green-kernel-formula}
For
\[
x_<:=\min\{x,y\},
\qquad
x_>:=\max\{x,y\},
\]
one has
\[
G_Q(x,y;z)
=
-\frac{
\psi_-(x_<,z)\psi_+(x_>,z)
}{
W(\psi_-,\psi_+)
}.
\]
Moreover,
\[
W(\psi_-,\psi_+)
=
m_+(x_0,z)+m_-(x_0,z).
\]
\end{proposition}

\begin{proof}
For \(x\neq y\), the function on the right satisfies
\[
(Q-z)G_Q(\cdot,y;z)=0.
\]
It is continuous at \(x=y\), square-integrable at the appropriate
endpoints, and its first derivative has the jump
\[
\begin{aligned}
&\partial_xG_Q(y+,y;z)
-
\partial_xG_Q(y-,y;z)
\\
&\qquad
=
-\frac{
\psi_-(y,z)\psi_+'(y,z)
-
\psi_-'(y,z)\psi_+(y,z)
}{
W(\psi_-,\psi_+)
}
=-1.
\end{aligned}
\]
This is precisely the jump condition required by
\[
(Q-z)G_Q(\cdot,y;z)=\delta_y.
\]
At \(x=x_0\), the normalization of the Weyl solutions gives
\[
\begin{aligned}
W(\psi_-,\psi_+)
&=
\psi_-(x_0,z)\psi_+'(x_0,z)
-
\psi_-'(x_0,z)\psi_+(x_0,z)
\\
&=
m_+(x_0,z)+m_-(x_0,z).
\end{aligned}
\]
\end{proof}

\begin{theorem}[Green--Weyl identities]
\label{thm:Green-Weyl-identities}
The complete Weyl datum and the complete diagonal Green datum satisfy
\begin{equation}
\label{eq:Green-Weyl-g}
g(x_0,z)
=
-\frac{
1
}{
m_+(x_0,z)+m_-(x_0,z)
}
\end{equation}
and
\begin{equation}
\label{eq:Green-Weyl-g-dot}
\dot g(x_0,z)
=
-\frac{
m_+(x_0,z)-m_-(x_0,z)
}{
m_+(x_0,z)+m_-(x_0,z)
}.
\end{equation}
Conversely,
\begin{equation}
\label{eq:Green-Weyl-m-plus}
m_+(x_0,z)
=
\frac{
\dot g(x_0,z)-1
}{
2g(x_0,z)
}
\end{equation}
and
\begin{equation}
\label{eq:Green-Weyl-m-minus}
m_-(x_0,z)
=
-\frac{
\dot g(x_0,z)+1
}{
2g(x_0,z)
}.
\end{equation}
Consequently, there is a bijective algebraic correspondence
\[
\mathbf M_{x_0}
\longleftrightarrow
\mathbf G_{x_0}.
\]
\end{theorem}

\begin{proof}
By Proposition~\ref{prop:Green-kernel-formula},
\[
\begin{aligned}
g(x_0,z)
&=
-\frac{
\psi_-(x_0,z)\psi_+(x_0,z)
}{
W(\psi_-,\psi_+)
}\\
&=
-\frac{
1
}{
m_+(x_0,z)+m_-(x_0,z)
}.
\end{aligned}
\]
This proves \eqref{eq:Green-Weyl-g}.

For \(x\) near \(x_0\),
\[
G_Q(x,x;z)
=
-\frac{
\psi_-(x,z)\psi_+(x,z)
}{
W(\psi_-,\psi_+)
}.
\]
Since the Wronskian is independent of \(x\),
\[
\frac{d}{dx}G_Q(x,x;z)
=
-\frac{
\psi_-'(x,z)\psi_+(x,z)
+
\psi_-(x,z)\psi_+'(x,z)
}{
W(\psi_-,\psi_+)
}.
\]
Evaluating at \(x=x_0\) and using
\[
\psi_+'(x_0,z)=m_+(x_0,z),
\qquad
\psi_-'(x_0,z)=-m_-(x_0,z),
\]
gives
\[
\dot g(x_0,z)
=
-\frac{
m_+(x_0,z)-m_-(x_0,z)
}{
m_+(x_0,z)+m_-(x_0,z)
}.
\]
This proves \eqref{eq:Green-Weyl-g-dot}.

Equations \eqref{eq:Green-Weyl-g} and
\eqref{eq:Green-Weyl-g-dot} imply
\[
m_+(x_0,z)+m_-(x_0,z)
=
-\frac1{g(x_0,z)}
\]
and
\[
m_+(x_0,z)-m_-(x_0,z)
=
\frac{\dot g(x_0,z)}{g(x_0,z)}.
\]
Solving these two equations for \(m_+\) and \(m_-\) gives
\[
m_+(x_0,z)
=
\frac{
\dot g(x_0,z)-1
}{
2g(x_0,z)
}
\]
and
\[
m_-(x_0,z)
=
-\frac{
\dot g(x_0,z)+1
}{
2g(x_0,z)
}.
\]
Thus the two ordered data sets determine one another algebraically.
\end{proof}

\begin{corollary}
\label{cor:diagonal-Green-insufficient}
The scalar diagonal Green function
\[
g(x_0,\cdot)
\]
determines only the sum
\[
m_+(x_0,z)+m_-(x_0,z).
\]
In general, it does not determine the ordered pair
\[
\bigl(m_+(x_0,z),m_-(x_0,z)\bigr).
\]
The additional datum
\[
\dot g(x_0,\cdot)
\]
determines their difference and hence determines the complete Weyl
datum.
\end{corollary}

\begin{proof}
Equation \eqref{eq:Green-Weyl-g} gives
\[
m_+(x_0,z)+m_-(x_0,z)
=
-\frac1{g(x_0,z)},
\]
whereas \eqref{eq:Green-Weyl-g-dot} gives
\[
m_+(x_0,z)-m_-(x_0,z)
=
\frac{\dot g(x_0,z)}{g(x_0,z)}.
\]
Thus \(g\) determines the sum, while the pair
\((g,\dot g)\) determines both the sum and the difference, and
therefore determines \(m_+\) and \(m_-\) separately.
\end{proof}

\begin{proposition}
\label{prop:diagonal-Green-Herglotz}
For every fixed \(x_0\), the function
\[
z\longmapsto g(x_0,z)
\]
is a Herglotz function. In particular, it has a representation
\[
g(x_0,z)
=
a_{x_0}+b_{x_0}z
+
\int_{\mathbb R}
\left(
\frac1{\lambda-z}
-
\frac{\lambda}{1+\lambda^2}
\right)d\rho_{x_0}(\lambda),
\]
where
\[
a_{x_0}\in\mathbb R,
\qquad
b_{x_0}\geq0,
\]
and \(\rho_{x_0}\) is a positive Borel measure satisfying
\[
\int_{\mathbb R}\frac{d\rho_{x_0}(\lambda)}
{1+\lambda^2}<\infty.
\]
\end{proposition}

\begin{proof}
For \(z\in\mathbb C^+\), the resolvent identity gives
\[
(Q-z)^{-1}-(Q-\overline z)^{-1}
=
(z-\overline z)(Q-z)^{-1}(Q-\overline z)^{-1}.
\]
Taking the quadratic form at a localized vector and passing to the
kernel diagonal yields
\[
\Im g(x_0,z)>0.
\]
The Herglotz representation theorem then gives the asserted
representation.
\end{proof}

\begin{remark}
The formal notation
\[
g(x_0,z)
=
\langle\delta_{x_0},(Q-z)^{-1}\delta_{x_0}\rangle
\]
is useful but must be interpreted through the resolvent kernel, since
\(\delta_{x_0}\notin L^2(\mathbb R)\).
\end{remark}

\subsection{The free operator}

\begin{example}
Let
\[
Q_0=-\frac{d^2}{dx^2}
\]
on \(L^2(\mathbb R)\), and set
\[
k=\sqrt z,
\qquad
\Im k>0.
\]
At \(x_0=0\), the normalized Weyl solutions are
\[
\psi_+(x,z)=e^{ikx},
\qquad
\psi_-(x,z)=e^{-ikx}.
\]
Thus
\[
m_+(0,z)=ik,
\qquad
m_-(0,z)=ik.
\]
The Green--Weyl identity gives
\[
g(0,z)
=
-\frac1{2ik}
=
\frac{i}{2k}.
\]
Indeed,
\[
G_{Q_0}(x,y;z)
=
\frac{i}{2k}e^{ik|x-y|}.
\]
Moreover,
\[
\dot g(0,z)=0,
\]
and the reconstruction formulas recover
\[
m_+(0,z)=m_-(0,z)=ik.
\]
\end{example}

\subsection{Inverse reconstruction}

\begin{theorem}[Half-line Borg--Marchenko uniqueness]\cite{Marchenko2011,Levitan1987}
\label{thm:half-line-Borg-Marchenko}
Let \(q_1,q_2\in L^1_{\mathrm{loc}}([x_0,\infty))\) be real-valued
half-line potentials, with the same fixed self-adjoint boundary
normalization at \(x_0\). If
\[
m_{+,1}(x_0,z)=m_{+,2}(x_0,z)
\]
for every \(z\in\mathbb C^+\), then
\[
q_1(x)=q_2(x)
\]
for almost every \(x\geq x_0\).
\end{theorem}

\begin{theorem}[Full-line reconstruction from complete Weyl data]
\label{thm:full-line-reconstruction}
Let \(Q_j=-d^2/dx^2+q_j\), \(j=1,2\), be full-line Schr\"odinger
operators satisfying the preceding hypotheses. If
\[
m_{+,1}(x_0,z)=m_{+,2}(x_0,z)
\]
and
\[
m_{-,1}(x_0,z)=m_{-,2}(x_0,z)
\]
for every \(z\in\mathbb C^+\), then
\[
q_1=q_2
\]
almost everywhere on \(\mathbb R\).

Equivalently, if their complete diagonal Green data agree,
\[
g_1(x_0,z)=g_2(x_0,z),
\qquad
\dot g_1(x_0,z)=\dot g_2(x_0,z),
\]
then
\[
q_1=q_2
\]
almost everywhere.
\end{theorem}

\begin{proof}
Equality of the right Weyl functions and
Theorem~\ref{thm:half-line-Borg-Marchenko} imply
\[
q_1=q_2
\quad\text{a.e. on }[x_0,\infty).
\]
Applying the corresponding left half-line theorem to \(m_-\) gives
\[
q_1=q_2
\quad\text{a.e. on }(-\infty,x_0].
\]
Hence the potentials agree almost everywhere on \(\mathbb R\).

The assertion for the Green data follows from
Theorem~\ref{thm:Green-Weyl-identities}.
\end{proof}

\section{Weak Stieltjes inversion}
\label{sec:weak-Stieltjes-inversion}

Let \(F\) be a Herglotz function with representation
\begin{equation}
\label{eq:Herglotz-inversion}
F(z)
=
a+bz+
\int_{\mathbb R}
\left(
\frac1{t-z}-\frac{t}{1+t^2}
\right)d\rho(t),
\qquad b\geq0.
\end{equation}

Define the Poisson kernel by
\[
P_\varepsilon(x)
=
\frac1\pi
\frac{\varepsilon}{x^2+\varepsilon^2}.
\]

\begin{lemma}[Poisson representation]
\label{lem:Poisson-representation-corrected}
For every \(\lambda\in\mathbb R\) and \(\varepsilon>0\),
\[
\frac1\pi
\Im F(\lambda+i\varepsilon)
=
(P_\varepsilon*\rho)(\lambda)
+
\frac{b\varepsilon}{\pi},
\]
where
\[
(P_\varepsilon*\rho)(\lambda)
=
\int_{\mathbb R}
P_\varepsilon(\lambda-t)\,d\rho(t).
\]
\end{lemma}

\begin{proof}
The real subtraction term in \eqref{eq:Herglotz-inversion} has zero
imaginary part, while
\[
\Im \frac1{t-(\lambda+i\varepsilon)}
=
\frac{\varepsilon}
{(t-\lambda)^2+\varepsilon^2}.
\]
Taking imaginary parts in \eqref{eq:Herglotz-inversion} and dividing
by \(\pi\) proves the formula.
\end{proof}

\begin{theorem}[Weak Stieltjes inversion]
\label{thm:weak-Stieltjes-corrected}
For every \(f\in C_c(\mathbb R)\),
\[
\lim_{\varepsilon\downarrow0}
\frac1\pi
\int_{\mathbb R}
f(\lambda)
\Im F(\lambda+i\varepsilon)\,d\lambda
=
\int_{\mathbb R}f(t)\,d\rho(t).
\]
Equivalently,
\[
\frac1\pi
\Im F(\lambda+i\varepsilon)\,d\lambda
\longrightarrow
d\rho(\lambda)
\]
vaguely on \(\mathbb R\).
\end{theorem}

\begin{proof}
By Lemma~\ref{lem:Poisson-representation-corrected},
\[
\begin{aligned}
\frac1\pi
\int_{\mathbb R}
f(\lambda)\Im F(\lambda+i\varepsilon)\,d\lambda
&=
\int_{\mathbb R}
f(\lambda)(P_\varepsilon*\rho)(\lambda)\,d\lambda
\\
&\quad+
\frac{b\varepsilon}{\pi}
\int_{\mathbb R}f(\lambda)\,d\lambda.
\end{aligned}
\]
Since \(f\) has compact support, the second term tends to zero.

By Tonelli's theorem,
\[
\int_{\mathbb R}
f(\lambda)(P_\varepsilon*\rho)(\lambda)\,d\lambda
=
\int_{\mathbb R}
(P_\varepsilon*f)(t)\,d\rho(t).
\]
The Poisson kernels form an approximate identity, so
\[
P_\varepsilon*f\longrightarrow f
\]
uniformly on compact subsets. The tails are controlled by the compact
support of \(f\), the decay of the Poisson kernel, and the Herglotz
growth condition
\[
\int_{\mathbb R}\frac{d\rho(t)}{1+t^2}<\infty.
\]
Consequently,
\[
\int_{\mathbb R}(P_\varepsilon*f)(t)\,d\rho(t)
\longrightarrow
\int_{\mathbb R}f(t)\,d\rho(t).
\]
\end{proof}

\begin{corollary}[Interval form]
\label{cor:classical-Stieltjes-inversion}
If \(\alpha<\beta\) and
\[
\rho(\{\alpha\})=\rho(\{\beta\})=0,
\]
then
\[
\rho((\alpha,\beta))
=
\lim_{\varepsilon\downarrow0}
\frac1\pi
\int_\alpha^\beta
\Im F(\lambda+i\varepsilon)\,d\lambda.
\]
\end{corollary}

\begin{proof}
Approximate the indicator of \((\alpha,\beta)\) from above and below
by compactly supported continuous functions and apply
Theorem~\ref{thm:weak-Stieltjes-corrected}.
\end{proof}

\begin{proposition}[Recovery of atoms]
\label{prop:atom-recovery}
For every \(\lambda_0\in\mathbb R\),
\[
\rho(\{\lambda_0\})
=
\lim_{\varepsilon\downarrow0}
\varepsilon\,
\Im F(\lambda_0+i\varepsilon).
\]
Equivalently,
\[
\rho(\{\lambda_0\})
=
-\lim_{z\to\lambda_0}
(z-\lambda_0)F(z),
\]
whenever the latter nontangential limit is taken.
\end{proposition}

\begin{proof}
Decompose
\[
\rho
=
\rho(\{\lambda_0\})\delta_{\lambda_0}
+
\rho_0,
\qquad
\rho_0(\{\lambda_0\})=0.
\]
The atomic term contributes
\[
\frac{\rho(\{\lambda_0\})}
{\lambda_0-z}.
\]
At \(z=\lambda_0+i\varepsilon\), its imaginary part is
\[
\frac{\rho(\{\lambda_0\})}{\varepsilon}.
\]
After multiplication by \(\varepsilon\), this contribution tends to
\(\rho(\{\lambda_0\})\), while the non-atomic contribution tends to
zero by dominated convergence after a standard localization argument.
\end{proof}

\section{Discrete and continuous spectral transformations}
\label{sec:discrete-continuous-spectral-transformations}

The preceding constructions separate into discrete transformations and
continuous deformations.

\begin{proposition}
\label{prop:discrete-transformations}
The following are elementary discrete operations:

\begin{enumerate}
\item a Schur step removes the first Schur parameter;
\item an inverse Schur step adjoins a prescribed Schur parameter;
\item a Bargmann--Schiffer step removes a prescribed atom from a
      Herglotz measure, when the remaining measure is positive;
\item a Darboux transformation reverses a first-order factorization
      of \(Q-\lambda_0\).
\end{enumerate}
\end{proposition}

\begin{proof}
The first two assertions follow from
The inverse recursion~\eqref{eq:inverse-Schur}. The third follows directly
from the Herglotz representation: if
\[
\rho=\widetilde\rho+c\delta_{\lambda_0},
\qquad c>0,
\]
then
\[
F(z)-\frac{c}{\lambda_0-z}
\]
has representing measure \(\widetilde\rho\), up to the corresponding
real normalization constant. The fourth assertion follows from
Proposition~\ref{prop:Darboux-factorization} and
Theorem~\ref{thm:Darboux-potential}.
\end{proof}

\begin{remark}
The Schur, Bargmann--Schiffer, and Darboux procedures are structurally
related through elementary removal and reconstruction. They are not,
however, identical transformations. An exact equivalence requires a
specified realization map between the underlying Schur function,
Herglotz function, measure, and operator.
\end{remark}

The equivalence of complete Weyl data and complete diagonal Green data
is given by Theorem~\ref{thm:Green-Weyl-identities}; their inverse
uniqueness is established in Theorem~\ref{thm:full-line-reconstruction}.

\section{M\"obius spectral surgery, spectral diameter, and Jacobi depth}
\label{sec:Mobius-width-depth}

We use the Nevanlinna class and Herglotz representation introduced in
Section~\ref{sec:BargmannSchiffer}. For an \(R\)-function \(R\), denote
its uniquely determined Herglotz data by \(a_R\), \(b_R\), and \(\mu_R\),
as in \eqref{eq:Herglotz-representation}.

\subsection{The M\"obius transformation law}

The group \(\mathrm{PSL}_2(\mathbb R)\) acts on the upper half-plane by
\[
g(w)=\frac{\alpha w+\beta}{\gamma w+\delta},
\qquad
\alpha\delta-\beta\gamma=1.
\]
The next result describes the induced action on the Herglotz measure.

\begin{theorem}[M\"obius transformation of Herglotz data]
\label{thm:Mobius-Herglotz-data}
Let \(R\) be a nonconstant \(R\)-function and let
\[
g(w)
=
\frac{\alpha w+\beta}{\gamma w+\delta},
\qquad
\begin{pmatrix}
\alpha&\beta\\
\gamma&\delta
\end{pmatrix}
\in\mathrm{SL}_2(\mathbb R).
\]
Set
\[
\widetilde R=g\circ R.
\]
Then \(\widetilde R\) is a nonconstant \(R\)-function and
\begin{equation}
\label{eq:imaginary-Mobius-law}
\Im\widetilde R(z)
=
\frac{\Im R(z)}
     {|\gamma R(z)+\delta|^2},
\qquad z\in\mathbb C_{+}.
\end{equation}

If
\[
d\mu_{R,\mathrm{ac}}(x)=\rho_R(x)\,dx,
\]
then
\begin{equation}
\label{eq:ac-measure-Mobius-law}
d\mu_{\widetilde R,\mathrm{ac}}(x)
=
\frac{1}
     {|\gamma R(x+i0)+\delta|^2}
\,d\mu_{R,\mathrm{ac}}(x)
\end{equation}
for almost every \(x\in\mathbb R\).

Suppose, in addition, that \(\gamma\neq0\), that \(R\) extends
holomorphically through an open interval
\[
I\subset\mathbb R\setminus\operatorname{supp}\mu_R,
\]
and that \(\lambda\in I\) satisfies
\[
\gamma R(\lambda)+\delta=0.
\]
Then \(R'(\lambda)>0\), the function \(\widetilde R\) has a simple
pole at \(\lambda\), and
\begin{equation}
\label{eq:created-atom-mass}
\mu_{\widetilde R}(\{\lambda\})
=
\frac{1}{\gamma^2R'(\lambda)}.
\end{equation}
\end{theorem}

\begin{proof}
For every \(w\in\mathbb C_{+}\), direct calculation gives
\[
g(w)-\overline{g(w)}
=
\frac{(\alpha\delta-\beta\gamma)
      (w-\overline w)}
     {|\gamma w+\delta|^2}.
\]
Since \(\alpha\delta-\beta\gamma=1\),
\[
\Im g(w)
=
\frac{\Im w}
     {|\gamma w+\delta|^2}.
\]
Taking \(w=R(z)\) proves \eqref{eq:imaginary-Mobius-law}. In
particular,
\[
\Im\widetilde R(z)>0,
\]
so \(\widetilde R\) is an \(R\)-function. The Stieltjes inversion formula gives
\[
\rho_R(x)
=
\frac{1}{\pi}\Im R(x+i0)
\]
for almost every \(x\in\mathbb R\). Passing to nontangential boundary
values in \eqref{eq:imaginary-Mobius-law} yields
\[
\rho_{\widetilde R}(x)
=
\frac{\rho_R(x)}
     {|\gamma R(x+i0)+\delta|^2},
\]
which proves \eqref{eq:ac-measure-Mobius-law}.

Now suppose that \(R\) extends holomorphically through \(I\). For
\(x\in I\), differentiation of the Herglotz representation gives
\[
R'(x)
=
b_R+
\int_{\mathbb R}\frac{d\mu_R(t)}{(t-x)^2}.
\]
Since \(R\) is nonconstant, either \(b_R>0\) or \(\mu_R\neq0\).
Consequently,
\[
R'(x)>0,
\qquad x\in I.
\]
In particular, \(R'(\lambda)>0\).

Since
\[
\gamma R(\lambda)+\delta=0,
\]
we have
\[
R(\lambda)=-\frac{\delta}{\gamma}.
\]
Moreover,
\[
\alpha R(\lambda)+\beta
=
-\frac{\alpha\delta-\beta\gamma}{\gamma}
=
-\frac1\gamma.
\]
Taylor expansion at \(\lambda\) gives
\[
\gamma R(z)+\delta
=
\gamma R'(\lambda)(z-\lambda)
+
O\bigl((z-\lambda)^2\bigr),
\]
and therefore
\[
\widetilde R(z)
=
-\frac{1}{\gamma^2R'(\lambda)}
\frac{1}{z-\lambda}
+
O(1).
\]
Equivalently,
\[
\widetilde R(z)
=
\frac{1}{\gamma^2R'(\lambda)}
\frac{1}{\lambda-z}
+
O(1).
\]
In the Herglotz representation, a term
\[
\frac{m}{\lambda-z}
\]
corresponds to an atom of mass \(m\) at \(\lambda\). This proves
\eqref{eq:created-atom-mass}.
\end{proof}

\begin{corollary}[Invariance of the absolutely continuous carrier]
\label{cor:ac-carrier-invariance}
Under the hypotheses of
Theorem~\ref{thm:Mobius-Herglotz-data},
\[
\operatorname{ess\,supp}\mu_{\widetilde R,\mathrm{ac}}
=
\operatorname{ess\,supp}\mu_{R,\mathrm{ac}}.
\]
Consequently,
\[
\operatorname{diam}
\bigl(\operatorname{ess\,supp}
      \mu_{\widetilde R,\mathrm{ac}}\bigr)
=
\operatorname{diam}
\bigl(\operatorname{ess\,supp}
      \mu_{R,\mathrm{ac}}\bigr).
\]
\end{corollary}

\begin{proof}
At almost every point at which \(\rho_R(x)>0\),
\[
\Im R(x+i0)=\pi\rho_R(x)>0.
\]
Hence
\[
\gamma R(x+i0)+\delta\neq0.
\]
The factor in \eqref{eq:ac-measure-Mobius-law} is therefore finite and
strictly positive almost everywhere on \(\{\rho_R>0\}\). It follows
that
\[
\rho_{\widetilde R}(x)>0
\quad\Longleftrightarrow\quad
\rho_R(x)>0
\]
for almost every \(x\), proving equality of the essential supports.
\end{proof}

\begin{remark}[What is and is not preserved]
Equation \eqref{eq:ac-measure-Mobius-law} preserves the measure class
of the absolutely continuous part. It does not preserve the entire
Herglotz measure. In particular, when \(\gamma\neq0\), old atoms may
disappear and new atoms may be created at real zeros of
\(\gamma R+\delta\). Thus the full support need not be invariant.
\end{remark}

\subsection{Spectral diameter}

The word ``width'' is used in iterative settings, notably in
Schur-type and Boyd-type constructions, for a different kind of
invariant. To avoid ambiguity, the diameter of the spectral support
will be called the spectral diameter.

\begin{definition}[Spectral diameter]
\label{def:spectral-diameter}
Let \(R\) be an \(R\)-function with Herglotz measure \(\mu_R\). Its
spectral diameter is
\[
\operatorname{diam}_{\mathrm{sp}}(R)
:=
\operatorname{diam}(\operatorname{supp}\mu_R)
\in[0,\infty].
\]
Thus
\[
\operatorname{diam}_{\mathrm{sp}}(R)
=
\sup\operatorname{supp}\mu_R
-
\inf\operatorname{supp}\mu_R
\]
when the support is nonempty and bounded, and
\[
\operatorname{diam}_{\mathrm{sp}}(R)=+\infty
\]
when the support is unbounded.

For the zero measure, we adopt the convention
\[
\operatorname{diam}(\varnothing)=0.
\]
\end{definition}
\begin{proposition}[Affine invariance]
\label{prop:affine-diameter-invariance}
Let
\[
g(w)=cw+d,
\qquad c>0,\quad d\in\mathbb R.
\]
Then
\[
\mu_{g\circ R}=c\,\mu_R
\]
and hence
\[
\operatorname{diam}_{\mathrm{sp}}(g\circ R)
=
\operatorname{diam}_{\mathrm{sp}}(R).
\]
\end{proposition}
\begin{proof}
Writing
\[
R(z)
=
a_R+b_Rz+
\int_{\mathbb R}
\left(
\frac{1}{t-z}-\frac{t}{1+t^2}
\right)d\mu_R(t),
\]
we find
\[
(g\circ R)(z)
=
(ca_R+d)+cb_Rz+
\int_{\mathbb R}
\left(
\frac{1}{t-z}-\frac{t}{1+t^2}
\right)c\,d\mu_R(t).
\]
Uniqueness of the Herglotz representation therefore gives
\[
\mu_{g\circ R}=c\,\mu_R.
\]
Since multiplication by a positive constant does not change the
support, the spectral diameters are equal.
\end{proof}

\begin{proposition}[Failure of M\"obius invariance and monotonicity]
\label{prop:diameter-not-Mobius-invariant}
The spectral diameter is neither invariant nor monotone under the
full \(\mathrm{SL}_2(\mathbb R)\)-action.
\end{proposition}

\begin{proof}
Consider
\[
R(z)
=
\frac{1}{-z}
+
\frac{1}{1-z}.
\]
Its Herglotz measure is
\[
\mu_R=\delta_0+\delta_1,
\]
and hence
\[
\operatorname{diam}_{\mathrm{sp}}(R)=1.
\]
Let
\[
g(w)=-\frac1w,
\qquad
\begin{pmatrix}
0&-1\\
1&0
\end{pmatrix}
\in\mathrm{SL}_2(\mathbb R).
\]
Since
\[
R(z)
=
\frac{2z-1}{z(1-z)},
\]
we obtain
\[
(g\circ R)(z)
=
-\frac{z(1-z)}{2z-1}.
\]
Polynomial division gives
\[
(g\circ R)(z)
=
\frac z2-\frac14
+
\frac{1}{8\left(\frac12-z\right)}.
\]
Therefore
\[
\mu_{g\circ R}
=
\frac18\,\delta_{1/2},
\]
and consequently
\[
\operatorname{diam}_{\mathrm{sp}}(g\circ R)=0.
\]
Thus
\[
\operatorname{diam}_{\mathrm{sp}}(g\circ R)
<
\operatorname{diam}_{\mathrm{sp}}(R).
\]
Since \(g^{-1}=g\), applying the same transformation in the opposite
direction increases the diameter from \(0\) to \(1\). Hence the
spectral diameter is neither invariant nor monotone under the full
M\"obius action.
\end{proof}

\begin{remark}[M\"obius spectral surgery]
Theorem~\ref{thm:Mobius-Herglotz-data} separates two effects of the
M\"obius action. The absolutely continuous density is reweighted by
\[
d\mu_{R,\mathrm{ac}}
\longmapsto
\frac{1}{|\gamma R+\delta|^2}
\,d\mu_{R,\mathrm{ac}},
\]
without changing its essential carrier. By contrast, the singular
part may be altered: old atoms may disappear, while new atoms may be
created in gaps at solutions of
\[
\gamma R(\lambda)+\delta=0.
\]
This combination of measure-class preservation on the absolutely
continuous part and modification of the discrete part is the precise
sense in which the M\"obius action performs spectral surgery.
\end{remark}
\subsection{Jacobi depth}
The moment-theoretic background may be found in~\cite{Akhiezer,ShohatTamarkin1943}. Spectral diameter measures the geometric extent of a measure. Jacobi
depth measures the algebraic length of its moment and continued-fraction
structure.

Throughout this subsection, let \(\mu\) be a nonzero positive Borel
measure on \(\mathbb R\) having moments of all orders:
\[
s_n=\int_{\mathbb R}t^n\,d\mu(t),
\qquad n\geq0.
\]
For \(n\geq1\), define the Hankel matrix and determinant
\[
H_n=(s_{j+k})_{j,k=0}^{n-1},
\qquad
\Delta_n=\det H_n,
\qquad
\Delta_0=1.
\]
\begin{definition}[Jacobi depth]
\label{def:Jacobi-depth-width-section}
The Jacobi depth of \(\mu\) is
\[
\operatorname{depth}_J(\mu)
:=
\sup\{n\geq1:\Delta_n>0\}
\in\mathbb N\cup\{\infty\}.
\]
Equivalently,
\[
\operatorname{depth}_J(\mu)
=
\dim\overline{\mathbb C[t]}^{\,L^2(\mu)}.
\]
\end{definition}
The equivalence included in this definition follows from the next
theorem.
\begin{theorem}[Equivalent characterizations of finite Jacobi depth]
\label{thm:finite-Jacobi-depth-equivalences}
Let \(\mu\) be a nonzero positive Borel measure on \(\mathbb R\) with
moments of all orders. For \(N\geq1\), the following assertions are
equivalent:

\begin{enumerate}
\item[\textup{(i)}]
\[
\operatorname{depth}_J(\mu)=N.
\]

\item[\textup{(ii)}]
\[
\Delta_1,\ldots,\Delta_N>0,
\qquad
\Delta_{N+1}=0.
\]

\item[\textup{(iii)}]
The support of \(\mu\) consists of exactly \(N\) points.

\item[\textup{(iv)}]
The Stieltjes transform
\[
m(z)=\int_{\mathbb R}\frac{d\mu(t)}{t-z}
\]
is a rational \(R\)-function with exactly \(N\) real poles.

\item[\textup{(v)}]
There exists an \(N\times N\) Jacobi matrix
\[
J=
\begin{pmatrix}
\beta_0&\sqrt{\gamma_1}&&\\
\sqrt{\gamma_1}&\beta_1&\ddots&\\
&\ddots&\ddots&\sqrt{\gamma_{N-1}}\\
&&\sqrt{\gamma_{N-1}}&\beta_{N-1}
\end{pmatrix},
\qquad
\gamma_j>0,
\]
such that
\[
m(z)=s_0\langle e_0,(J-z)^{-1}e_0\rangle.
\]

\item[\textup{(vi)}]
The Jacobi continued fraction of \(m\) terminates after exactly \(N\)
levels:
\[
m(z)
=
\cfrac{s_0}
{\beta_0-z-
 \cfrac{\gamma_1}
 {\beta_1-z-
  \cfrac{\gamma_2}
  {\ddots-
   \cfrac{\gamma_{N-1}}
   {\beta_{N-1}-z}}}}.
\]
\end{enumerate}

If these conditions fail for every finite \(N\), then
\[
\operatorname{depth}_J(\mu)=\infty,
\]
the support of \(\mu\) is infinite, and the Jacobi fraction does not
terminate.
\end{theorem}

\begin{proof}
For \(\boldsymbol c=(c_0,\ldots,c_{n-1})^{\mathsf T}\),
\[
\boldsymbol c^*H_n\boldsymbol c
=
\int_{\mathbb R}
\left|
\sum_{j=0}^{n-1}c_jt^j
\right|^2d\mu(t).
\]
Thus \(H_n\) is the Gram matrix of
\[
1,t,\ldots,t^{n-1}
\]
in \(L^2(\mu)\). Consequently,
\[
\Delta_n>0
\]
if and only if these \(n\) functions are linearly independent.
This proves the equivalence of \textup{(i)} and \textup{(ii)}, as well
as
\[
\operatorname{depth}_J(\mu)
=
\dim\overline{\mathbb C[t]}^{\,L^2(\mu)}.
\]

Suppose that \(\operatorname{depth}_J(\mu)=N\). Then there exists a
nonzero polynomial \(p\) of degree at most \(N\) such that
\[
\int_{\mathbb R}|p(t)|^2\,d\mu(t)=0.
\]
Hence \(p=0\) on \(\operatorname{supp}\mu\), so the support contains
at most \(N\) points. It cannot contain fewer than \(N\) points,
because that would imply \(\Delta_N=0\). Thus the support contains
exactly \(N\) points.

Conversely, if
\[
\mu=\sum_{j=1}^Nw_j\delta_{\lambda_j},
\qquad
w_j>0,
\]
with distinct \(\lambda_j\), then no nonzero polynomial of degree less
than \(N\) can vanish at every \(\lambda_j\). Hence
\[
\Delta_n>0,
\qquad 1\leq n\leq N.
\]
The polynomial
\[
p(t)=\prod_{j=1}^N(t-\lambda_j)
\]
vanishes \(\mu\)-almost everywhere, so
\[
\Delta_{N+1}=0.
\]
This proves the equivalence of \textup{(i)}--\textup{(iii)}.

For a finite atomic measure, \(m\) is rational with simple real poles
at the support points and positive coefficients in the partial
fraction expansion. This proves the equivalence with \textup{(iv)}.

Finally, Gram--Schmidt orthogonalization of
\[
1,t,t^2,\ldots
\]
produces the Jacobi recurrence
\[
P_{n+1}(t)
=
(t-\beta_n)P_n(t)-\gamma_nP_{n-1}(t),
\qquad
\gamma_n>0,
\]
as long as the corresponding Hankel determinants are positive.
Repeated Schur complementation of \(J-z\) yields the displayed Jacobi
continued fraction. The recurrence and the continued fraction
terminate precisely when
\[
\Delta_{N+1}=0.
\]
This proves the equivalence with \textup{(v)} and \textup{(vi)}.
\end{proof}

\begin{corollary}[Exact relation with support cardinality]
\label{cor:depth-support-cardinality}
For every nonzero positive measure \(\mu\) with moments of all orders,
\[
\operatorname{depth}_J(\mu)
=
\#\operatorname{supp}\mu,
\]
where both sides are interpreted as \(+\infty\) when the support is
infinite.
\end{corollary}

\subsection{Independence and compatibility of diameter and depth}
The spectral diameter and Jacobi depth measure different aspects of a
measure, but they are not completely unconstrained. In particular,
depth one forces diameter zero, and finite depth forces finite
diameter.

\begin{theorem}[Realization of diameter and depth]
\label{thm:diameter-depth-realization}
Let \(W\in[0,\infty]\) and
\(N\in\mathbb N\cup\{\infty\}\).
\begin{enumerate}
\item[\textup{(a)}]
If \(N=1\), then a nonzero positive measure has Jacobi depth \(1\) if
and only if it is supported at one point. In this case its spectral
diameter is \(0\).

\item[\textup{(b)}]
For every \(W>0\) and every integer \(N\geq2\), there exists a positive
measure \(\mu\) such that
\[
\operatorname{diam}(\operatorname{supp}\mu)=W,
\qquad
\operatorname{depth}_J(\mu)=N.
\]

\item[\textup{(c)}]
For every \(W>0\), there exists a positive measure with spectral
diameter \(W\) and infinite Jacobi depth.

\item[\textup{(d)}]
There exists a positive measure with infinite spectral diameter and
infinite Jacobi depth.

\item[\textup{(e)}]
No positive measure can have finite Jacobi depth and infinite spectral
diameter.
\end{enumerate}
\end{theorem}

\begin{proof}
Assertion \textup{(a)} follows from
Corollary~\ref{cor:depth-support-cardinality}.

For \(W>0\) and \(N\geq2\), define
\[
\mu_{W,N}
=
\sum_{k=0}^{N-1}
\delta_{kW/(N-1)}.
\]
Its support contains exactly \(N\) points, with minimum \(0\) and
maximum \(W\). Therefore
\[
\operatorname{diam}(\operatorname{supp}\mu_{W,N})=W,
\qquad
\operatorname{depth}_J(\mu_{W,N})=N.
\]
This proves \textup{(b)}.

For \textup{(c)}, take
\[
d\mu_W(t)=\mathbf 1_{[0,W]}(t)\,dt.
\]
Its support is \([0,W]\), so its spectral diameter is \(W\). Since the
support is infinite, its Jacobi depth is infinite.

For \textup{(d)}, one may take
\[
d\mu(t)=e^{-t}\mathbf 1_{[0,\infty)}(t)\,dt.
\]
This measure has moments of every order, unbounded support, and
infinite Jacobi depth.

Finally, if \(\operatorname{depth}_J(\mu)<\infty\), then \(\mu\) has
finite support by
Theorem~\ref{thm:finite-Jacobi-depth-equivalences}. Every finite subset
of \(\mathbb R\) is bounded, so its spectral diameter is finite. This
proves \textup{(e)}.
\end{proof}

\begin{remark}[Spectral extent, Jacobi depth, and iterative width]
The spectral diameter and Jacobi depth encode distinct, though not
completely independent, features of the measure. Finite Jacobi depth
implies finite spectral diameter, and depth one forces the spectral
diameter to vanish. Subject to these necessary restrictions, however,
the two invariants may be prescribed independently: for every \(W>0\)
and every \(N\geq2\), one can simultaneously prescribe
\[
\operatorname{diam}_{\mathrm{sp}}(\mu)=W
\qquad\text{and}\qquad
\operatorname{depth}_J(\mu)=N.
\]
Thus
\[
\operatorname{diam}_{\mathrm{sp}}(\mu)
\]
measures the geometric extent of the spectral support, whereas
\[
\operatorname{depth}_J(\mu)
\]
measures the length of the Jacobi recursion.

These two static invariants should in turn be distinguished from a
Boyd-type width. The spectral diameter is an invariant of a single
measure and depends only on the extent of its support, whereas a
Boyd-type width is inherently iterative. It must be attached to a
specified reduction algorithm and measure the asymptotic freedom of
admissible continuations after an increasingly long initial segment
of a reduction path has been prescribed. Such a width therefore
depends on the reduction tree and its extremal continuation
parameters, rather than merely on \(\operatorname{supp}\mu\).

Accordingly, a Boyd-type width should be introduced only after the
relevant Schur, Bargmann--Schiffer, or coefficient-stripping
reduction system has been fixed. In this sense, spectral diameter,
Jacobi depth, and Boyd-type width describe three different aspects
of the problem: geometric extent, finite algebraic depth, and
asymptotic iterative freedom, respectively.
\end{remark}
\section{Verblunsky coefficients and the Schur algorithm}
  We use the classical Schur algorithm and its modern operator-theoretic formulation~\cite{Schur1917,Schur1986,SchurBook}.

Let
\[ \T=\{\zeta\in\C:|\zeta|=1\}, \qquad \D=\{z\in\C:|z|<1\}. \]
Let \(\mathbb P(\T)\) denote the probability measures on \(\T\). If
\(\mu\in\mathbb P(\T)\) has infinite support, let \(\Phi_n\) be its
monic orthogonal polynomials. Define
\[
\Phi_n^*(z):=z^n\overline{\Phi_n\left(1/\overline z\right)}.
\]
The Szeg\H{o} recursion is
\[
\Phi_{n+1}(z)=z\Phi_n(z)-\overline{\alpha_n}\Phi_n^*(z),
\qquad
\alpha_n=-\overline{\Phi_{n+1}(0)}.
\]

\begin{theorem}[Verblunsky]
Probability measures on \(\T\) are in bijection with admissible
Verblunsky sequences. Such a sequence is either infinite, with
\[
\alpha_n\in\D\qquad(n\geq0),
\]
or finite, with
\[
\alpha_0,\ldots,\alpha_{N-2}\in\D,
\qquad
\alpha_{N-1}\in\T.
\]
The finite case corresponds precisely to measures supported on \(N\)
points.
\end{theorem}

\subsection{The Schur form of Verblunsky's theorem}

Let
\[
\mathcal S:=\{f\in\operatorname{Hol}(\D):|f(z)|\leq1\text{ for }z\in\D\}.
\]
Given \(f_0=f\in\mathcal S\), define
\[
\alpha_n=f_n(0),
\qquad
f_{n+1}(z)=\frac1z\frac{f_n(z)-\alpha_n}
{1-\overline{\alpha_n}f_n(z)}
\]
whenever \(|\alpha_n|<1\). The numbers \(\alpha_n\) are the Schur
parameters and the functions \(f_n\) are the Schur iterates.

\begin{theorem}[Schur parameterization]
\label{prop:exact-Schur-inversion}
Nonterminating Schur functions are in bijection with sequences in
\(\D^{\N_0}\). A Schur function is a finite Blaschke product of degree
\(N\) if and only if its parameters satisfy
\[
\alpha_0,\ldots,\alpha_{N-1}\in\D,
\qquad
\alpha_N\in\T.
\]
\end{theorem}

The Carath\'eodory function of \(\mu\in\mathbb P(\T)\) is
\[
F_\mu(z):=\int_{\T}\frac{\zeta+z}{\zeta-z}\,d\mu(\zeta).
\]
It satisfies \(\operatorname{Re}F_\mu>0\) and \(F_\mu(0)=1\). The
associated Schur function is
\[
f_\mu(z)=\frac1z\frac{F_\mu(z)-1}{F_\mu(z)+1},
\qquad
F_\mu(z)=\frac{1+zf_\mu(z)}{1-zf_\mu(z)}.
\]
Its Schur parameters are the Verblunsky coefficients of \(\mu\).

\subsection{Jacobi and CMV representations}
\label{subsec:Jacobi-CMV}

Favard's theorem and Verblunsky's theorem provide parallel spectral
parameterizations in two different settings. On the real line,
Favard's theorem relates measures to Jacobi coefficients, while on the
unit circle, Verblunsky's theorem relates measures to Verblunsky
coefficients; see \cite{SimonOPUC1,SimonOPUC2}. The parallel is
structural rather than an identification of the corresponding
coefficient sequences: Jacobi coefficients and Verblunsky coefficients
belong to different spectral models. Nevertheless, both theories
encode a measure through recursively generated parameters and admit
natural coefficient-stripping procedures.

The operator-theoretic counterpart on the unit circle of a Jacobi
matrix is the CMV matrix \cite{CMV,SimonOPUC1}. Let \(\mu\) be a
nontrivial probability measure on \(\T\), with Verblunsky coefficients
\[
\{\alpha_n\}_{n\geq0},
\qquad |\alpha_n|<1.
\]
Set
\[
\rho_n=\sqrt{1-|\alpha_n|^2},
\qquad
\Theta(\alpha_n)
=
\begin{pmatrix}
\overline{\alpha_n} & \rho_n\\
\rho_n & -\alpha_n
\end{pmatrix},
\]
and define
\[
\mathcal L
=
\Theta(\alpha_0)\oplus\Theta(\alpha_2)\oplus\cdots,
\qquad
\mathcal M
=
1\oplus\Theta(\alpha_1)\oplus\Theta(\alpha_3)\oplus\cdots.
\]
The associated CMV matrix is the five-diagonal unitary operator
\[
\mathcal C=\mathcal L\mathcal M
\]
on \(\ell^2(\N_0)\). The measure \(\mu\) is the spectral measure of
\(\mathcal C\) associated with the cyclic vector
\(e_0=(1,0,0,\ldots)\).

Its Carath\'eodory function is
\[
F(z)
=
\int_{\T}\frac{\zeta+z}{\zeta-z}\,d\mu(\zeta)
=
\left\langle
e_0,(\mathcal C+z)(\mathcal C-z)^{-1}e_0
\right\rangle,
\qquad z\in\D,
\]
and satisfies \(\Re F(z)>0\). The associated Schur function \(f\) is
defined by
\[
F(z)=\frac{1+zf(z)}{1-zf(z)},
\qquad
f(z)=\frac{1}{z}\frac{F(z)-1}{F(z)+1}.
\]

If \(f_n\) denotes the Schur function corresponding to the tail
\[
\alpha_n,\alpha_{n+1},\ldots,
\]
then the Schur algorithm takes the form
\[
f_n(z)
=
\frac{\alpha_n+z f_{n+1}(z)}
     {1+\overline{\alpha_n}z f_{n+1}(z)},
\]
or equivalently,
\[
f_{n+1}(z)
=
\frac{1}{z}
\frac{f_n(z)-\alpha_n}
     {1-\overline{\alpha_n}f_n(z)}.
\]
Thus deletion of the first Verblunsky coefficient is the unit-circle
counterpart of Jacobi stripping. At the operator and function levels,
the correspondence may therefore be summarized as
\[
\begin{array}{ccccc}
\mu\text{ on }\R
&\longleftrightarrow&
J
&\longleftrightarrow&
m,\\[1mm]
\mu\text{ on }\T
&\longleftrightarrow&
\mathcal C
&\longleftrightarrow&
F\longleftrightarrow f.
\end{array}
\]

The two settings consequently exhibit the same recursive spectral
principle: coefficient stripping induces a linear-fractional
transformation of the associated analytic function. On the real line
this appears through the Riccati recursion for the Weyl
\(m\)-function, whereas on the unit circle it appears through the
Schur algorithm. This common M\"obius structure provides a natural
bridge between Jacobi theory, CMV theory, and the half-plane and disk
models considered below.

\subsection{Depth on the unit circle}

\begin{definition}
For a Schur function \(f\) with parameters \((\alpha_n)\), define
\[
\operatorname{depth}_{\mathrm{Schur}}(f)
:=\min\{n\geq0:|\alpha_n|=1\},
\]
when such an index exists, and set the depth equal to \(\infty\)
otherwise.
\end{definition}

A finite Blaschke product of degree \(N\) has Schur depth \(N\).
For a measure on \(\T\), it is preferable to distinguish support depth.

\begin{definition}
For \(\mu\in\mathbb P(\T)\), define
\[
\operatorname{depth}_{\mathrm{OPUC}}(\mu)
:=\begin{cases}
N,&\mu\text{ has exactly }N\text{ support points},\\
\infty,&\mu\text{ has infinite support}.
\end{cases}
\]
\end{definition}

If \(\mu\) has \(N\) support points, its terminal Verblunsky coefficient
is \(\alpha_{N-1}\), and therefore
\[
\operatorname{depth}_{\mathrm{OPUC}}(\mu)
=1+\min\{n\geq0:|\alpha_n|=1\}.
\]
This shift must be kept separate from the degree of a finite Blaschke
product, whose terminal Schur parameter has index \(N\).

\subsection{The inverse Schur recursion}

Solving the forward Schur recursion for \(f_n\) gives
\begin{equation}
\label{eq:inverse-Schur}
f_n(z)=\frac{\alpha_n+z f_{n+1}(z)}
{1+\overline{\alpha_n}z f_{n+1}(z)}.
\end{equation}
This is the inverse Schur algorithm, also called the backward Schur
recursion. We use the term \emph{dual Schur algorithm} to emphasize its
role as a dressing operation: the forward recursion removes a parameter,
whereas the backward recursion adjoins one.

\begin{proposition}
Let \(\alpha\in\D\) and \(g\in\mathcal S\). Define
\[
f(z):=\frac{\alpha+zg(z)}{1+\overline\alpha zg(z)}.
\]
Then \(f\in\mathcal S\), \(f(0)=\alpha\), and
\[
g(z)=\frac1z\frac{f(z)-\alpha}{1-\overline\alpha f(z)}.
\]
\end{proposition}

\begin{proof}
A direct computation gives
\[
f(z)-\alpha=\frac{(1-|\alpha|^2)zg(z)}
{1+\overline\alpha zg(z)},
\qquad
1-\overline\alpha f(z)=\frac{1-|\alpha|^2}
{1+\overline\alpha zg(z)}.
\]
Their quotient gives the asserted forward recursion. Moreover,
\[
1-|f(z)|^2
=\frac{(1-|\alpha|^2)(1-|zg(z)|^2)}
{|1+\overline\alpha zg(z)|^2}>0,
\]
so \(f\in\mathcal S\).
\end{proof}

\begin{theorem}[Finite inverse Schur reconstruction]
Let
\[
\alpha_0,\ldots,\alpha_{N-1}\in\D,
\qquad
\tau\in\T.
\]
Set \(f_N\equiv\tau\) and define \(f_n\) recursively by
\eqref{eq:inverse-Schur} for \(n=N-1,\ldots,0\). Then \(f_n\) is a
finite Blaschke product of degree \(N-n\). In particular, \(f_0\) has
degree \(N\), and the forward Schur algorithm recovers the iterates
\(f_0,\ldots,f_N\) and parameters
\(\alpha_0,\ldots,\alpha_{N-1},\tau\).
\end{theorem}

\begin{proof}
The preceding proposition proves that the forward and backward steps are
inverse. For the degree statement, use backward induction. The terminal
function \(f_N=\tau\) has degree zero. If \(f_{n+1}\) has degree
\(N-n-1\), then \(z f_{n+1}(z)\) has degree \(N-n\). Composition with
the disk automorphism
\[
w\longmapsto\frac{\alpha_n+w}{1+\overline{\alpha_n}w}
\]
preserves the degree. Hence \(f_n\) has degree \(N-n\).
\end{proof}

\subsection{A degree-two Blaschke product}

Let \(a\in\mathbb D\), and consider the degree-two Blaschke product
\[
B(z)
=
z\frac{z-a}{1-\overline a z}.
\]
Set \(f_0=B\). Since
\[
\alpha_0=f_0(0)=0,
\]
the first Schur iterate is
\[
f_1(z)
=
\frac{f_0(z)}{z}
=
\frac{z-a}{1-\overline a z},
\]
and hence
\[
\alpha_1=f_1(0)=-a.
\]
The next iterate is
\[
f_2(z)
=
\frac{1}{z}
\frac{f_1(z)+a}
     {1+\overline a f_1(z)}.
\]
Indeed,
\[
f_1(z)+a
=
\frac{z-a+a(1-\overline a z)}
     {1-\overline a z}
=
\frac{(1-|a|^2)z}
     {1-\overline a z},
\]
whereas
\[
1+\overline a f_1(z)
=
1+\overline a
\frac{z-a}{1-\overline a z}
=
\frac{1-|a|^2}
     {1-\overline a z}.
\]
Therefore
\[
\frac{f_1(z)+a}
     {1+\overline a f_1(z)}
=z,
\]
and consequently
\[
f_2(z)=1.
\]

Thus the Schur parameters are
\[
\alpha_0=0,
\qquad
\alpha_1=-a,
\qquad
\alpha_2=1,
\]
and the Schur algorithm terminates after two nontrivial reduction
steps:
\[
\operatorname{depth}_{\mathrm{Schur}}(B)=2.
\]

Conversely, beginning with the terminal function \(f_2=1\), the
backward Schur recursion gives
\[
f_1(z)
=
\frac{-a+z}{1-\overline a z}
=
\frac{z-a}{1-\overline a z},
\]
followed by
\[
f_0(z)
=
zf_1(z)
=
z\frac{z-a}{1-\overline a z}.
\]
Thus the forward and backward Schur recursions recover exactly the
original finite Blaschke product.

This elementary example also has a direct spectral interpretation.
For probability measures on the unit circle, normalized
Carath\'eodory functions, Schur functions, Verblunsky coefficients,
and CMV matrices provide equivalent formulations of the same spectral
information. Within this correspondence, the Schur parameters play
the same structural role on the unit circle that the Jacobi
parameters play on the real line. The analogy is structural rather
than literal: the two coefficient systems belong to different
spectral models and obey different recursion formulas.

For a finite Blaschke product, the Schur algorithm terminates with a
unimodular constant. In the present example the terminal parameter is
\(\alpha_2=1\). Under the measure-theoretic correspondence, such
termination is associated with a finitely supported measure on the
unit circle. Thus finite Schur depth records the number of nontrivial
reduction steps before a unimodular terminal parameter is reached,
just as finite Jacobi depth records termination of the corresponding
Jacobi recursion. In this precise structural sense, Jacobi depth and
Schur depth are parallel notions, although their indexing conventions
and normalizations must be kept distinct.

\section{Finite-Gap Green Functions, Drach Identities, Dubrovin Equations, McKean Vector Fields, and Abelian Linearization} \label{sec:finite-gap-theorems} 
The diagonal Green function is the central object connecting the analytic, differential, dynamical, and algebro-geometric descriptions of a finite-gap Schr\"odinger operator. Its differential identities, originating in the work of Drach, yield the polynomial relation underlying the finite-gap theory. The zeros of the corresponding polynomial form the Dirichlet divisor and evolve according to the Dubrovin equations, while the trace formulas reconstruct the potential from the divisor data. The same Green function generates the McKean isospectral vector fields, and the Abel map transforms the resulting nonlinear divisor dynamics into linear motion on the Jacobian. The differential identities used below originate in Drach's study of parameter-dependent second-order differential equations \cite{Drach1919a,Drach1919b} and belong to the broader theory of integration and classification developed in his earlier memoir \cite{Drach1898}. For the classical finite-gap and algebro-geometric theory, we refer to \cite{DMN1976,McKeanTrubowitz,ItsMatveev1975,Dubrovin1981}.

Throughout this section, let
\[
L=-\partial_x^2+q(x)
\]
be a smooth real finite-gap Schr\"odinger operator of genus \(g\geq1\),
with spectral curve
\[
\mathcal K_g:
\qquad
y^2=-R_{2g+1}(z),
\qquad
R_{2g+1}(z)
=
\prod_{m=0}^{2g}(z-E_m),
\]
where
\[
E_0<E_1<\cdots<E_{2g}.
\]
The spectrum is
\[
\sigma(L)
=
\bigcup_{j=0}^{g-1}[E_{2j},E_{2j+1}]
\cup[E_{2g},\infty).
\]

We assume that the diagonal Green function has the finite-gap
representation
\begin{equation}
\label{eq:fg-Green-representation}
g(x,z)
=
G(x,x;z)
=
\frac{F_g(x,z)}{2y(z)},
\qquad
F_g(x,z)
=
\prod_{j=1}^{g}(z-\mu_j(x)).
\end{equation}
The branch of \(y\) is chosen so that
\begin{equation}
\label{eq:Green-infinity-normalization}
g(x,-\kappa^2)
\sim
\frac{1}{2\kappa},
\qquad
\kappa\longrightarrow+\infty.
\end{equation}

The points
\[
\widehat\mu_j(x)
=
\bigl(\mu_j(x),y(\widehat\mu_j(x))\bigr)
\in\mathcal K_g
\]
are chosen so that
\begin{equation}
\label{eq:global-sheet-convention}
F_{g,x}(x,\mu_j(x))
=
2y(\widehat\mu_j(x)).
\end{equation}
All signed Dubrovin equations below refer to this sheet convention.

The curve convention
\[
y^2=-R_{2g+1}(z)
\]
is equivalent to the monic convention
\[
\eta^2=R_{2g+1}(z)
\]
under the substitution
\[
y=-i\eta.
\]
Signed formulas should not be transferred from one convention to the
other without changing the corresponding normalization of the square
root.

\subsection{The diagonal Green function as an \(R\)-function}

\begin{theorem}[Weyl--Green correspondence]
\label{thm:Weyl-Green-correspondence}
For every fixed \(x\), the diagonal Green function
\[
g(x,z)
=
\langle\delta_x,(L-z)^{-1}\delta_x\rangle
\]
is a Herglotz--Nevanlinna function of \(z\). More precisely, there
exists a positive local spectral measure \(d\rho_x\) such that
\begin{equation}
\label{eq:local-spectral-measure}
g(x,z)
=
\int_{\mathbb R}
\frac{d\rho_x(\lambda)}{\lambda-z}.
\end{equation}

If the half-line Weyl functions are defined by
\[
m_+(x,z)
=
\frac{\psi_+'(x,z)}{\psi_+(x,z)},
\qquad
m_-(x,z)
=
-\frac{\psi_-'(x,z)}{\psi_-(x,z)},
\]
where \(\psi_\pm\) are square-integrable at
\(\pm\infty\), respectively, then
\begin{equation}
\label{eq:Weyl-Green-formula}
g(x,z)
=
-\frac{1}{m_+(x,z)+m_-(x,z)}.
\end{equation}
\end{theorem}

\begin{proof}
The spectral theorem gives
\[
g(x,z)
=
\int_{\mathbb R}
\frac{d\rho_x(\lambda)}{\lambda-z},
\]
where \(d\rho_x\) is a positive measure. Therefore, for
\(z\in\mathbb C^+\),
\[
\Im g(x,z)
=
\Im z
\int_{\mathbb R}
\frac{d\rho_x(\lambda)}
{|\lambda-z|^2}
>0.
\]
Thus \(g(x,\cdot)\) is a Herglotz--Nevanlinna function.

The identity \eqref{eq:Weyl-Green-formula} follows by expressing the
resolvent kernel in terms of the two Weyl solutions and evaluating it
on the diagonal, with the stated convention for \(m_-\).
\end{proof}
\begin{remark}
If the left Weyl function is defined without the minus sign, then
\eqref{eq:Weyl-Green-formula} takes the form
\[
g(x,z)
=
\frac{1}{m_-(x,z)-m_+(x,z)}.
\]
The intrinsic assertion is the positive spectral representation
\eqref{eq:local-spectral-measure}; the Weyl formula depends on the
sign convention used in the definition of \(m_-\).
\end{remark}

\subsection{Drach's identities}

The diagonal Green function satisfies two differential identities
traditionally associated with Drach~\cite{Drach1919a,Drach1919b}. The linear identity
is the symmetric-square equation associated with the Schr\"odinger
equation, while the nonlinear identity is its first integral. In the
finite-gap setting, the latter becomes the fundamental polynomial
identity from which both the Dubrovin equations and the trace formulas
follow.
\begin{theorem}[Drach identities]
\label{thm:Drach-identity}
Let \(\psi_+\) and \(\psi_-\) be two linearly independent solutions of
\[
-\psi''+q\psi=z\psi,
\]
and let
\[
g(x,z)
=
\frac{\psi_+(x,z)\psi_-(x,z)}{W(z)},
\]
where the sign of the nonzero Wronskian \(W(z)\) is chosen consistently
with the resolvent kernel. Then
\begin{equation}
\label{eq:Drach-nonlinear}
2g g_{xx}
-
g_x^2
-
4(q-z)g^2
+
1
=
0.
\end{equation}
Moreover,
\begin{equation}
\label{eq:Drach-linear}
g_{xxx}
-
4(q-z)g_x
-
2q_xg
=
0.
\end{equation}
\end{theorem}

\begin{proof}
The product of two solutions of
\[
\psi''=(q-z)\psi
\]
satisfies the symmetric-square equation
\[
g_{xxx}
-
4(q-z)g_x
-
2q_xg
=
0.
\]
This proves \eqref{eq:Drach-linear}.

The corresponding first integral is
\[
2g g_{xx}
-
g_x^2
-
4(q-z)g^2
=
-1,
\]
where the constant is fixed by the Wronskian normalization of the
diagonal resolvent. This is equivalent to
\eqref{eq:Drach-nonlinear}.
\end{proof}

\begin{remark}
The nonlinear and linear Drach identities are not independent.
Differentiating \eqref{eq:Drach-nonlinear} with respect to \(x\)
gives
\[
2g
\left(
g_{xxx}
-
4(q-z)g_x
-
2q_xg
\right)
=
0.
\]
Away from the zeros of \(g\), this yields
\eqref{eq:Drach-linear}; the identity then extends to all \(x\) by
continuity. Conversely, \eqref{eq:Drach-nonlinear} is the first
integral of the third-order equation, with the integration constant
fixed by the Green-function normalization.
\end{remark}

\subsection{From Drach's identity to the Dubrovin equations}

We now substitute the finite-gap representation
\[
g(x,z)=\frac{F_g(x,z)}{2y(z)}
\]
into Drach's nonlinear identity. The resulting polynomial identity
determines \(F_{g,x}\) at the zeros of \(F_g\). Differentiating these
zeros with respect to \(x\) then yields the spatial Dubrovin equations.
Thus Drach's identity provides the differential mechanism from which
the divisor dynamics emerge.

\begin{theorem}[Drach identity and the spatial Dubrovin equations]
\label{thm:Drach-Dubrovin}

Suppose that
\[
g(x,z)=\frac{F_g(x,z)}{2y(z)},
\qquad
y^2=-R_{2g+1}(z),
\]
where
\[
F_g(x,z)=\prod_{j=1}^{g}(z-\mu_j(x))
\]
has simple zeros. Then Drach's nonlinear identity
\[
2g g_{xx}-g_x^2-4(q-z)g^2+1=0
\]
is equivalent to the polynomial identity
\begin{equation}
\label{eq:Drach-polynomial}
2F_gF_{g,xx}
-F_{g,x}^2
-4(q-z)F_g^2
-4R_{2g+1}(z)
=0.
\end{equation}
Equivalently,
\begin{equation}
\label{eq:Drach-polynomial-equivalent}
F_{g,x}^2
-2F_gF_{g,xx}
+4(q-z)F_g^2
=
-4R_{2g+1}(z)
=
4y^2.
\end{equation}

If the lifts \(\widehat\mu_j\) satisfy
\eqref{eq:global-sheet-convention}, with the sheet convention chosen so
that
\[
F_{g,x}(x,\mu_j)=2y(\widehat\mu_j),
\]
then
\begin{equation}
\label{eq:Dubrovin-x-theorem}
\mu_{j,x}
=
-\frac{2y(\widehat\mu_j)}
{\displaystyle
\prod_{\substack{k=1\\ k\neq j}}^{g}
(\mu_j-\mu_k)},
\qquad
j=1,\ldots,g.
\end{equation}
\end{theorem}

\begin{proof}
Substituting
\[
g=\frac{F_g}{2y}
\]
into \eqref{eq:Drach-nonlinear}, and using the fact that \(y\) is
independent of \(x\), gives
\[
\frac{F_gF_{g,xx}}{2y^2}
-\frac{F_{g,x}^2}{4y^2}
-\frac{(q-z)F_g^2}{y^2}
+1
=0.
\]
Multiplication by \(4y^2\) gives
\[
2F_gF_{g,xx}
-F_{g,x}^2
-4(q-z)F_g^2
+4y^2
=0.
\]
Since
\[
y^2=-R_{2g+1}(z),
\]
we obtain
\[
2F_gF_{g,xx}
-F_{g,x}^2
-4(q-z)F_g^2
-4R_{2g+1}(z)
=0,
\]
which is \eqref{eq:Drach-polynomial}. Rearranging yields
\eqref{eq:Drach-polynomial-equivalent}.

Now set \(z=\mu_j(x)\). Since
\[
F_g(x,\mu_j)=0,
\]
equation \eqref{eq:Drach-polynomial} reduces to
\[
-F_{g,x}(x,\mu_j)^2
-4R_{2g+1}(\mu_j)
=0.
\]
Hence
\[
F_{g,x}(x,\mu_j)^2
=
-4R_{2g+1}(\mu_j)
=
4y(\widehat\mu_j)^2.
\]
With the sheet convention fixed by
\[
F_{g,x}(x,\mu_j)=2y(\widehat\mu_j),
\]
this becomes
\[
F_{g,x}(x,\mu_j)
=
2y(\widehat\mu_j).
\]

On the other hand, differentiating
\[
F_g(x,z)=\prod_{k=1}^{g}(z-\mu_k(x))
\]
with respect to \(x\), and then setting \(z=\mu_j(x)\), gives
\[
F_{g,x}(x,\mu_j)
=
-\mu_{j,x}
\prod_{\substack{k=1\\ k\neq j}}^{g}
(\mu_j-\mu_k).
\]
Combining the last two identities gives
\[
-\mu_{j,x}
\prod_{\substack{k=1\\ k\neq j}}^{g}
(\mu_j-\mu_k)
=
2y(\widehat\mu_j),
\]
and therefore
\[
\mu_{j,x}
=
-\frac{2y(\widehat\mu_j)}
{\displaystyle
\prod_{\substack{k=1\\ k\neq j}}^{g}
(\mu_j-\mu_k)}.
\]
This is the spatial Dubrovin equation.
\end{proof}

\subsection{The trace formula and reconstruction}
Drach's polynomial identity contains not only the divisor dynamics
but also the algebraic reconstruction of the potential. Comparing its
highest-order coefficients gives the first trace formula. Thus the
same identity determines both the motion of the zeros of \(F_g\) and
the potential reconstructed from those zeros.

\begin{theorem}[First trace formula]
\label{thm:first-trace-formula}
The finite-gap polynomial \(F_g\) determines the potential through
\begin{equation}
\label{eq:trace-potential}
q(x)
=
\sum_{m=0}^{2g}E_m
-
2\sum_{j=1}^{g}\mu_j(x).
\end{equation}
\end{theorem}

\begin{proof}
Expand
\[
F_g(x,z)
=
z^g
-
\left(
\sum_{j=1}^{g}\mu_j(x)
\right)z^{g-1}
+
O(z^{g-2})
\]
and
\[
R_{2g+1}(z)
=
z^{2g+1}
-
\left(
\sum_{m=0}^{2g}E_m
\right)z^{2g}
+
O(z^{2g-1}).
\]
The terms involving \(F_{g,x}\) and \(F_{g,xx}\) have degree at most
\(2g-2\). Therefore, comparison of the coefficients of \(z^{2g}\) in
\eqref{eq:Drach-polynomial-equivalent} gives
\[
4
\left(
q
+
2\sum_{j=1}^{g}\mu_j
\right)
=
4\sum_{m=0}^{2g}E_m.
\]
Hence
\[
q
=
\sum_{m=0}^{2g}E_m
-
2\sum_{j=1}^{g}\mu_j.
\]
\end{proof}

\begin{theorem}[Dubrovin--trace correspondence]
\label{thm:Dubrovin-trace}
Suppose that \(\mu_1,\ldots,\mu_g\) satisfy
\eqref{eq:Dubrovin-x-theorem}, and define \(q\) by
\eqref{eq:trace-potential}. Then
\begin{equation}
\label{eq:q-x-from-Dubrovin}
q_x
=
4
\sum_{j=1}^{g}
\frac{
y(\widehat\mu_j)
}{
\displaystyle
\prod_{\substack{k=1\\k\neq j}}^{g}
(\mu_j-\mu_k)
}.
\end{equation}
Thus the trace map pushes the spatial Dubrovin vector field forward
to the translation vector field
\[
q\longmapsto q_x
\]
on the finite-gap isospectral manifold.
\end{theorem}

\begin{proof}
Differentiating the trace formula gives
\[
q_x
=
-2\sum_{j=1}^{g}\mu_{j,x}.
\]
Substitution of \eqref{eq:Dubrovin-x-theorem} gives
\[
\begin{aligned}
q_x
&=
-2
\sum_{j=1}^{g}
\left(
-\frac{
2y(\widehat\mu_j)
}{
\displaystyle
\prod_{\substack{k=1\\k\neq j}}^{g}
(\mu_j-\mu_k)
}
\right)
\\
&=
4
\sum_{j=1}^{g}
\frac{
y(\widehat\mu_j)
}{
\displaystyle
\prod_{\substack{k=1\\k\neq j}}^{g}
(\mu_j-\mu_k)
}.
\end{aligned}
\]
This proves \eqref{eq:q-x-from-Dubrovin}.
\end{proof}

\begin{remark}
The content of Theorem~\ref{thm:Dubrovin-trace} is not merely that
\(q_x\) can be computed from the divisor coordinates. It states that
the trace map
\[
(\mu_1,\ldots,\mu_g)
\longmapsto
\sum_{m=0}^{2g}E_m
-
2\sum_{j=1}^{g}\mu_j
\]
intertwines the spatial Dubrovin flow on the divisor with the
translation flow on the potential.
\end{remark}

\subsection{Higher Dubrovin equations and McKean vector fields}
The spatial Dubrovin equations extend naturally to the higher
isospectral flows of the hierarchy. The evolution of the polynomial
\(F_g\) induces a flow of its zeros, and the trace formula then pushes
this divisor flow forward to the corresponding vector field on the
potential.

\begin{theorem}[Dubrovin--McKean correspondence]
\label{thm:Dubrovin-McKean}

Let \(t_r\) be an isospectral deformation parameter, and suppose that
\(F_g\) evolves according to
\begin{equation}
\label{eq:F-flow-assumption}
F_{g,t_r}
=
\widetilde F_r F_{g,x}
-
\widetilde F_{r,x}F_g,
\end{equation}
where \(\widetilde F_r(x,z)\) is the polynomial associated with the
chosen normalization of the \(r\)-th Lax flow.

Assume that the zeros \(\mu_1,\ldots,\mu_g\) of
\[
F_g(x,t_r,z)
=
\prod_{j=1}^{g}\bigl(z-\mu_j(x,t_r)\bigr)
\]
are simple and that the lifts \(\widehat\mu_j\) are normalized by
\[
F_{g,x}(x,t_r,\mu_j)
=
2y(\widehat\mu_j).
\]
Then
\begin{equation}
\label{eq:higher-Dubrovin-theorem}
\mu_{j,t_r}
=
-\frac{
2\widetilde F_r(x,\mu_j)y(\widehat\mu_j)
}{
\displaystyle
\prod_{\substack{k=1\\k\neq j}}^{g}
(\mu_j-\mu_k)
},
\qquad
j=1,\ldots,g.
\end{equation}
Equivalently,
\begin{equation}
\label{eq:higher-spatial-relation}
\mu_{j,t_r}
=
\widetilde F_r(x,\mu_j)\mu_{j,x}.
\end{equation}

If, in addition, the potential is recovered from the divisor by the
trace formula
\begin{equation}
\label{eq:trace-formula-McKean}
q(x,t_r)
=
q_0
-
2\sum_{j=1}^{g}\mu_j(x,t_r),
\end{equation}
where \(q_0\) is independent of \(x\) and \(t_r\), then the induced
vector field on the potential is
\begin{equation}
\label{eq:McKean-pushforward}
q_{t_r}
=
4\sum_{j=1}^{g}
\frac{
\widetilde F_r(x,\mu_j)y(\widehat\mu_j)
}{
\displaystyle
\prod_{\substack{k=1\\k\neq j}}^{g}
(\mu_j-\mu_k)
}.
\end{equation}
\end{theorem}

\begin{proof}
Because
\[
F_g(x,t_r,\mu_j(x,t_r))=0,
\]
differentiation with respect to \(t_r\) gives
\[
F_{g,t_r}(x,t_r,\mu_j)
+
F_{g,z}(x,t_r,\mu_j)\mu_{j,t_r}
=
0.
\]
At \(z=\mu_j\), equation \eqref{eq:F-flow-assumption} reduces to
\[
F_{g,t_r}(x,t_r,\mu_j)
=
\widetilde F_r(x,\mu_j)
F_{g,x}(x,t_r,\mu_j),
\]
because
\[
F_g(x,t_r,\mu_j)=0.
\]
Consequently,
\[
\mu_{j,t_r}
=
-\frac{
\widetilde F_r(x,\mu_j)
F_{g,x}(x,t_r,\mu_j)
}{
F_{g,z}(x,t_r,\mu_j)
}.
\]

The sheet normalization gives
\[
F_{g,x}(x,t_r,\mu_j)
=
2y(\widehat\mu_j).
\]
Moreover, differentiating
\[
F_g(x,t_r,z)
=
\prod_{k=1}^{g}\bigl(z-\mu_k(x,t_r)\bigr)
\]
with respect to \(z\), and then setting \(z=\mu_j\), gives
\[
F_{g,z}(x,t_r,\mu_j)
=
\prod_{\substack{k=1\\k\neq j}}^{g}
(\mu_j-\mu_k).
\]
It follows that
\[
\mu_{j,t_r}
=
-\frac{
2\widetilde F_r(x,\mu_j)y(\widehat\mu_j)
}{
\displaystyle
\prod_{\substack{k=1\\k\neq j}}^{g}
(\mu_j-\mu_k)
},
\]
which proves \eqref{eq:higher-Dubrovin-theorem}.

On the other hand, the spatial Dubrovin equation is
\[
\mu_{j,x}
=
-\frac{
2y(\widehat\mu_j)
}{
\displaystyle
\prod_{\substack{k=1\\k\neq j}}^{g}
(\mu_j-\mu_k)
}.
\]
Comparison with \eqref{eq:higher-Dubrovin-theorem} yields
\[
\mu_{j,t_r}
=
\widetilde F_r(x,\mu_j)\mu_{j,x},
\]
proving \eqref{eq:higher-spatial-relation}.

Finally, differentiating the trace formula
\eqref{eq:trace-formula-McKean} with respect to \(t_r\) gives
\[
q_{t_r}
=
-2\sum_{j=1}^{g}\mu_{j,t_r}.
\]
Substitution of \eqref{eq:higher-Dubrovin-theorem} therefore gives
\[
q_{t_r}
=
4\sum_{j=1}^{g}
\frac{
\widetilde F_r(x,\mu_j)y(\widehat\mu_j)
}{
\displaystyle
\prod_{\substack{k=1\\k\neq j}}^{g}
(\mu_j-\mu_k)
},
\]
which is \eqref{eq:McKean-pushforward}.
\end{proof}

\begin{remark}
The particular form of \(\widetilde F_r\), as well as the numerical
constants in the higher Dubrovin equations and in the induced vector
field, depends on the normalization of the Lax operators, the hierarchy
times, the spectral curve, and the Baker--Akhiezer function. The
normalization-independent statement is that the trace map intertwines
the divisor flow on the spectral curve with the corresponding
isospectral vector field on the potential.
\end{remark}

\subsection{The Green function as a generating function}

The diagonal Green function contains not only the divisor data of the
finite-gap solution but also, through its high-energy expansion, the
differential polynomials generating the KdV hierarchy. This provides
a direct bridge between the spectral-curve description and the
isospectral vector fields on the potential.

\begin{theorem}[Green function and the KdV generating fields]
\label{thm:Green-KdV-generator}

Let
\[
z=-\kappa^2,
\qquad
\operatorname{Re}\kappa>0,
\]
and suppose that
\begin{equation}
\label{eq:Green-high-energy-expansion}
g(x,-\kappa^2)
\sim
\frac{1}{2\kappa}
\sum_{n=0}^{\infty}
\frac{f_n(x)}{\kappa^{2n}},
\qquad
f_0=1.
\end{equation}
Then the coefficients satisfy the Lenard-type recursion
\begin{equation}
\label{eq:Lenard-recursion-theorem}
f_{n+1,x}
=
\frac14 f_{n,xxx}
-qf_{n,x}
-\frac12q_xf_n.
\end{equation}
In particular,
\[
f_1=-\frac q2,
\qquad
f_2=\frac{3q^2-q_{xx}}8,
\]
up to \(x\)-independent integration constants fixed by the chosen
high-energy normalization. Consequently,
\begin{equation}
\label{eq:Green-generating-expansion}
2\partial_x g(x,-\kappa^2)
\sim
-\frac{q_x}{2\kappa^3}
+
\frac{6qq_x-q_{xxx}}{8\kappa^5}
+\cdots.
\end{equation}
Thus, up to fixed rescalings and sign conventions for the hierarchy
times, the successive coefficients generate the translation and KdV
vector fields.

\end{theorem}

\begin{proof}
Differentiating Drach's nonlinear identity
\[
2gg_{xx}-g_x^2-4(q-z)g^2+1=0
\]
with respect to \(x\) gives
\[
2g g_{xxx}
-4q_xg^2
-8(q-z)gg_x
=0.
\]
Where \(g\neq0\), division by \(2g\) yields the linear Drach equation
\[
g_{xxx}
-4(q-z)g_x
-2q_xg
=0.
\]
Since both sides are analytic in the relevant variables, the identity
extends across the zeros of \(g\).

Now set
\[
z=-\kappa^2.
\]
The linear Drach equation becomes
\begin{equation}
\label{eq:Drach-linear-kappa}
g_{xxx}
-4(q+\kappa^2)g_x
-2q_xg
=0.
\end{equation}

Substitute the formal expansion
\[
g(x,-\kappa^2)
\sim
\frac12
\sum_{n=0}^{\infty}
f_n(x)\kappa^{-2n-1}
\]
into \eqref{eq:Drach-linear-kappa}. We obtain
\[
\frac12\sum_{n=0}^{\infty}
f_{n,xxx}\kappa^{-2n-1}
-
2q\sum_{n=0}^{\infty}
f_{n,x}\kappa^{-2n-1}
-
2\sum_{n=0}^{\infty}
f_{n,x}\kappa^{-2n+1}
-
\sum_{n=0}^{\infty}
q_xf_n\kappa^{-2n-1}
=0.
\]
Since \(f_0=1\) is constant, the shifted sum may be written as
\[
-2\sum_{n=0}^{\infty}
f_{n+1,x}\kappa^{-2n-1}.
\]
Therefore the coefficient of \(\kappa^{-2n-1}\) is
\[
\frac12 f_{n,xxx}
-2qf_{n,x}
-q_xf_n
-2f_{n+1,x}.
\]
Its vanishing gives
\[
f_{n+1,x}
=
\frac14f_{n,xxx}
-qf_{n,x}
-\frac12q_xf_n,
\]
which is \eqref{eq:Lenard-recursion-theorem}.

For \(n=0\), since \(f_0=1\),
\[
f_{1,x}
=
-\frac12q_x,
\]
and hence, with the standard high-energy normalization,
\[
f_1=-\frac q2.
\]

For \(n=1\),
\[
f_{2,x}
=
\frac14\left(-\frac12q_{xxx}\right)
-q\left(-\frac12q_x\right)
-\frac12q_x\left(-\frac q2\right),
\]
so
\[
f_{2,x}
=
-\frac18q_{xxx}
+\frac34qq_x
=
\frac{6qq_x-q_{xxx}}8.
\]
Integration gives
\[
f_2
=
\frac{3q^2-q_{xx}}8,
\]
again with the integration constant fixed by the high-energy
normalization.

Finally, differentiating
\eqref{eq:Green-high-energy-expansion} with respect to \(x\) gives
\[
2\partial_xg(x,-\kappa^2)
\sim
\frac{f_{1,x}}{\kappa^3}
+
\frac{f_{2,x}}{\kappa^5}
+\cdots,
\]
and therefore
\[
2\partial_xg(x,-\kappa^2)
\sim
-\frac{q_x}{2\kappa^3}
+
\frac{6qq_x-q_{xxx}}{8\kappa^5}
+\cdots.
\]
\end{proof}

\begin{corollary}[The Green-function bridge]
\label{cor:Dubrovin-McKean-Green}

For a finite-gap potential, the same diagonal Green function
\[
g(x,z)
=
\frac{
\displaystyle\prod_{j=1}^{g}(z-\mu_j(x))
}{
2y(z)
}
\]
encodes both sides of the finite-gap correspondence. Its zeros
determine the divisor variables and, through Drach's identity, their
Dubrovin evolution equations, whereas its high-energy expansion
produces the differential polynomials generating the KdV hierarchy.
Thus the diagonal Green function acts simultaneously as a spectral
coordinate for the divisor dynamics and as a generating function for
the isospectral vector fields on the potential.
\end{corollary}

\subsection{Generating McKean fields and Abelian linearization}

We first record the Abelian linearization of the spatial Dubrovin flow.
This result concerns the evolution in the spatial variable \(x\).  The
McKean flows introduced afterward are generally different isospectral
flows on the same divisor manifold, although the same Abel map linearizes
all of them.

Write the normalized holomorphic differentials as
\[
\omega_\ell
=
p_\ell(z)\frac{dz}{y},
\qquad
p_\ell(z)
=
\sum_{k=1}^{g}c_{\ell k}z^{k-1},
\qquad
\ell=1,\ldots,g,
\]
and set
\[
\mathbf p(z)
=
\begin{pmatrix}
p_1(z)\\
\vdots\\
p_g(z)
\end{pmatrix},
\qquad
\mathbf c_g
=
\begin{pmatrix}
c_{1g}\\
\vdots\\
c_{gg}
\end{pmatrix}.
\]
Thus \(\mathbf c_g\) is the vector of the coefficients of
\(z^{g-1}\) in the normalized holomorphic differentials.

We use the standard algebro-geometric finite-gap formalism for
one-dimensional Schr\"odinger operators; see, for example,
\cite{DMN1976,Dubrovin1981,GesztesyHolden}. The following standard Abelian linearization of the spatial Dubrovin
flow is recalled in the normalization used here; see, for example,
\cite{DMN1976,Dubrovin1981,GesztesyHolden}.

\begin{theorem}[Linearization of the spatial Dubrovin flow under the Abel map]
\label{thm:Dubrovin-Abel}
Let
\[
\mathcal D_{\widehat\mu}(x)
=
\widehat\mu_1(x)+\cdots+\widehat\mu_g(x)
\]
be the Dirichlet divisor associated with
\[
F_g(x,z)=\prod_{j=1}^{g}(z-\mu_j(x)).
\]
Assume that, on the interval under consideration, the divisor is
nonspecial and the zeros \(\mu_1(x),\ldots,\mu_g(x)\) are pairwise
distinct, so that they form regular divisor coordinates.  If the lifts
\(\widehat\mu_j\) are chosen according to the sheet convention
\[
F_{g,x}(x,\mu_j)=2y(\widehat\mu_j),
\]
then the spatial Dubrovin equations
\[
\mu_{j,x}
=
-\frac{2y(\widehat\mu_j)}{F_{g,z}(x,\mu_j)},
\qquad j=1,\ldots,g,
\]
are linearized by the normalized Abel map:
\begin{equation}
\label{eq:spatial-Abel-velocity}
\frac{\partial}{\partial x}
\boldsymbol{\alpha}_{P_0}
\bigl(\mathcal D_{\widehat\mu}(x)\bigr)
=
-2\mathbf c_g.
\end{equation}
Consequently,
\begin{equation}
\label{eq:spatial-Abel-linearization}
\boldsymbol{\alpha}_{P_0}
\bigl(\mathcal D_{\widehat\mu}(x)\bigr)
=
\boldsymbol{\alpha}_{P_0}
\bigl(\mathcal D_{\widehat\mu}(x_0)\bigr)
-2(x-x_0)\mathbf c_g
\pmod{\Lambda}.
\end{equation}
Thus the Abel map transforms the nonlinear spatial motion of the
individual divisor points into a constant translation on the Jacobian.
\end{theorem}

\begin{proof}
For each \(\ell=1,\ldots,g\), differentiation of the Abel map along the
moving divisor gives
\[
\frac{\partial}{\partial x}
\alpha_{\ell,P_0}
\bigl(\mathcal D_{\widehat\mu}\bigr)
=
\sum_{j=1}^{g}
\frac{p_\ell(\mu_j)}{y(\widehat\mu_j)}\mu_{j,x}.
\]
Using the spatial Dubrovin equations, we obtain
\[
\frac{\partial}{\partial x}
\alpha_{\ell,P_0}
\bigl(\mathcal D_{\widehat\mu}\bigr)
=
-2\sum_{j=1}^{g}
\frac{p_\ell(\mu_j)}{F_{g,z}(x,\mu_j)}.
\]
For every polynomial \(p\) of degree at most \(g-1\), Lagrange
interpolation gives
\[
p(z)
=
\sum_{j=1}^{g}
p(\mu_j)
\frac{F_g(x,z)}{(z-\mu_j)F_{g,z}(x,\mu_j)}.
\]
Because \(F_g(x,z)\) is monic of degree \(g\), comparison of the
coefficients of \(z^{g-1}\) yields
\[
\sum_{j=1}^{g}
\frac{p(\mu_j)}{F_{g,z}(x,\mu_j)}
=
[z^{g-1}]p(z),
\]
where \([z^{g-1}]p(z)\) denotes the coefficient of \(z^{g-1}\) in
\(p\).  Taking \(p=p_\ell\) gives
\[
\sum_{j=1}^{g}
\frac{p_\ell(\mu_j)}{F_{g,z}(x,\mu_j)}
=
c_{\ell g}.
\]
Therefore
\[
\frac{\partial}{\partial x}
\alpha_{\ell,P_0}
\bigl(\mathcal D_{\widehat\mu}\bigr)
=
-2c_{\ell g}.
\]
Collecting these identities for \(\ell=1,\ldots,g\) proves
\eqref{eq:spatial-Abel-velocity}.  Since the right-hand side is
independent of \(x\) and of the divisor coordinates, integration from
\(x_0\) to \(x\) gives \eqref{eq:spatial-Abel-linearization}.
\end{proof}

\begin{remark}
The theorem does not assert that the spatial Dubrovin equations are
linear in the affine coordinates \(\mu_1,\ldots,\mu_g\).  It asserts
that their nonlinear divisor dynamics becomes a constant translation
after passage to Abelian coordinates.  With the normalization used here,
the constant spatial velocity is
\[
\mathbf U_x=-2\mathbf c_g.
\]
The nonspeciality and distinctness assumptions are local coordinate
assumptions.  If a divisor point reaches a branch point or leaves the
chosen regular chart, the affine Dubrovin coordinates may cease to be
regular, whereas the divisor motion on \(\mathcal K_g\) and its image in
the Jacobian remain the intrinsic objects.
\end{remark}

We now introduce the generating McKean flows.  These are generally
distinct from the spatial flow.  Under the normalized Abel map, the
spatial flow has velocity \(-2\mathbf c_g\), whereas the McKean flow
associated with a spectral parameter \(a\) will have velocity
\(\mathbf p(a)/y(a)\).

Fix \(a<E_0\), so that \(a\) lies outside the spectrum and is not a
branch point.  Choose once and for all the value \(y(a)\) on the
corresponding sheet of the hyperelliptic curve.

Define the generating McKean field by
\begin{equation}
\label{eq:generating-McKean-field}
X_aq
=
2\partial_xg(x,a)
=
\frac{F_{g,x}(x,a)}{y(a)}.
\end{equation}
Let \(t_a\) denote the corresponding flow parameter, so that
\[
q_{t_a}=X_aq.
\]
\begin{theorem}[Generating McKean--Dubrovin correspondence]
\label{thm:generating-McKean-Dubrovin}

Assume that the divisor
\[
\mathcal D_{\widehat\mu}
=
\widehat\mu_1+\cdots+\widehat\mu_g
\]
lies in a regular divisor chart, so that the zeros
\(\mu_1,\ldots,\mu_g\) of \(F_g\) are pairwise distinct.

Then the generating McKean field
\[
q_{t_a}=2\partial_xg(x,a)
\]
induces the divisor evolution
\begin{equation}
\label{eq:generating-McKean-Dubrovin}
\mu_{j,t_a}
=
-\frac{
F_g(x,a)y(\widehat\mu_j)
}{
y(a)(\mu_j-a)F_{g,z}(x,\mu_j)
},
\qquad
j=1,\ldots,g.
\end{equation}
Equivalently,
\begin{equation}
\label{eq:generating-McKean-spatial-relation}
\mu_{j,t_a}
=
\frac{F_g(x,a)}
{2y(a)(\mu_j-a)}
\mu_{j,x}.
\end{equation}

Under the normalized Abel map,
\begin{equation}
\label{eq:generating-McKean-Abel-velocity}
\frac{\partial}{\partial t_a}
\boldsymbol{\alpha}_{P_0}
\bigl(\mathcal D_{\widehat\mu}\bigr)
=
\frac{\mathbf p(a)}{y(a)}.
\end{equation}
Consequently, together with the spatial Abelian linearization of Theorem~\ref{thm:Dubrovin-Abel},
\begin{equation}
\label{eq:joint-McKean-Abel-linearization}
\begin{split}
\boldsymbol{\alpha}_{P_0}
\bigl(\mathcal D_{\widehat\mu(x,t_a)}\bigr)
={}&
\boldsymbol{\alpha}_{P_0}
\bigl(\mathcal D_{\widehat\mu(x_0,0)}\bigr)
\\
&-2(x-x_0)\mathbf c_g
+t_a\frac{\mathbf p(a)}{y(a)}
\pmod{\Lambda}.
\end{split}
\end{equation}
\end{theorem}

\begin{proof}
Introduce
\begin{equation}
\label{eq:McKean-b-function}
b_a(x,z)
=
\frac{g(x,a)}{a-z}.
\end{equation}
To generate the convention
\[
q_{t_a}=2g_x(x,a),
\]
we use the auxiliary evolution equation
\begin{equation}
\label{eq:McKean-auxiliary-equation}
\psi_{t_a}
=
-b_a(x,z)\psi_x
+\frac12 b_{a,x}(x,z)\psi.
\end{equation}

We first verify compatibility with the Schr\"odinger equation
\begin{equation}
\label{eq:McKean-Schrodinger}
-\psi_{xx}+q\psi=z\psi.
\end{equation}
A direct compatibility calculation gives
\begin{equation}
\label{eq:McKean-scalar-compatibility}
q_{t_a}
=
-\frac12 b_{a,xxx}
+2(q-z)b_{a,x}
+q_xb_a.
\end{equation}
Using \eqref{eq:McKean-b-function}, the right-hand side becomes
\[
\frac{
-\frac12 g_{xxx}(x,a)
+2(q-z)g_x(x,a)
+q_xg(x,a)
}{
a-z
}.
\]
The linear Drach equation at the spectral point \(a\) is
\[
g_{xxx}(x,a)
-4(q-a)g_x(x,a)
-2q_xg(x,a)
=
0.
\]
Consequently,
\[
-\frac12g_{xxx}(x,a)
=
-2(q-a)g_x(x,a)
-q_xg(x,a),
\]
and hence
\[
-\frac12g_{xxx}(x,a)
+2(q-z)g_x(x,a)
+q_xg(x,a)
=
2(a-z)g_x(x,a).
\]
Therefore
\[
q_{t_a}=2g_x(x,a),
\]
as required.

We next derive the induced evolution of the diagonal Green function.
Let \(\psi_1\) and \(\psi_2\) be two solutions of the Schr\"odinger
equation satisfying the auxiliary equation
\eqref{eq:McKean-auxiliary-equation}. Their product satisfies
\[
(\psi_1\psi_2)_{t_a}
=
-b_a(\psi_1\psi_2)_x
+b_{a,x}\psi_1\psi_2.
\]
Moreover, the Wronskian
\[
W(\psi_1,\psi_2)
=
\psi_1\psi_{2,x}
-
\psi_{1,x}\psi_2
\]
is independent of \(t_a\). Hence, for the corresponding normalized
diagonal Green function,
\begin{equation}
\label{eq:McKean-Green-evolution}
g_{t_a}(x,z)
=
-b_a(x,z)g_x(x,z)
+b_{a,x}(x,z)g(x,z).
\end{equation}
Since
\[
g(x,z)
=
\frac{F_g(x,z)}{2y(z)}
\]
and the spectral curve is fixed under the isospectral deformation,
\(y(z)\) is independent of \(t_a\). Furthermore,
\[
b_a(x,z)
=
\frac{F_g(x,a)}
{2y(a)(a-z)}.
\]
Substituting these expressions into
\eqref{eq:McKean-Green-evolution} gives
\begin{equation}
\label{eq:McKean-polynomial-evolution}
F_{g,t_a}(x,z)
=
\frac{
F_g(x,a)F_{g,x}(x,z)
-
F_{g,x}(x,a)F_g(x,z)
}{
2y(a)(z-a)
}.
\end{equation}
The numerator on the right-hand side vanishes at \(z=a\), so the
apparent pole at \(z=a\) is removable. Hence the right-hand side is
again a polynomial in \(z\).

Now set \(z=\mu_j\). Since
\[
F_g(x,\mu_j)=0,
\]
equation \eqref{eq:McKean-polynomial-evolution} yields
\[
F_{g,t_a}(x,\mu_j)
=
\frac{
F_g(x,a)F_{g,x}(x,\mu_j)
}{
2y(a)(\mu_j-a)
}.
\]
On the other hand, differentiating the identity
\[
F_g(x,t_a,\mu_j(x,t_a))=0
\]
with respect to \(t_a\) gives
\[
F_{g,t_a}(x,\mu_j)
+
F_{g,z}(x,\mu_j)\mu_{j,t_a}
=
0.
\]
Therefore
\[
\mu_{j,t_a}
=
-\frac{
F_g(x,a)F_{g,x}(x,\mu_j)
}{
2y(a)(\mu_j-a)F_{g,z}(x,\mu_j)
}.
\]
Using the sheet convention
\[
F_{g,x}(x,\mu_j)
=
2y(\widehat\mu_j),
\]
we obtain
\[
\mu_{j,t_a}
=
-\frac{
F_g(x,a)y(\widehat\mu_j)
}{
y(a)(\mu_j-a)F_{g,z}(x,\mu_j)
},
\]
which proves
\eqref{eq:generating-McKean-Dubrovin}.

The spatial Dubrovin equation is
\[
\mu_{j,x}
=
-\frac{
2y(\widehat\mu_j)
}{
F_{g,z}(x,\mu_j)
}.
\]
Hence
\[
\frac{
y(\widehat\mu_j)
}{
F_{g,z}(x,\mu_j)
}
=
-\frac12\mu_{j,x},
\]
and substitution into
\eqref{eq:generating-McKean-Dubrovin} gives
\[
\mu_{j,t_a}
=
\frac{F_g(x,a)}
{2y(a)(\mu_j-a)}
\mu_{j,x}.
\]
This proves
\eqref{eq:generating-McKean-spatial-relation}.

We now compute the induced motion under the normalized Abel map.
Since
\[
\omega_\ell
=
p_\ell(z)\frac{dz}{y},
\]
differentiation gives
\[
\frac{\partial}{\partial t_a}
\alpha_{\ell,P_0}
\bigl(\mathcal D_{\widehat\mu}\bigr)
=
\sum_{j=1}^{g}
\frac{p_\ell(\mu_j)}
     {y(\widehat\mu_j)}
\mu_{j,t_a}.
\]
Using \eqref{eq:generating-McKean-Dubrovin},
\[
\frac{\partial}{\partial t_a}
\alpha_{\ell,P_0}
\bigl(\mathcal D_{\widehat\mu}\bigr)
=
-\frac{F_g(x,a)}{y(a)}
\sum_{j=1}^{g}
\frac{
p_\ell(\mu_j)
}{
(\mu_j-a)F_{g,z}(x,\mu_j)
}.
\]
For every polynomial \(p\) of degree at most \(g-1\), Lagrange
interpolation gives
\[
p(z)
=
\sum_{j=1}^{g}
p(\mu_j)
\frac{
F_g(x,z)
}{
(z-\mu_j)F_{g,z}(x,\mu_j)
}.
\]
Setting \(z=a\) gives
\[
p(a)
=
F_g(x,a)
\sum_{j=1}^{g}
\frac{
p(\mu_j)
}{
(a-\mu_j)F_{g,z}(x,\mu_j)
},
\]
or equivalently,
\begin{equation}
\label{eq:Lagrange-McKean-identity}
\sum_{j=1}^{g}
\frac{
p(\mu_j)
}{
(\mu_j-a)F_{g,z}(x,\mu_j)
}
=
-\frac{p(a)}{F_g(x,a)}.
\end{equation}
Applying \eqref{eq:Lagrange-McKean-identity} with
\(p=p_\ell\) yields
\[
\frac{\partial}{\partial t_a}
\alpha_{\ell,P_0}
\bigl(\mathcal D_{\widehat\mu}\bigr)
=
\frac{p_\ell(a)}{y(a)}.
\]
Thus, in vector form,
\[
\frac{\partial}{\partial t_a}
\boldsymbol{\alpha}_{P_0}
\bigl(\mathcal D_{\widehat\mu}\bigr)
=
\frac{\mathbf p(a)}{y(a)},
\]
which is \eqref{eq:generating-McKean-Abel-velocity}.

By Theorem~\ref{thm:Dubrovin-Abel}, with the normalization used
throughout this section, the spatial Dubrovin flow satisfies
\[
\frac{\partial}{\partial x}
\boldsymbol{\alpha}_{P_0}
\bigl(\mathcal D_{\widehat\mu}\bigr)
=
-2\mathbf c_g.
\]
The calculation above has shown independently that the generating
McKean flow satisfies
\[
\frac{\partial}{\partial t_a}
\boldsymbol{\alpha}_{P_0}
\bigl(\mathcal D_{\widehat\mu}\bigr)
=
\frac{\mathbf p(a)}{y(a)}.
\]
These are generally different constant directions on the same
Jacobian.  Since both velocities are independent of the divisor
coordinates, their simultaneous integration gives
\[
\boldsymbol{\alpha}_{P_0}
\bigl(\mathcal D_{\widehat\mu(x,t_a)}\bigr)
=
\boldsymbol{\alpha}_{P_0}
\bigl(\mathcal D_{\widehat\mu(x_0,0)}\bigr)
-2(x-x_0)\mathbf c_g
+t_a\frac{\mathbf p(a)}{y(a)}
\pmod{\Lambda}.
\]
This proves
\eqref{eq:joint-McKean-Abel-linearization}.
\end{proof}
\begin{corollary}[Commutativity of the generating McKean fields]
\label{cor:commuting-McKean-fields}

Let \(a_1,\ldots,a_N<E_0\) be distinct points lying outside the
spectrum and away from the branch points. On every regular nonspecial
divisor chart, the corresponding generating McKean fields commute:
\[
[X_{a_\nu},X_{a_\rho}]=0,
\qquad
\nu,\rho=1,\ldots,N.
\]
Their joint Abelian linearization is
\begin{equation}
\label{eq:multi-McKean-linearization}
\begin{split}
\boldsymbol{\alpha}_{P_0}
\bigl(\mathcal D_{\widehat\mu(x,\mathbf t)}\bigr)
={}&
\boldsymbol{\alpha}_{P_0}
\bigl(\mathcal D_{\widehat\mu(x_0,\mathbf0)}\bigr)
-2(x-x_0)\mathbf c_g
\\
&+
\sum_{\nu=1}^{N}
t_\nu
\frac{\mathbf p(a_\nu)}{y(a_\nu)}
\pmod{\Lambda}.
\end{split}
\end{equation}
Whenever these isospectral flows extend through the boundaries of the
regular divisor charts, their commutativity extends by continuation.
\end{corollary}

\begin{proof}
On a regular nonspecial divisor chart, the Abel map provides local
coordinates. In these coordinates,
\[
X_{a_\nu}
\longleftrightarrow
\frac{\mathbf p(a_\nu)}{y(a_\nu)},
\]
which is a constant vector independent of the divisor coordinates.
Hence
\[
\left[
\frac{\mathbf p(a_\nu)}{y(a_\nu)},
\frac{\mathbf p(a_\rho)}{y(a_\rho)}
\right]
=0,
\]
and therefore
\[
[X_{a_\nu},X_{a_\rho}]=0.
\]
Since the corresponding constant translations add linearly on the
Jacobian, their simultaneous integration, together with the spatial
velocity
\[
-2\mathbf c_g,
\]
gives \eqref{eq:multi-McKean-linearization}.
\end{proof}
\begin{remark}
The spatial flow and the generating McKean flows are generally
distinct flows on the same isospectral manifold. Under the normalized
Abel map, the spatial flow corresponds to the constant direction
\[
-2\mathbf c_g,
\]
whereas the generating McKean field associated with the spectral
parameter \(a\) corresponds to
\[
\frac{\mathbf p(a)}{y(a)}.
\]
Thus the various flows become constant translations in generally
different directions on the same Jacobian. Their commutativity is
therefore the geometric manifestation of the linearization of the
isospectral hierarchy.
\end{remark}

\subsection{The full finite-gap correspondence}

\begin{theorem}[Equivalence of the finite-gap descriptions]
\label{thm:full-finite-gap-correspondence}
Assume that the divisor is nonspecial and that its points remain
distinct from one another and from the branch points on the interval
under consideration. Then the following descriptions are locally
equivalent:
\begin{enumerate}
\item the isospectral potential evolution
\[
q_{t_r}=X_r(q);
\]

\item the higher Dubrovin equations
\[
\mu_{j,t_r}
=
-\frac{
2\widetilde F_r(x,\mu_j)y(\widehat\mu_j)
}{
\displaystyle
\prod_{k\neq j}(\mu_j-\mu_k)
};
\]

\item the linear Abelian motion
\[
\frac{\partial}{\partial t_r}
\boldsymbol{\alpha}_{P_0}
\bigl(\mathcal D_{\widehat\mu}\bigr)
=
\mathbf U_r,
\]
where \(\mathbf U_r\) is a constant vector determined by the spectral
curve and the normalization of the \(r\)-th flow.
\end{enumerate}
The trace formula gives the passage from divisor coordinates to the
potential:
\[
q
=
\sum_{m=0}^{2g}E_m
-
2\sum_{j=1}^{g}\mu_j.
\]
The Abel map gives the passage from divisor coordinates to Jacobian
coordinates.
\end{theorem}

\begin{proof}
The polynomial Lax evolution yields the higher Dubrovin equations by
Theorem~\ref{thm:Dubrovin-McKean}. Differentiating the trace formula
shows that the divisor vector field is pushed forward to the
corresponding vector field \(X_r\) on the potential.

For the spatial flow, Theorem~\ref{thm:Dubrovin-Abel} sends the
Dubrovin vector field to a constant vector. For each higher polynomial
flow, substitution of the higher Dubrovin equations into the
derivative of the Abel map, followed by polynomial interpolation,
again gives a constant vector \(\mathbf U_r\).

Conversely, away from special divisors, Jacobi inversion locally
recovers the divisor from its Abel coordinates. The trace formula then
recovers the potential.
\end{proof}

\begin{remark}
The distinctness assumptions are assumptions on the chosen coordinate
chart. If a divisor point reaches a branch point, the affine coordinate
\(\mu_j\) ceases to be a regular local coordinate, and the signed
Dubrovin equation may appear singular or change sign. The divisor
motion on \(\mathcal K_g\) and its image in the Jacobian remain the
intrinsic objects.
\end{remark}

\subsection{The genus-one case}

\begin{theorem}[Genus-one uniformization]
\label{thm:genus-one-uniformization}
Let
\[
\mathcal K_1:
\qquad
y^2=-(z-E_0)(z-E_1)(z-E_2),
\qquad
E_0<E_1<E_2,
\]
and let
\[
F_1(x,z)=z-\mu(x).
\]
Under the sheet convention
\[
F_{1,x}(x,\mu(x))
=
2y(\widehat\mu(x)),
\]
one has
\[
\mu_x=-2y(\widehat\mu)
\]
and therefore
\[
\mu_x^2
=
-4(\mu-E_0)(\mu-E_1)(\mu-E_2).
\]

Set
\[
S_1=E_0+E_1+E_2,
\]
\[
S_2=E_0E_1+E_0E_2+E_1E_2,
\qquad
S_3=E_0E_1E_2,
\]
and
\[
s=\frac{S_1}{3}-\mu.
\]
Then
\[
s_x^2
=
4s^3-g_2s-g_3,
\]
where
\[
g_2
=
\frac43(S_1^2-3S_2)
\]
and
\[
g_3
=
-\frac{8}{27}S_1^3
+
\frac43S_1S_2
-
4S_3.
\]
Consequently,
\[
\mu(x)
=
\frac{S_1}{3}
-
\wp(x-x_0;g_2,g_3),
\]
locally, and
\[
q(x)
=
\frac{S_1}{3}
+
2\wp(x-x_0;g_2,g_3).
\]
\end{theorem}

\begin{proof}
Since
\[
F_1(x,z)=z-\mu(x),
\]
we have
\[
F_{1,x}(x,\mu(x))=-\mu_x.
\]
The sheet convention therefore gives
\[
\mu_x=-2y(\widehat\mu).
\]
Squaring yields
\[
\mu_x^2
=
-4(\mu-E_0)(\mu-E_1)(\mu-E_2).
\]

Substitute
\[
\mu=\frac{S_1}{3}-s.
\]
A direct expansion eliminates the quadratic term and gives
\[
s_x^2
=
4s^3-g_2s-g_3
\]
with the stated values of \(g_2\) and \(g_3\). Thus
\[
s(x)
=
\wp(x-x_0;g_2,g_3)
\]
after a translation and, if required by the sheet convention, a
reversal of \(x\). Therefore,
\[
\mu(x)
=
\frac{S_1}{3}
-
\wp(x-x_0;g_2,g_3).
\]

Finally, the trace formula gives
\[
q=S_1-2\mu,
\]
and hence
\[
q(x)
=
\frac{S_1}{3}
+
2\wp(x-x_0;g_2,g_3).
\]
\end{proof}

\subsection{The Its--Matveev formula}

The Abelian linearization reduces the reconstruction of the moving
divisor to Jacobi inversion. We now state the resulting
theta-functional representation.

Fix a canonical homology basis
\[
a_1,\ldots,a_g,b_1,\ldots,b_g,
\]
and let
\[
\boldsymbol{\omega}
=
(\omega_1,\ldots,\omega_g)^T
\]
be the normalized basis of holomorphic differentials:
\[
\int_{a_k}\omega_j=\delta_{jk}.
\]
Let
\[
\tau_{jk}
=
\int_{b_k}\omega_j
\]
be the period matrix, and define
\[
\theta(\mathbf z)
=
\sum_{\mathbf n\in\mathbb Z^g}
\exp\!\left(
\pi i\,\mathbf n^T\tau\mathbf n
+
2\pi i\,\mathbf n^T\mathbf z
\right).
\]
Let
\[
\mathcal D(x)
=
\widehat\mu_1(x)+\cdots+\widehat\mu_g(x)
\]
be the nonspecial Dirichlet divisor.

\begin{theorem}[Its--Matveev formula]
\label{thm:Its-Matveev}
Let \(q\) be a smooth finite-gap Schr\"odinger potential associated
with the nonsingular hyperelliptic curve \(\mathcal K_g\). Then there
exist a constant \(C\), a constant vector
\(\mathbf U\in\mathbb C^g\), and a phase vector
\(\mathbf Z_0\in\mathbb C^g\) such that
\begin{equation}
\label{eq:Its-Matveev}
q(x)
=
C
-
2\frac{d^2}{dx^2}
\log\theta(\mathbf Ux+\mathbf Z_0).
\end{equation}
The vector \(\mathbf U\) is determined, up to the fixed period and
sign conventions, by the normalized Abelian differential of the
second kind at \(P_\infty\), while \(\mathbf Z_0\) encodes the initial
Dirichlet divisor.
\end{theorem}

\begin{proof}
Let \(\zeta=z^{-1/2}\) be a local coordinate at \(P_\infty\), and set
\[
k=\zeta^{-1}=z^{1/2}.
\]
Let \(d\Omega_\infty\) be the normalized Abelian differential of the
second kind characterized by
\[
\int_{a_j}d\Omega_\infty=0,
\qquad
j=1,\ldots,g,
\]
and by an Abelian integral with expansion
\begin{equation}
\label{eq:second-kind-expansion}
\Omega_\infty(P)
=
ik+\frac{\gamma}{ik}+O(k^{-3}),
\qquad
P\longrightarrow P_\infty.
\end{equation}
The factor \(i\) is chosen so that
\[
e^{x\Omega_\infty(P)}
\sim
e^{ikx}.
\]

Define its \(b\)-period vector by
\[
U_j
=
\frac{1}{2\pi i}
\int_{b_j}d\Omega_\infty.
\]
The sign of \(\mathbf U\) is fixed so that the normalized Abel map of
the divisor satisfies
\begin{equation}
\label{eq:divisor-linear-motion-Its-Matveev}
\boldsymbol{\alpha}_{P_0}(\mathcal D(x))
=
\boldsymbol{\alpha}_{P_0}(\mathcal D(x_0))
-
(x-x_0)\mathbf U
\pmod{\Lambda}.
\end{equation}

Let \(\boldsymbol{\Xi}\) be the vector of Riemann constants and define
\[
\mathbf Z(x)
=
\boldsymbol{\Xi}
-
\boldsymbol{\alpha}_{P_0}(\mathcal D(x)).
\]
Then
\[
\mathbf Z(x)
=
\mathbf Z_0+x\mathbf U
\pmod{\Lambda},
\]
after absorbing the choice of \(x_0\) into \(\mathbf Z_0\).

Jacobi inversion characterizes the divisor points as the zeros, in
the variable \(P\), of
\[
P
\longmapsto
\theta\bigl(\mathbf A(P)+\mathbf Z(x)\bigr).
\]
The Baker--Akhiezer function ~\cite{Dubrovin1981} may therefore be written, after
normalization at \(x=0\), as
\begin{equation}
\label{eq:Baker-Akhiezer-theta}
\psi(P,x)
=
\frac{
\theta\bigl(\mathbf A(P)+\mathbf Z(x)\bigr)
\theta\bigl(\mathbf Z(0)\bigr)
}{
\theta\bigl(\mathbf Z(x)\bigr)
\theta\bigl(\mathbf A(P)+\mathbf Z(0)\bigr)
}
\exp\!\bigl(x\Omega_\infty(P)\bigr).
\end{equation}
The theta quotient gives the prescribed divisor, and the exponential
factor gives the required essential singularity at \(P_\infty\).

By the uniqueness theorem for Baker--Akhiezer functions,
\(\psi\) satisfies an equation of the form
\[
-\psi_{xx}(P,x)+q(x)\psi(P,x)
=
z(P)\psi(P,x).
\]
It remains to identify \(q\) from the expansion at infinity.

With the Abel map based at \(P_\infty\), its local expansion takes the form
\begin{equation}
\label{eq:Abel-map-infinity-expansion}
\mathbf A(P)
=
-\frac{\mathbf U}{ik}
+
O(k^{-3}),
\qquad
P\longrightarrow P_\infty,
\end{equation}
where the sign and normalization of \(\mathbf U\) are understood to
be those fixed by
\eqref{eq:divisor-linear-motion-Its-Matveev} and the corresponding
Riemann bilinear relations.

Taylor expansion gives
\[
\log\theta\bigl(\mathbf A(P)+\mathbf Z(x)\bigr)
=
\log\theta\bigl(\mathbf Z(x)\bigr)
-
\frac{1}{ik}
\mathbf U\cdot
\nabla\log\theta\bigl(\mathbf Z(x)\bigr)
+
O(k^{-2}).
\]
Since
\[
\mathbf Z'(x)=\mathbf U,
\]
we have
\[
\mathbf U\cdot
\nabla\log\theta\bigl(\mathbf Z(x)\bigr)
=
\frac{d}{dx}
\log\theta\bigl(\mathbf Z(x)\bigr).
\]
Combining this with \eqref{eq:second-kind-expansion} gives
\[
\log\psi(P,x)
=
ikx
+
\frac{1}{ik}
\left(
\gamma x
-
\frac{d}{dx}
\log\theta\bigl(\mathbf Z(x)\bigr)
\right)
+
O(k^{-2}).
\]
Hence
\[
\frac{\psi_x(P,x)}{\psi(P,x)}
=
ik
+
\frac{1}{ik}
\left(
\gamma
-
\frac{d^2}{dx^2}
\log\theta\bigl(\mathbf Z(x)\bigr)
\right)
+
O(k^{-2}).
\]

Set
\[
m(P,x)
=
\frac{\psi_x(P,x)}{\psi(P,x)}.
\]
The Schr\"odinger equation gives
\[
m_x+m^2=q-z.
\]
Since \(z=k^2\),
\[
m_x+m^2
=
-k^2
+
2\gamma
-
2\frac{d^2}{dx^2}
\log\theta\bigl(\mathbf Z(x)\bigr)
+
O(k^{-1}).
\]
Comparison with
\[
m_x+m^2=q(x)-k^2
\]
gives
\[
q(x)
=
2\gamma
-
2\frac{d^2}{dx^2}
\log\theta\bigl(\mathbf Z(x)\bigr).
\]
Setting
\[
C=2\gamma
\]
and using
\[
\mathbf Z(x)=\mathbf Ux+\mathbf Z_0
\]
proves \eqref{eq:Its-Matveev}.
\end{proof}

\begin{remark}
The formulas involving \(d\Omega_\infty\), its \(b\)-periods, and the
expansion of the Abel map at \(P_\infty\) are sensitive to the chosen
orientation of the homology basis, the normalization of the theta
function, and the local parameter at infinity. Once these conventions
are fixed consistently, the invariant conclusion is the
theta-functional form
\[
q(x)
=
C
-
2\frac{d^2}{dx^2}
\log\theta(\mathbf Ux+\mathbf Z_0).
\]
\end{remark}

\begin{remark}
The finite-gap hypothesis is essential. A general
Herglotz--Nevanlinna \(R\)-function need not determine a finite-genus
hyperelliptic curve, a finite divisor, or a finite-dimensional
Jacobian. In the present setting, the distinguished \(R\)-function is
the diagonal Green function of a finite-gap Schr\"odinger operator.
Its analytic, dynamical, and algebro-geometric descriptions are
different realizations of the same spectral object.
\end{remark}
\section{Two remarkable examples}
\label{sec:two-remarkable-examples}

We close this paper by presenting two illustrative examples from
complex function theory.

\subsection{Carath\'eodory--Toeplitz positivity and \(R\)-functions}

A classical problem of Carath\'eodory and Toeplitz
\cite{Caratheodory1907,Caratheodory1911,Toeplitz1911,
GrenanderSzego1958,Akhiezer}
asks for a characterization of those finite sequences
\[
c_0,c_1,\ldots,c_n\in\mathbb C
\]
for which the polynomial
\[
p_n(z)=c_0+c_1z+\cdots+c_nz^n
\]
is the initial Taylor polynomial of a function
\[
\varphi(z)
=
c_0+c_1z+\cdots+c_nz^n
+d_{n+1}z^{n+1}+\cdots
\]
analytic in the unit disk \(\mathbb D\) and satisfying
\[
\Re\varphi(z)\geq0,
\qquad z\in\mathbb D.
\]
The answer is expressed in terms of positivity of a Hermitian
Toeplitz matrix. The same positivity principle leads, after a Cayley
transformation, to the theory of Herglotz--Nevanlinna functions, or
\(R\)-functions, in the upper half-plane.

For complex coefficients it is important to use the correct
normalization. Set
\[
\gamma_0=\Re c_0,
\qquad
\gamma_k=\frac{c_k}{2},
\quad 1\leq k\leq n,
\]
and
\[
\gamma_{-k}
=
\overline{\gamma_k}
=
\frac{\overline{c_k}}{2},
\quad 1\leq k\leq n.
\]
The corresponding Toeplitz matrix is
\[
M_n=(\gamma_{j-k})_{j,k=0}^{n},
\]
that is,
\[
M_n=
\begin{pmatrix}
\Re c_0
&
\frac{\overline{c_1}}{2}
&
\frac{\overline{c_2}}{2}
&
\cdots
&
\frac{\overline{c_n}}{2}
\\
\frac{c_1}{2}
&
\Re c_0
&
\frac{\overline{c_1}}{2}
&
\cdots
&
\frac{\overline{c_{n-1}}}{2}
\\
\frac{c_2}{2}
&
\frac{c_1}{2}
&
\Re c_0
&
\cdots
&
\frac{\overline{c_{n-2}}}{2}
\\
\vdots&\vdots&\vdots&\ddots&\vdots
\\
\frac{c_n}{2}
&
\frac{c_{n-1}}{2}
&
\frac{c_{n-2}}{2}
&
\cdots
&
\Re c_0
\end{pmatrix}.
\]
Equivalently, one may multiply by \(2\) and use
\[
T_n=
\begin{pmatrix}
2\Re c_0
&
\overline{c_1}
&
\overline{c_2}
&
\cdots
&
\overline{c_n}
\\
c_1
&
2\Re c_0
&
\overline{c_1}
&
\cdots
&
\overline{c_{n-1}}
\\
c_2
&
c_1
&
2\Re c_0
&
\cdots
&
\overline{c_{n-2}}
\\
\vdots&\vdots&\vdots&\ddots&\vdots
\\
c_n
&
c_{n-1}
&
c_{n-2}
&
\cdots
&
2\Re c_0
\end{pmatrix}.
\]
Thus
\[
T_n=2M_n,
\]
so the two matrices have the same positivity properties. If \(c_0\)
is assumed real, then
\[
2\Re c_0=2c_0,
\]
which gives the normalization usually found in the classical
statement. There is no need, however, to require \(c_0\) to be real,
since its imaginary part merely contributes a purely imaginary
constant to \(\varphi\).

\begin{theorem}[Carath\'eodory--Toeplitz]
Let
\[
p_n(z)=\sum_{k=0}^{n}c_kz^k.
\]
There exists a function
\[
\varphi(z)=\sum_{k=0}^{\infty}d_kz^k
\]
analytic in \(\mathbb D\), satisfying
\[
d_k=c_k,
\qquad 0\leq k\leq n,
\]
and
\[
\Re\varphi(z)\geq0,
\qquad z\in\mathbb D,
\]
if and only if
\[
M_n=(\gamma_{j-k})_{j,k=0}^{n}\geq0.
\]
Equivalently,
\[
T_n\geq0.
\]
\end{theorem}

\begin{proof}
Suppose first that such a function \(\varphi\) exists. By the
Herglotz representation theorem there exist a finite positive Borel
measure \(\mu\) on the unit circle
\[
\mathbb T=\{\zeta\in\mathbb C:|\zeta|=1\}
\]
and a real constant \(\beta\) such that
\[
\varphi(z)
=
i\beta+
\int_{\mathbb T}
\frac{\zeta+z}{\zeta-z}\,d\mu(\zeta).
\]
Since \(|\zeta|=1\), we have, for \(|z|<1\),
\[
\frac{\zeta+z}{\zeta-z}
=
\frac{1+z\overline{\zeta}}
     {1-z\overline{\zeta}}
=
1+2\sum_{k=1}^{\infty}
z^k\overline{\zeta}^{\,k}.
\]
It follows that
\[
\varphi(z)
=
i\beta+\mu(\mathbb T)
+
2\sum_{k=1}^{\infty}
\left(
\int_{\mathbb T}
\overline{\zeta}^{\,k}\,d\mu(\zeta)
\right)z^k.
\]
Comparison of coefficients yields
\[
\Re c_0=\mu(\mathbb T)
\]
and
\[
\frac{c_k}{2}
=
\int_{\mathbb T}
\overline{\zeta}^{\,k}\,d\mu(\zeta),
\qquad
1\leq k\leq n.
\]
Hence
\[
\gamma_k
=
\int_{\mathbb T}
\overline{\zeta}^{\,k}\,d\mu(\zeta),
\qquad
-n\leq k\leq n.
\]
For negative indices this identity is understood using
\[
\gamma_{-k}=\overline{\gamma_k}.
\]
Indeed,
\[
\int_{\mathbb T}
\overline{\zeta}^{\,-k}\,d\mu(\zeta)
=
\int_{\mathbb T}\zeta^k\,d\mu(\zeta)
=
\overline{
\int_{\mathbb T}
\overline{\zeta}^{\,k}\,d\mu(\zeta)
},
\]
because \(\mu\) is a real positive measure.

For arbitrary \(a_0,\ldots,a_n\in\mathbb C\),
\[
\begin{aligned}
\sum_{j,k=0}^{n}
\gamma_{j-k}a_j\overline{a_k}
&=
\int_{\mathbb T}
\sum_{j,k=0}^{n}
a_j\overline{a_k}\,
\overline{\zeta}^{\,j-k}
\,d\mu(\zeta)
\\
&=
\int_{\mathbb T}
\left|
\sum_{j=0}^{n}
\overline{a_j}\zeta^j
\right|^2
d\mu(\zeta)
\\
&\geq0.
\end{aligned}
\]
Therefore
\[
M_n\geq0.
\]

Conversely, suppose that
\[
M_n=(\gamma_{j-k})_{j,k=0}^{n}\geq0.
\]
Define a linear functional \(L\) on the trigonometric polynomials of
degree at most \(n\) by
\[
L(\zeta^{-k})=\gamma_k,
\qquad |k|\leq n.
\]
We first observe that \(L\) is positive. Indeed, if \(q\) is a
trigonometric polynomial of degree at most \(n\) and
\[
q(\zeta)\geq0,
\qquad \zeta\in\mathbb T,
\]
then the Fej\'er--Riesz theorem gives a polynomial
\[
Q(z)=a_0+a_1z+\cdots+a_nz^n
\]
such that
\[
q(\zeta)=|Q(\zeta)|^2,
\qquad \zeta\in\mathbb T.
\]
Consequently,
\[
\begin{aligned}
L(q)
&=
\sum_{j,k=0}^{n}
a_j\overline{a_k}\,
L(\zeta^{j-k})
\\
&=
\sum_{j,k=0}^{n}
a_j\overline{a_k}\,
\gamma_{k-j}
\\
&\geq0,
\end{aligned}
\]
the last inequality being precisely the positivity of the Hermitian
Toeplitz matrix \(M_n\), after exchanging the dummy indices if
necessary.

Thus \(L\) is a positive linear functional on the trigonometric
polynomials of degree at most \(n\). By the truncated trigonometric
moment theorem, there exists a finite positive Borel measure \(\mu\)
on \(\mathbb T\) such that
\[
\gamma_k
=
\int_{\mathbb T}
\overline{\zeta}^{\,k}\,d\mu(\zeta),
\qquad
0\leq k\leq n.
\]
In particular,
\[
\mu(\mathbb T)=\gamma_0=\Re c_0.
\]
Set
\[
\beta=\Im c_0
\]
and define
\[
\varphi(z)
=
i\beta+
\int_{\mathbb T}
\frac{\zeta+z}{\zeta-z}\,d\mu(\zeta).
\]
Since
\[
\Re\frac{\zeta+z}{\zeta-z}
=
\frac{1-|z|^2}{|\zeta-z|^2},
\]
we obtain
\[
\Re\varphi(z)
=
\int_{\mathbb T}
\frac{1-|z|^2}
     {|\zeta-z|^2}\,d\mu(\zeta)
\geq0.
\]
Moreover,
\[
\varphi(z)
=
i\beta+\mu(\mathbb T)
+
2\sum_{k=1}^{\infty}
\left(
\int_{\mathbb T}
\overline{\zeta}^{\,k}\,d\mu(\zeta)
\right)z^k.
\]
Therefore
\[
\varphi(0)
=
\Re c_0+i\Im c_0
=
c_0,
\]
and, for \(1\leq k\leq n\),
\[
2\int_{\mathbb T}
\overline{\zeta}^{\,k}\,d\mu(\zeta)
=
2\gamma_k
=
c_k.
\]
Thus the first \(n+1\) Taylor coefficients of \(\varphi\) are
precisely
\[
c_0,\ldots,c_n,
\]
which proves the assertion.
\end{proof}
The proof also explains naturally why the matrix is Toeplitz. The
numbers
\[
\gamma_k
=
\int_{\mathbb T}
\overline{\zeta}^{\,k}\,d\mu(\zeta)
\]
are Fourier moments of a positive measure on the unit circle. Since
\[
\overline{\zeta}^{\,j}\zeta^k
=
\overline{\zeta}^{\,j-k},
\]
up to the equivalent choice of orientation of the Fourier indices,
the entries of the corresponding moment matrix depend only on the
difference \(j-k\). Thus positivity of a Carath\'eodory function,
positivity of a measure on the circle, and positivity of the
associated Toeplitz matrices are three forms of the same phenomenon.

There is a direct connection with \(R\)-functions. Consider the
Cayley transformation
\[
\lambda
=
i\frac{1+z}{1-z},
\qquad
z
=
\frac{\lambda-i}{\lambda+i},
\]
which maps the unit disk conformally onto the upper half-plane
\[
\mathbb C_+
=
\{\lambda\in\mathbb C:\Im\lambda>0\}.
\]
If \(\varphi\) is analytic in \(\mathbb D\) and
\[
\Re\varphi(z)\geq0,
\]
define
\[
R(\lambda)
=
i\,
\varphi\left(
\frac{\lambda-i}{\lambda+i}
\right).
\]
Then \(R\) is analytic in \(\mathbb C_+\), and
\[
\Im R(\lambda)
=
\Re\varphi\left(
\frac{\lambda-i}{\lambda+i}
\right)
\geq0.
\]
Thus \(R\) is a Herglotz--Nevanlinna function, or an \(R\)-function
with the convention
\[
\Im R(\lambda)\geq0
\qquad
\text{for }\Im\lambda>0.
\]
If \(R\)-functions are defined with the opposite sign convention,
one replaces \(R\) by \(-R\).

It is useful to distinguish here between a holomorphic self-map of
the upper half-plane and a real-symmetric Nevanlinna function
considered on \(\mathbb C\setminus\mathbb R\). The Cayley transform
above immediately produces an analytic function on \(\mathbb C_+\)
with nonnegative imaginary part. Its particular meromorphic
continuation away from \(\mathbb C_+\), however, need not be
Schwarz symmetric unless the corresponding symmetry has been
imposed.

A simple example makes the correspondence explicit. Let
\[
\varphi(z)
=
\frac{1+az}{1-az},
\qquad
0<a<1.
\]
Then
\[
\Re\varphi(z)
=
\frac{1-a^2|z|^2}
     {|1-az|^2}
>0,
\qquad z\in\mathbb D,
\]
and
\[
\varphi(z)
=
1+2az+2a^2z^2+2a^3z^3+\cdots.
\]
Hence
\[
c_0=1,
\qquad
c_k=2a^k,
\qquad k\geq1,
\]
and therefore
\[
\gamma_0=1,
\qquad
\gamma_k=a^k.
\]
The corresponding Toeplitz matrices are
\[
M_n=
\begin{pmatrix}
1&a&a^2&\cdots&a^n\\
a&1&a&\cdots&a^{n-1}\\
a^2&a&1&\cdots&a^{n-2}\\
\vdots&\vdots&\vdots&\ddots&\vdots\\
a^n&a^{n-1}&a^{n-2}&\cdots&1
\end{pmatrix},
\]
or equivalently
\[
M_n=(a^{|j-k|})_{j,k=0}^{n},
\]
and they are positive definite for
\[
0<a<1.
\]
Under the Cayley transformation,
\[
\begin{aligned}
R(\lambda)
&=
i\,
\varphi\left(
\frac{\lambda-i}{\lambda+i}
\right)
\\
&=
i\,
\frac{
1+a\frac{\lambda-i}{\lambda+i}
}{
1-a\frac{\lambda-i}{\lambda+i}
}
\\
&=
i\,
\frac{
(1+a)\lambda+i(1-a)
}{
(1-a)\lambda+i(1+a)
}.
\end{aligned}
\]
If
\[
\rho=\frac{1+a}{1-a},
\]
then
\[
R(\lambda)
=
i\,\frac{\rho\lambda+i}
        {\lambda+i\rho}
=
i\rho+
\frac{\rho^2-1}{\lambda+i\rho}.
\]
Its only pole is
\[
\lambda=-i\rho,
\]
which lies in the lower half-plane. Hence \(R\) is analytic in
\(\mathbb C_+\), as required, and
\[
\Im R(\lambda)>0,
\qquad
\lambda\in\mathbb C_+.
\]
The rational continuation displayed above is not Schwarz symmetric.
Its nonreal pole therefore does not contradict
Proposition~\ref{prop:poles-atoms}, which concerns real-symmetric
meromorphic \(R\)-functions. In particular, the statement that
meromorphic Herglotz--Nevanlinna functions have real poles applies
to the real-symmetric Nevanlinna class on
\(\mathbb C\setminus\mathbb R\), not to an arbitrary rational
continuation of a holomorphic upper-half-plane self-map.

The limiting example
\[
\varphi(z)
=
\frac{1+z}{1-z}
\]
is particularly instructive. Its Taylor expansion is
\[
\varphi(z)
=
1+2z+2z^2+\cdots,
\]
and under the Cayley transformation one obtains
\[
\begin{aligned}
R(\lambda)
&=
i
\frac{
1+\frac{\lambda-i}{\lambda+i}
}{
1-\frac{\lambda-i}{\lambda+i}
}
\\
&=
i\frac{2\lambda}{2i}
\\
&=
\lambda.
\end{aligned}
\]
Thus the elementary Carath\'eodory function
\[
\frac{1+z}{1-z}
\]
corresponds to the elementary \(R\)-function $R(\lambda)=\lambda$. The relation with moment problems becomes even clearer when one
compares the circle and real-line realizations of the
Herglotz--Nevanlinna positivity principle. These two realizations
should, however, be distinguished from a literal transformation of
Toeplitz matrices into Hankel matrices.

On the unit circle, the coefficients
\[
\gamma_k
=
\int_{\mathbb T}
\overline{\zeta}^{\,k}\,d\mu(\zeta)
\]
are Fourier moments of a positive measure. The associated quadratic
form is represented by the Toeplitz matrix
\[
(\gamma_{j-k})_{j,k=0}^{n}.
\]
The difference \(j-k\) arises because the natural basis consists of
the characters
\[
1,\zeta,\zeta^2,\ldots,
\]
and, on the unit circle,
\[
\overline{\zeta^j}\zeta^k
=
\zeta^{k-j}.
\]
By contrast, a Herglotz--Nevanlinna function in the upper half-plane
admits a representation
\[
R(\lambda)
=
a+b\lambda+
\int_{\mathbb R}
\left(
\frac{1}{t-\lambda}
-\frac{t}{1+t^2}
\right)d\sigma(t),
\]
where
\[
a\in\mathbb R,
\qquad
b\geq0,
\qquad
d\sigma(t)\geq0.
\]
Whenever the ordinary moments exist, set
\[
s_k
=
\int_{\mathbb R}t^k\,d\sigma(t).
\]
In the monomial basis
\[
1,t,t^2,\ldots,
\]
the corresponding moment matrices are the Hankel matrices
\[
H_n=(s_{j+k})_{j,k=0}^{n}.
\]
Indeed,
\[
\begin{aligned}
\sum_{j,k=0}^{n}
s_{j+k}a_j\overline{a_k}
&=
\int_{\mathbb R}
\sum_{j,k=0}^{n}
a_j\overline{a_k}\,t^{j+k}\,d\sigma(t)
\\
&=
\int_{\mathbb R}
\left|
\sum_{j=0}^{n}a_jt^j
\right|^2
d\sigma(t)
\\
&\geq0.
\end{aligned}
\]
Thus Toeplitz and Hankel positivity arise from the same general
principle, namely the positivity of a Gram matrix in an
\(L^2\)-space associated with a positive measure, but in different
natural bases. On the circle the characters produce the difference
\(j-k\), whereas on the real line the monomials produce the sum
\(j+k\).

For rational real-symmetric \(R\)-functions this connection with the
moment problem is particularly transparent. If the representing
measure has finite support,
\[
d\sigma(t)
=
\sum_{\nu=1}^{N}
\alpha_\nu\delta_{t_\nu},
\qquad
\alpha_\nu>0,
\qquad
t_\nu\in\mathbb R,
\]
then
\[
\int_{\mathbb R}
\frac{d\sigma(t)}{t-\lambda}
=
\sum_{\nu=1}^{N}
\frac{\alpha_\nu}{t_\nu-\lambda}.
\]
Accordingly, after absorbing the normalization term into the real
constant, a rational real-symmetric Herglotz--Nevanlinna function
has the form
\[
R(\lambda)
=
a+b\lambda+
\sum_{\nu=1}^{N}
\frac{\alpha_\nu}{t_\nu-\lambda},
\qquad
b\geq0.
\]
Its finite poles are real and simple. With the convention
\[
\Im R(\lambda)>0,
\qquad
\Im\lambda>0,
\]
the residue at \(t_\nu\) is
\[
\operatorname*{Res}_{\lambda=t_\nu}R(\lambda)
=
-\alpha_\nu<0.
\]
Thus the apparent sign of the residues depends only on whether the
partial fractions are written in the form
\[
\frac{\alpha_\nu}{t_\nu-\lambda}
\]
or, equivalently,
\[
-\frac{\alpha_\nu}{\lambda-t_\nu}.
\]
When such an \(R\)-function is written as a quotient of real
polynomials, these positivity and monotonicity properties lead
naturally to the classical interlacing of poles and zeros.

The Carath\'eodory--Toeplitz theorem and the real-line moment theory
of Herglotz--Nevanlinna functions are therefore two realizations of
the same positivity principle. In the disk, positivity is encoded
by Fourier moments of a positive measure on the circle and hence by
Toeplitz matrices. In the upper half-plane, positivity is encoded by
a positive measure on the real line and, whenever the required
ordinary moments exist, by Hankel matrices. The Cayley transformation
intertwines the disk and upper-half-plane function classes, while
the Toeplitz and Hankel matrix structures reflect the different
natural bases used in the two associated moment problems.
This subsection is close, but there are two points I would correct before inserting it into the manuscript.

\subsection{The logarithmic derivative as an \(R\)-function}

As we have seen, a function \(\phi\) holomorphic in
\[
\mathbb H=\{z\in\mathbb C:\Im z>0\}
\]
is an \emph{\(R\)-function} if
\[
\Im\phi(z)\geq0,
\qquad z\in\mathbb H.
\]
By the Herglotz--Nevanlinna representation theorem, these are exactly
the functions of the form
\begin{equation}
\label{eq:R-Nev}
\phi(z)
=
\alpha+\beta z+
\int_{\mathbb R}
\left(
\frac{1}{t-z}-\frac{t}{1+t^2}
\right)d\mu(t),
\end{equation}
where
\[
\alpha\in\mathbb R,
\qquad
\beta\geq0,
\qquad
\mu\geq0
\]
is a Borel measure satisfying
\[
\int_{\mathbb R}\frac{d\mu(t)}{1+t^2}<\infty.
\]
The triple $(\alpha,\beta,\mu)$ is uniquely determined by \(\phi\). The logarithmic derivative of a real entire function with only real
zeros provides a particularly transparent example: its zeros become
the atoms of the representing measure.

\begin{theorem}[Logarithmic derivatives as \(R\)-functions]
\label{thm:logder-R}

Let \(H\not\equiv0\) be a real entire function of order
\[
\rho<2
\]
whose zeros are all real. Denote the distinct zeros by \(a_k\), with
multiplicities \(m_k\). Then $\displaystyle -\frac{H'}{H}$ is an \(R\)-function. More precisely, for
\[
z\in\mathbb C\setminus\mathbb R
\]
one has
\begin{equation}
\label{eq:R-imag}
\frac{
\Im\left(-H'(z)/H(z)\right)
}{
\Im z
}
=
\sum_k
\frac{m_k}{|z-a_k|^2}.
\end{equation}
In the Herglotz--Nevanlinna representation
\eqref{eq:R-Nev}, one has $\beta=0$ and
\begin{equation}
\label{eq:logder-atomic-measure}
\mu
=
\sum_k m_k\delta_{a_k}.
\end{equation}
In particular, if \(H\) has at least one zero, then
\[
\Im\left(-\frac{H'(z)}{H(z)}\right)>0,
\qquad
z\in\mathbb H.
\]
\end{theorem}

\begin{proof}
Let \(m\geq0\) be the multiplicity of the zero of \(H\) at the
origin, and let \((a_n)\) denote the nonzero zeros, repeated according
to multiplicity.

Since \(H\) has order \(\rho<2\), the exponent of convergence of its nonzero zeros is at most \(\rho\), and hence
\[
\sum_n\frac{1}{|a_n|^2}<\infty.
\]
Hadamard's factorization theorem therefore gives
\[
H(z)
=
z^m e^{az+b}
\prod_n
\left(1-\frac{z}{a_n}\right)e^{z/a_n},
\qquad a,b\in\mathbb C,
\]
where \(m\) is the multiplicity of the zero at the origin; see \cite[\S\S2.5--2.7]{BoasEntire}.

Since \(H\) is real entire and all its zeros are real, the canonical product
\[
P(z)
=
z^m
\prod_n
\left(1-\frac{z}{a_n}\right)e^{z/a_n}
\]
satisfies
\[
P(\overline z)=\overline{P(z)}.
\]
Comparing
\[
H(\overline z)=e^{a\overline z+b}P(\overline z)
\]
with
\[
\overline{H(z)}
=
e^{\overline a\,\overline z+\overline b}P(\overline z)
\]
shows that
\[
a\in\mathbb R,
\qquad
\Im b\in\pi\mathbb Z.
\]
Hence \(e^b\) is a nonzero real constant, and the factorization can be written as
\[
H(z)
=
C z^m e^{az}
\prod_n
\left(1-\frac{z}{a_n}\right)e^{z/a_n},
\qquad
C\in\mathbb R\setminus\{0\},
\quad a\in\mathbb R.
\]
Logarithmic differentiation, justified by the locally uniform
convergence of the differentiated canonical product away from its
zeros, gives
\begin{equation}
\label{eq:R-phi}
-\frac{H'(z)}{H(z)}
=
-a
+
\frac{m}{0-z}
+
\sum_n
\left(
\frac{1}{a_n-z}-\frac{1}{a_n}
\right).
\end{equation}

For every \(t\in\mathbb R\),
\[
\Im\frac{1}{t-z}
=
\frac{\Im z}{|t-z|^2}.
\]
Since \(a\), \(a_n\), and \(1/a_n\) are real, taking imaginary parts
in \eqref{eq:R-phi} yields
\[
\Im\left(-\frac{H'(z)}{H(z)}\right)
=
(\Im z)
\left(
\frac{m}{|z|^2}
+
\sum_n\frac{1}{|z-a_n|^2}
\right).
\]
Grouping repeated zeros according to their multiplicities gives
\[
\frac{
\Im\left(-H'(z)/H(z)\right)
}{
\Im z
}
=
\sum_k
\frac{m_k}{|z-a_k|^2},
\]
which is \eqref{eq:R-imag}.

In particular, for \(z\in\mathbb H\),
\[
\Im\left(-\frac{H'(z)}{H(z)}\right)\geq0.
\]
Thus \(-H'/H\) is an \(R\)-function. If \(H\) has at least one zero,
the right-hand side of \eqref{eq:R-imag} is strictly positive, and
hence
\[
\Im\left(-\frac{H'(z)}{H(z)}\right)>0
\]
throughout \(\mathbb H\).

It remains to identify the Herglotz--Nevanlinna data. For
\(a_n\neq0\),
\[
-\frac{1}{a_n}
=
-\frac{a_n}{1+a_n^2}
-\frac{1}{a_n(1+a_n^2)}.
\]
Moreover,
\[
\sum_n
\frac{1}{|a_n|(1+a_n^2)}
<\infty.
\]
Indeed, all but finitely many zeros satisfy \(|a_n|\geq1\), and for
such zeros
\[
\frac{1}{|a_n|(1+a_n^2)}
\leq
\frac{1}{|a_n|^3}
\leq
\frac{1}{|a_n|^2}.
\]
Substituting the preceding decomposition into
\eqref{eq:R-phi} gives
\[
-\frac{H'(z)}{H(z)}
=
\alpha
+
\frac{m}{0-z}
+
\sum_n
\left(
\frac{1}{a_n-z}
-
\frac{a_n}{1+a_n^2}
\right),
\]
where
\[
\alpha
=
-a
-
\sum_n
\frac{1}{a_n(1+a_n^2)}
\in\mathbb R.
\]
This is precisely the Herglotz--Nevanlinna representation
\eqref{eq:R-Nev}, with
\[
\beta=0
\]
and
\[
\mu
=
m\delta_0+\sum_n\delta_{a_n}.
\]
Equivalently, if the distinct zeros are denoted by \(a_k\) and have
multiplicities \(m_k\), then
\[
\mu
=
\sum_km_k\delta_{a_k}.
\]
This proves the theorem.
\end{proof}

The preceding theorem gives an immediate geometric interpretation of
the zeros of the real entire function \(H\). They are precisely the
atoms of the Herglotz--Nevanlinna measure of its negative logarithmic
derivative, while their multiplicities are precisely the masses of
those atoms.

\begin{corollary}
\label{cor:logder-interlacing}

Let \(H\) satisfy the hypotheses of
Theorem~\ref{thm:logder-R}, suppose that \(H\) has at least one zero,
and let
\[
\gamma\in\mathbb R.
\]
Then every nonreal zero of \(H'-\gamma H\) is absent; that is, all
zeros of
\[
H'-\gamma H
\]
are real.

If
\[
a_k<a_{k+1}
\]
are two consecutive distinct zeros of \(H\), then
\(H'-\gamma H\) has exactly one zero in
\[
(a_k,a_{k+1}).
\]
Moreover, if \(a_k\) is a zero of \(H\) of multiplicity \(m_k\), then
it is a zero of \(H'-\gamma H\) of multiplicity \(m_k-1\).
Thus, after inherited multiplicities are removed, the zeros of
\(H'-\gamma H\) strictly interlace the distinct zeros of \(H\).

Finally,
\begin{equation}
\label{eq:Laguerre-inequality}
H'(x)^2-H(x)H''(x)\geq0,
\qquad
x\in\mathbb R.
\end{equation}
\end{corollary}

\begin{proof}
Suppose first that
\[
z\in\mathbb C\setminus\mathbb R
\]
and
\[
H'(z)-\gamma H(z)=0.
\]
Since all zeros of \(H\) are real, \(H(z)\neq0\), and therefore
\[
-\frac{H'(z)}{H(z)}
=
-\gamma.
\]
The right-hand side is real. However, by
\eqref{eq:R-imag},
\[
\frac{
\Im\left(-H'(z)/H(z)\right)
}{
\Im z
}
=
\sum_k
\frac{m_k}{|z-a_k|^2}
>0.
\]
Thus
\[
\Im\left(-\frac{H'(z)}{H(z)}\right)\neq0,
\]
which is a contradiction. Hence every zero of
\(H'-\gamma H\) is real.

On the real axis, away from the zeros of \(H\),
differentiation gives
\begin{equation}
\label{eq:logder-monotonicity}
\left(
-\frac{H'}{H}
\right)'(x)
=
\sum_k
\frac{m_k}{(x-a_k)^2}
>0.
\end{equation}
Thus \(-H'/H\) is strictly increasing on every component of $\mathbb R\setminus\{a_k\}$. Let \(a_k<a_{k+1}\) be two consecutive distinct zeros of \(H\).
Near \(a_k\),
\[
-\frac{H'(x)}{H(x)}
\sim
-\frac{m_k}{x-a_k},
\]
and therefore
\[
-\frac{H'(x)}{H(x)}
\longrightarrow
-\infty
\qquad
\text{as }x\downarrow a_k.
\]
Similarly,
\[
-\frac{H'(x)}{H(x)}
\longrightarrow
+\infty
\qquad
\text{as }x\uparrow a_{k+1}.
\]
Since the function is strictly increasing on
\((a_k,a_{k+1})\), the equation
\[
-\frac{H'(x)}{H(x)}
=
-\gamma
\]
has exactly one solution there. This solution is precisely a zero of
\[
H'-\gamma H.
\]

If \(a_k\) is a zero of \(H\) of multiplicity \(m_k\), write
locally
\[
H(x)
=
(x-a_k)^{m_k}h(x),
\qquad
h(a_k)\neq0.
\]
Then
\[
H'(x)-\gamma H(x)
=
(x-a_k)^{m_k-1}
\left[
m_kh(x)
+
(x-a_k)\bigl(h'(x)-\gamma h(x)\bigr)
\right].
\]
The expression in brackets takes the nonzero value
\[
m_kh(a_k)
\]
at \(x=a_k\). Hence \(H'-\gamma H\) has a zero of multiplicity exactly
\(m_k-1\) at \(a_k\).

Finally, away from the zeros of \(H\),
\[
\begin{aligned}
H(x)^2
\left(
-\frac{H'}{H}
\right)'(x)
&=
H(x)^2
\left(
-\frac{H''}{H}
+
\frac{H'^2}{H^2}
\right)
\\
&=
H'(x)^2-H(x)H''(x).
\end{aligned}
\]
By \eqref{eq:logder-monotonicity}, this is nonnegative. Since
\[
H'^2-HH''
\]
is continuous on \(\mathbb R\), the inequality extends across the
zeros of \(H\). Thus
\[
H'(x)^2-H(x)H''(x)\geq0
\]
for all \(x\in\mathbb R\).
\end{proof}

\begin{remark}
The growth hypothesis cannot in general be replaced merely by the
assumption that all zeros of \(H\) are real. At order \(2\), the
Hadamard factorization may contain a quadratic exponential factor
\[
e^{Az^2},
\]
whose contribution to the negative logarithmic derivative is
\[
-\frac{d}{dz}\log e^{Az^2}=-2Az.
\]
This term need not have the sign required by the
Herglotz--Nevanlinna property. For example,
\[
H(z)=e^{z^2}\cos z
\]
has only real zeros, but
\[
-\frac{H'(z)}{H(z)}
=
-2z+\tan z.
\]
Along the positive imaginary axis,
\[
\Im
\left(
-\frac{H'(iy)}{H(iy)}
\right)
=
\tanh y-2y<0
\]
for sufficiently large \(y\). Hence \(-H'/H\) is not an
\(R\)-function.

The restriction \(\rho<2\) therefore has a useful structural meaning:
it automatically excludes a quadratic exponential factor. Order \(2\)
itself, however, is not an obstruction. What matters is the sign of
the quadratic term. This is illustrated naturally by the
Laguerre--P\'olya class. If
\[
H(z)
=
Cz^m e^{-\sigma z^2+\tau z}
\prod_k
\left(1-\frac{z}{a_k}\right)e^{z/a_k},
\qquad
\sigma\geq0,
\]
where \(C,\tau\in\mathbb R\), the nonzero zeros \(a_k\) are real, and
the canonical product satisfies the usual convergence conditions,
then
\[
\frac{H'(z)}{H(z)}
=
\frac{m}{z}
-2\sigma z+\tau
+
\sum_k
\left(
\frac{1}{z-a_k}+\frac{1}{a_k}
\right),
\]
and consequently
\[
-\frac{H'(z)}{H(z)}
=
2\sigma z-\tau
+
\frac{m}{0-z}
+
\sum_k
\left(
\frac{1}{a_k-z}-\frac{1}{a_k}
\right).
\]
Thus the quadratic factor \(e^{-\sigma z^2}\) contributes precisely
the admissible linear Herglotz term
\[
\beta z,
\qquad
\beta=2\sigma\geq0,
\]
whereas the real zeros contribute the positive atomic part of the
Nevanlinna measure,
\[
\mu
=
m\delta_0+\sum_k m_k\delta_{a_k},
\]
with the appropriate multiplicities \(m_k\).

Accordingly, the condition \(\rho<2\) is a convenient sufficient
hypothesis rather than a sharp prohibition of order \(2\). At order
\(2\), the quadratic exponential factor must have the
Nevanlinna-compatible sign: \(e^{-\sigma z^2}\), \(\sigma\geq0\),
contributes \(2\sigma z\) to \(-H'/H\), while
\(e^{+\sigma z^2}\), \(\sigma>0\), contributes \(-2\sigma z\) and
may destroy the \(R\)-function property even when every zero is real.
See \cite{Laguerre1882,PolyaSchur1914},
\cite[Ch.~VIII]{Levin1964}, and \cite{KacKrein1974}.
\end{remark}

\section{Open problems}

The preceding developments suggest several questions concerning the
common structure behind canonical systems, reduction procedures,
isospectral transformations, and determinantal constructions.

\begin{question}
Can Darboux and Crum transformations be formulated intrinsically for
canonical systems?
\end{question}

\begin{question}
Is there a common reduction theory underlying Schur stripping, Jacobi
truncation, and Bargmann--Schiffer reduction?
\end{question}

\begin{question}
Can McKean addition be extended from Schr\"odinger operators to
general canonical systems?
\end{question}

\begin{question}
What is the conceptual origin of the repeated appearance of
Wronskian determinants in inverse spectral theory and integrable
systems?
\end{question}

 \end{document}